\documentclass[12pt]{amsart}
\usepackage{graphicx}
\usepackage{amsmath}
\usepackage{amsfonts}
\usepackage{amssymb}

\usepackage{setspace}
\usepackage{datetime}
\usepackage{float}
\usepackage{amsthm}
\usepackage{enumitem}
\usepackage{needspace}
\usepackage[colorlinks,
            linkcolor=black,
            anchorcolor=blue,
            citecolor=black]{hyperref}
\usepackage{cleveref}

\usepackage{geometry}
\allowdisplaybreaks[4]

\newtheorem{thm}{Theorem}[section]
\newtheorem{cor}[thm]{Corollary}

\newtheorem{lem}[thm]{Lemma}
\newtheorem{prop}[thm]{Proposition}
\newtheorem{ass}[thm]{Assumption}
\theoremstyle{definition}
\newtheorem{defn}[thm]{Definition}
\theoremstyle{remark}
\newtheorem{rem}[thm]{Remark}

\numberwithin{equation}{section}

\newcommand{\be}{\begin{equation}}
\newcommand{\ee}{\end{equation}}

\begin{document}

\title[Quasilinear phase interfaces]
{Convergence of phase interfaces for quasilinear Allen--Cahn equations}

\author{Yiwu Chen, Wei Dai, Yafei Li}

\address{School of Mathematical Sciences, Beihang University, Beijing 100191, People's Republic of China}
\email{chenyiwu@buaa.edu.cn}

\address{School of Mathematical Sciences, Beihang University (BUAA), Beijing 100191, and Key Laboratory of Mathematics, Informatics and Behavioral Semantics, Ministry of Education, Beijing 100191, P. R. China} 
\email{daiwei@amss.ac.cn}

\address{School of Mathematical Sciences, Beihang University (BUAA), Beijing 100191, P. R. China} 
\email{yafeili@buaa.edu.cn}

\thanks{Y. Chen is supported by the NNSF of China (No. 12571113) and the Fundamental Research Funds for the Central Universities. W. Dai is supported by the NNSF of China (No. 12571113 \& No. 12222102), the National Science and Technology Major Project (2022ZD0116401) and the Fundamental Research Funds for the Central Universities. Yafei Li is supported by the NNSF of China (No. 12571113) and the Fundamental Research Funds for the Central Universities.}

\begin{abstract}
In this paper, we consider general critical points of the generalized $p$-Laplacian Ginzburg--Landau energy functional
\begin{equation*}
E_\varepsilon(u; \Omega):=\int_{\Omega} \left( \frac{\varepsilon^{p-1}}{p} |\nabla u|^p + \frac{F(u)}{\varepsilon} \right)\, \mathrm{d}x,
\end{equation*}
i.e., weak solutions of the quasilinear $p$-Laplacian Allen--Cahn equation, for arbitrary $p>1$ and $m>1$, with double--well potentials $F$
satisfying  $F(t)\simeq(1-t^2)^m$ near $t=\pm1$. We use the varifold approach to establish convergence of phase interfaces for solutions of
the $p$-Laplacian Allen--Cahn equation. Our results extend the convergence of phase interfaces for the semilinear Allen--Cahn equation in Padilla
and Tonegawa \cite{PT98}, Hutchinson and Tonegawa \cite{HT00} from the special case $p=2$ and $m=2$ to general $p>1$ and $m>1$.
Our results also answer affirmatively the open problem proposed by Dipierro, Farina and Valdinoci in \cite[Remark 1.8]{DFV18}.
\end{abstract}

\maketitle {\small \noindent{\bf Keywords:} $p$-Laplacian Allen--Cahn equation, Ginzburg--Landau energy functional, phase interfaces, Modica--type estimate,
integral varifolds.

}

\section{Introduction}

\subsection{Background and setting of our problem}\mbox{}\par\nobreak

For $\varepsilon >0$ and a bounded domain $\Omega \subset \mathbb R^n$ ($n\ge2$), we study the generalized Ginzburg--Landau energy functional of $p$-Laplacian type
\begin{equation}\label{eq: 1.1}
E_\varepsilon(u; \Omega):=\int_{\Omega} \left( \frac{\varepsilon^{p-1}}{p} |\nabla u|^p + \frac{F(u)}{\varepsilon} \right)\, \mathrm{d}x,
\end{equation}
where $p>1$, $u: \Omega\to[-1,1]$ belongs to the Sobolev space $W^{1,p}(\Omega)$ and $F$ is a double--well potential function satisfying $F(t)\simeq (1-t^2)^m$
near $t=\pm1$ for some $m>1$ (see Assumption \ref{ass: 1.1} below for the precise assumptions).
The Ginzburg--Landau energy functional was developed from the theory of Van der Waals (see \cite{Row79}) by Landau, Ginzburg and Pitaevskii
(see \cite{GL50,GP58,Lan37}) in order to describe phase transitions (see \cite{AC72,CH58}).

\medskip

The Euler--Lagrange equation of \eqref{eq: 1.1} is the singularly perturbed $p$-Laplacian Allen--Cahn equation
\begin{equation}\label{eq: 1.2}
\varepsilon^{p-1} \Delta_p u =\varepsilon^{-1} F'(u)  \qquad\text{in }\Omega,
\end{equation}
where $\Delta_p u :=\operatorname{div} \left(|\nabla u|^{p-2}\nabla u\right)$.
For every $\varepsilon\in(0,1)$, let $u_\varepsilon$ be a weak solution of \eqref{eq: 1.2} in $\Omega$, and suppose that $E_\varepsilon(u_\varepsilon;\Omega)\le E_0$ for some $E_0>0$ independent of $\varepsilon$. When $\varepsilon\to 0^+$, the bound on the second term in \eqref{eq: 1.1} implies that $u_\varepsilon$ is close to $\pm1$ on most part of $\Omega$. For each fixed $0<b<1$,  the interface  region $\Omega\cap\{|u_\varepsilon|\le 1-b\}$ has measure $O(\varepsilon)$.

\medskip

A natural problem is how to describe the asymptotic behavior of the interface regions of $u_\varepsilon$ as $\varepsilon\to0^+$.

\medskip

\subsubsection{Minimizers}
For minimizers $\{u_\varepsilon\}$ of \eqref{eq: 1.1} in every open set $U \subset\subset \Omega$ (see \cite{GG82,PV05} for the definition), when $p>1$ and $m>1$, there are two main approaches that have been adopted to address this problem:
the method of $\Gamma$-convergence and the method of density estimates.

\medskip

The first approach relies on the theory of $\Gamma$-convergence (see \cite{DG79}). The corresponding convergence results were established
in \cite{Mod87,MM77,Ste88} for $p=2$ and extended in \cite{Bou90} to more general functionals.
The method of $\Gamma$-convergence tells us that, minimizers $\{u_\varepsilon\}$ of \eqref{eq: 1.1} in every open set compactly contained in $\Omega$,
up to a subsequence, converge to a function $u_\infty$ as $\varepsilon\to 0^+$ in $L^1_{\mathrm{loc}}(\Omega)$.
This function $u_\infty$ takes values $\pm1$ a.e. in $\Omega$.
Moreover, the set $\{u_\infty =1\}$ is a local minimizer of the perimeter functional.

\medskip

The second approach, based on density estimates, was introduced in \cite{CC95} for $p=2$.
Several extensions to more general functionals, including $p$-Laplacian type energies with $p>1$ and $m>1$, were obtained
in \cite{DFGV26,DFV18,FV08,PV05,SZ26,Val04,Zha25} under suitable structural assumptions.
These estimates imply that, for each fixed $0<b<1$, the interface regions $\Omega\cap \{|u_\varepsilon|\le 1-b\}$ of minimizers $\{u_\varepsilon\}$ of \eqref{eq: 1.1},
up to a subsequence, converge locally uniformly to the limit interface $\partial\{u_\infty =1\} \cap \Omega$ as $\varepsilon\to 0^+$.
In particular, for each fixed $t\in(-1,1)$, the level sets $\Omega\cap \{u_\varepsilon =t\}$ converge  locally uniformly to
the limit interface $\partial \{u_\infty =1\} \cap \Omega$ as $\varepsilon\to 0^+$.

\medskip

The methods of $\Gamma$-convergence and  density estimates have also been used to study sequences $\{u_\varepsilon\}$ of $Q$-minimizers of \eqref{eq: 1.1} with a fixed $Q\ge1$ (see \cite{FV08,GG82} for the definition of $Q$-minimizers),
where $Q=1$ corresponds to the minimizers of \eqref{eq: 1.1} considered above.
See \cite[Appendix A]{FV08} for $\Gamma$-convergence techniques and \cite{DFV18,FV08,SZ26} for density estimates.

\medskip

\subsubsection{General critical points}
For general critical points of \eqref{eq: 1.1}, there are two main approaches that have been adopted to address this problem:
viscosity solution methods and the varifold approach.

\medskip

The first approach relies on viscosity solution theory (see \cite{JLM01}).
For $p>1$ and $m=p$, Sciunzi and Valdinoci \cite[Theorem 2.1]{SV05} considered entire solutions $u$ of $\Delta_p u = F'(u)$ with $|u|\le 1$ in $\mathbb R^n$
satisfying a decay property (see (2.1) in \cite{SV05}). By viscosity solution methods, they showed that if $u_\varepsilon (x):= u(\varepsilon^{-1}x)$ converges to $u_\infty$ in $L^1_{\mathrm{loc}}(\mathbb R^n)$, with $u_\infty =\pm1$ a.e., and the level sets $\{u_\varepsilon =0\}$ converge locally uniformly to a continuous hypersurface $\partial \{u_\infty =1\}$, then $\partial \{u_\infty =1\}$ has zero mean curvature in the viscosity sense.

\medskip

The second approach is the varifold approach used in \cite{PT98}, which is based on the theory of varifolds from geometric measure theory (see \cite{All72,Alm65,Sim83}). For critical points of \eqref{eq: 1.1} in the case $p=2$ and $m=2$, under suitable assumptions on the double-well potential $F$, Padilla and Tonegawa \cite{PT98} showed $|u_\varepsilon|\le1$ and a uniform bound on $E_\varepsilon(u_\varepsilon;\Omega)$,
and if $u_\varepsilon$ are stable for $n=2$ and are locally energy minimizing for $n=3$, then, up to a subsequence as $\varepsilon\to0^+$,
\[
\left(\frac{\varepsilon}{2} |\nabla u_\varepsilon|^2 + \frac{F(u_\varepsilon)}{\varepsilon} \right)\mathrm{d}x \rightharpoonup \|V\|,
\]
where $\|V\|$ is the weight measure of a stationary
$(n-1)$-dimensional rectifiable varifold $V$ in $\Omega$.

\medskip

Hutchinson and Tonegawa \cite{HT00} extended these results to general volume-unconstrained critical points of $E_\varepsilon$ for $p=2$ and $m=2$,
under suitable assumptions on the double-well potential $F$ and uniform bounds on $\|u_\varepsilon\|_{L^\infty(\Omega)}$ and $E_\varepsilon(u_\varepsilon;\Omega)$. Moreover, they proved that $\sigma^{-1}V$ is an integral varifold, where $\sigma=\int_{-1}^{1} \sqrt{2F(t)} \,\mathrm{d}t$. For each fixed $0<b<1$, the interface regions $\Omega\cap\{|u_\varepsilon| \le 1-b\}$ converge locally to
$\operatorname{supp} \|V\|$ in the Hausdorff distance. For more related results, refer to \cite{AT25,NT07,NW24,RT08,Ton02,Ton05,TT20,Wan02,Wan17,Wan17b,WW19}.

\medskip

However, to the best of our knowledge, the convergence of phase interfaces for the semilinear Allen--Cahn equation developed by Padilla and Tonegawa \cite{PT98} and Hutchinson and Tonegawa \cite{HT00} has not yet been extended to general critical points of the $p$-Laplacian Ginzburg--Landau energy functional \eqref{eq: 1.1} for arbitrary $p>1$. Moreover, the double--well potential $F$ in \cite{HT00} is assumed to have non-degenerate minima at $\pm1$, i.e., $F''(\pm1)>0$.
In \cite[Remark 1.8]{DFV18}, Dipierro, Farina and Valdinoci asked whether the asymptotic theory of critical points in terms of
the limiting varifold established in \cite{HT00} remains valid in the case of degenerate potentials $F$ (i.e., $m>p$ in their setting).

\medskip

In this paper, for arbitrary $p>1$ and $m>1$, we aim to establish convergence of phase interfaces for solutions of the $p$-Laplacian Allen--Cahn equation \eqref{eq: 1.2}.

\medskip

To this end, we make the following assumptions throughout this paper.
\begin{ass}\label{ass: 1.1}
Throughout the paper, we assume that
\begin{enumerate}[label=(\Alph*),leftmargin=*]
\item The potential $F\in C^1([-1,1])\cap C^2((-1,1))$  satisfies
\begin{equation}\label{eq: 2.2}
 F^{-1}(0) = \{-1,1\} \quad\text{and}\quad F\ge0.
\end{equation}
Fix $m>1$, there exists constants  $c_0, C_0>0$ and $\bar d_F \in(0,1)$ such that $F$ is convex on each of $[-1, -1+\bar d_F]$ and $[1-\bar d_F, 1]$ and,
for every $0< s < \bar d_F$,
\begin{equation}\label{eq: 2.3}
\begin{aligned}
c_0 s^m & \le F(1-s) \le C_0 s^m,   &c_0 s^{m-1}  &\le -F'(1-s) \le C_0 s^{m-1},\\
c_0 s^m & \le F(-1+s) \le C_0s^m,   &c_0 s^{m-1}  &\le F'(-1+s) \le C_0 s^{m-1}.
\end{aligned}
\end{equation}
\item Let $\Omega \subset \mathbb{R}^n$ be a bounded open set with Lipschitz boundary $\partial \Omega$.
Let $\{\varepsilon_i\}_{i=1}^\infty \subset (0,1)$ tend to zero, and $\{u_i\}_{i=1}^\infty \subset W^{1,p}_{\mathrm{loc}}(\Omega)$ satisfies
\begin{equation}\label{eq: 2.4}
\varepsilon_i^{p-1}  \Delta_p u_i
= \varepsilon_i^{-1} F'(u_i), \qquad |u_i|\le 1,  \qquad \text{in } \Omega,
\end{equation}
in the weak sense for each $i$.
Assume also that there exists $0< E_0 < \infty$ such that
\begin{equation}\label{eq: 2.5}
 E_{\varepsilon_i}(u_i;\Omega)= \int_{\Omega} \left(\frac{\varepsilon_i^{p-1}}{p} |\nabla u_i|^p + \frac{F(u_i)}{\varepsilon_i} \right)  \,\mathrm{d}x \le E_0,
\end{equation}
for each $i$.
\end{enumerate}
\end{ass}

\medskip

A typical example of a double-well potential satisfying Assumption \ref{ass: 1.1}(A) is $F(t)=(1-t^2)^m$ with $m>1$.
Set
\[
q:=\frac{p}{p-1},\qquad \sigma:=\int_{-1}^{1} (qF(s))^\frac{1}{q}\,\mathrm{d}s.
\]

\medskip

We now recall the definition of locally energy-minimizing  (see \cite[Definition 2.1]{PT98} and \cite{HT00}).
\begin{defn}\label{def: 1.3}
For an open set $U \subset\subset \Omega$, we say that $u_\varepsilon \in W^{1,p}(\Omega)$ with $|u_\varepsilon|\le1$ a.e. in $\Omega$ is locally energy-minimizing on $U$ for $E_\varepsilon$ if there exists a positive constant $c$ such that $E_\varepsilon(u_\varepsilon;\Omega) \le E_\varepsilon(v;\Omega)$ for all $v \in W^{1,p}(\Omega)$
satisfying $|v|\le1$ a.e. in $\Omega$, $\int_\Omega |u_\varepsilon-v|\,\mathrm{d}x<c$ and $u_\varepsilon - v =0$ a.e. on $\Omega\setminus U$. 
\end{defn}

\subsection{Our main results}\label{subsec: 1.2}\mbox{}\par\nobreak
Under Assumption \ref{ass: 1.1}, using the terminology introduced in Section \ref{sec: 2}, we have the following main result.
\begin{thm}\label{thm: 1.2}
Suppose that Assumption \ref{ass: 1.1} holds. Let $V_i$ be the varifold associated with $u_i$ (via $w_i$) as in Section \ref{subsec: 2.2}.
Then, taking a subsequence if necessary, we have
\begin{equation}\label{eq: 1.5}
\begin{gathered}
 u_i \to u_\infty \in BV_{\mathrm{loc}}(\Omega;\{\pm1\}) \quad\text{a.e. in } \Omega,\qquad
 V_i\rightharpoonup V \quad \text{in the varifold sense},
\end{gathered}
\end{equation}
as $i\to\infty$, and $V$ is an $(n-1)$-rectifiable varifold. Moreover, we have
\begin{enumerate}[label=(\arabic*),leftmargin=*]
\item For every $\varphi\in C_c(\Omega)$,
\begin{equation}\label{eq: 1.6}
\begin{aligned}
\|V\|(\varphi)
&=\lim_{i\to\infty} \int_\Omega \varphi \left(\frac{\varepsilon_i^{p-1}}{p} |\nabla u_i|^p + \frac{F(u_i)}{\varepsilon_i} \right)\mathrm{d}x
=\lim_{i\to\infty} \int_\Omega \varphi \varepsilon_i^{p-1} |\nabla u_i|^p \,\mathrm{d}x\\
&=\lim_{i\to\infty} \frac{p}{p-1} \int_\Omega \varphi \frac{F(u_i)}{\varepsilon_i} \,\mathrm{d}x
=\lim_{i\to\infty}  \int_\Omega \varphi |\nabla w_i|  \,\mathrm{d}x,
\end{aligned}
\end{equation}
and $V$ is stationary, that is, $\delta V=0$ (hence $V$ has zero generalized mean curvature).
\item $\operatorname{supp}\|\partial\{u_\infty=1\}\| \subset \operatorname{supp}\|V\|$, and $\{u_i\}$ converges locally uniformly to $\pm1$ on $\Omega \setminus \operatorname{supp}\|V\|$.
\item For each open $U \subset\subset \Omega$ and $0<b<1$, $U\cap \{|u_i(x)|\le 1-b\}$ converges to $U\cap \operatorname{supp}\|V\|$ locally in the Hausdorff distance sense in $U$.
\item $\sigma^{-1}V$ is an integral varifold. Moreover, the density $\theta(x)=\sigma N(x)$ of $V$ satisfies
\[
N(x)=
\begin{cases}
\text{odd}, &\mathcal H^{n-1} \text{ a.e. } x \in \Omega\cap\partial_*\{u_\infty=1\},\\
\text{even}, &\mathcal H^{n-1} \text{ a.e. } x \in \operatorname{supp}\|V\| \setminus \partial_*\{u_\infty=1\},
\end{cases}
\]
where $\partial_*\{u_\infty=1\}$ is the reduced boundary of $\{u_\infty=1\}$. 
\item Let $\{u_i\}$ be locally energy-minimizing on $U \subset\subset \Omega$ for $E_{\varepsilon_i}$ with  the same constant $c>0$ for all $i$. 
Then $N(x)=1$, $\mathcal H^{n-1}$ a.e. on $U\cap\operatorname{supp}\|V\|$.  Moreover, $\|V\|=\sigma \|\partial \{u_\infty=1\}\|$ in $U$.
\end{enumerate}
\end{thm}

\begin{rem}
Our Theorem \ref{thm: 1.2} extends the convergence of phase interfaces for the semilinear Allen--Cahn equation in Padilla and Tonegawa \cite{PT98}, Hutchinson and Tonegawa \cite{HT00} from the special case $p=2$ and $m=2$ to general $p>1$ and $m>1$. Theorem \ref{thm: 1.2} also answers affirmatively the open problem proposed by Dipierro, Farina and Valdinoci in \cite[Remark 1.8]{DFV18}.
\end{rem}

\subsection{Main difficulties and innovations in our proof}\mbox{}\par\nobreak

Let $\{u_i\}$ be the sequence of weak solutions of \eqref{eq: 2.4} in
Assumption \ref{ass: 1.1} (B). For each $i$, set
\[
P_{\varepsilon_i} :=\frac{p-1}{p}\varepsilon_i^{p-1}|\nabla u_i|^p -\frac{F(u_i)}{\varepsilon_i},
\qquad e_i = \frac{\varepsilon_i^{p-1}}{p}|\nabla u_i|^p +\frac{F(u_i)}{\varepsilon_i}, \qquad
\mathrm{d}\mu_i := e_i \,\mathrm{d}x,
\]
and
\[
I(r,x) := r^{1-n} E_{\varepsilon_i}(u_i;B_r(x)),  \qquad B_r(x) \subset\subset \Omega.
\]
Let $\mu$ be a subsequential weak limit of $\{\mu_i\}$ in the sense of Radon measures on $\Omega$ (see \eqref{eq: 4.2}).

\subsubsection{Outline of our proof}\mbox{}\par

To prove Theorem \ref{thm: 1.2}, we use the varifold approach originated in \cite{PT98} and developed in \cite{HT00}.
First, we associate a varifold $V_i$ with each solution $u_i$ (see \eqref{eq: 2.21}).
The main steps are to show that $\mu=\|V\|$ and that $V$ is $(n-1)$-rectifiable and stationary, and then to prove that $\sigma^{-1}V$ is an integral varifold. Finally, if $\{u_i\}$ are locally energy minimizing on $U \subset\subset \Omega$ for $E_{\varepsilon_i}$ with the same constant $c>0$ for all $i$, we prove that $N(x)=1$ for $\mathcal H^{n-1}$-a.e. $x\in U\cap\operatorname{supp}\|V\|$.

\medskip

The convergence in \eqref{eq: d12} and the identity \eqref{eq: 4.20} yield $\mu=\|V\|$ and, together with the first variation formula \eqref{eq: 3.31} for $E_\varepsilon$,
imply that $V$ is stationary. Combining the stationarity of $V$ with the lower density bound for $\mu$,
we conclude that $V$ is $(n-1)$-rectifiable by Allard's rectifiability theorem (see Proposition \ref{prop: 4.6}).

\medskip

To prove the integrality of $\sigma^{-1}V$, we rescale $u_i$ and $V_i$ at points where $V$ has a weak tangent plane.
Combining the lower bound \eqref{eq: a6} with the upper bound \eqref{eq: 5.12}, then using the coarea and area formulas,
we obtain $\theta(x)=\sigma N(x)$ with $N(x)\in\mathbb N$ for $\mathcal H^{n-1}$-a.e. $x\in \operatorname{supp}\|V\|$.

\medskip

Finally, if $\{u_i\}$ are locally energy minimizing on $U \subset\subset \Omega$ for $E_{\varepsilon_i}$ with the same constant $c>0$ for all $i$, we construct auxiliary functions $g_i$ and $h_i$(see \eqref{eq: gi} and \eqref{eq: hi}).
By local energy minimality of $u_i$, we compare $E_{\varepsilon_i}(g_i)$ and $E_{\varepsilon_i}(h_i)$ with $E_{\varepsilon_i}(u_i)$ to conclude that $N=1$ for $\mathcal H^{n-1}$-a.e. $x\in U\cap\operatorname{supp}\|V\|$.

\medskip

\subsubsection{Main difficulties in our proof}\mbox{}\par

We have four main difficulties as follows.

\medskip

\noindent\textbf{(i) The lack of regularity in associating a varifold with each $u_i$ (or $w_i$).}
By the regularity of $u_i$ (see \eqref{eq: 2.13} for $u(y)=u_i(\varepsilon_i y)$) and the definition of $\Phi$, we have $w_i=\Phi(u_i)\in C^{1,\beta}_{\mathrm{loc}}(\Omega)$ for some $\beta \in(0,1)$.
However, this regularity of $w_i$ is not enough to apply Sard's theorem directly to the level sets $\{w_i= t\}\subset\Omega$ in the construction of the associated varifold $V_i$ as in \cite{PT98} and \cite{HT00}.

\medskip

\noindent\textbf{(ii) The lack of a local Modica--type estimate for $P_\varepsilon$ in $\Omega$.}
The proof of the corresponding local Modica--type estimate in $\Omega$ \cite[Proposition 3.3]{HT00} relies on a differential inequality obtained from
the Bochner formula for the classical Laplacian. This argument can not be applied directly to the $p$-Laplacian case for $p\ne2$.

\medskip

\noindent\textbf{(iii) The lack of pointwise and integral estimates of $e_i$
in the region where $u_i$ is close to $\pm1$.}
In the region where $u_i$ is close to $\pm1$, we need the pointwise estimate \eqref{eq: 3.42} and the integral estimate \eqref{eq: 5.2} for $e_i$.
The corresponding estimates in \cite{HT00,PT98} rely on the Bochner formula for the classical Laplacian and the bounds $F''(t)\ge\kappa>0$ and $F(t)\le C(1-|t|)^2$ for $\alpha\le|t|\le1$, where $\alpha\in(0,1)$. Moreover, the proof of the integral estimate in \cite{HT00} uses the comparison principle.
They can not be directly applied to our problem for general $p$ and $m$.

\medskip

\noindent\textbf{(iv) The failure of the separation property \eqref{eq: d13} for points in $T^{-1}(0)\cap \{u_\varepsilon=u_\varepsilon(0)\}$, when $1<m<p$.}
For $p=m=2$, Hutchinson and Tonegawa \cite[Proposition 5.6]{HT00} use the inverse of the strictly monotone solution $h$ of \eqref{eq: 1.2} in $\mathbb R$, which connects $-1$ and $1$, to show that $\partial_n u_\varepsilon\ne0$ in $B_{3L\varepsilon}(0)$, where $L>1$ is chosen so that \eqref{eq: d21} holds.
This yields $T^{-1}(0)\cap B_{3L \varepsilon}(0)\cap \{u_\varepsilon=u_\varepsilon(0)\}=\{0\}$, where $T$ is the orthogonal projection onto $\{x_n = 0\}$.
However, when $1<m<p$, the solution $h$ of \eqref{eq: 1.2} in $\mathbb R$ connecting $-1$ and $1$ attains the values $\pm1$ outside a finite interval.
In particular, such solutions $h$ may oscillate between the values $\pm1$ by touching them.
Consequently, for sufficiently large $L$, we may have
$\#\left(T^{-1}(0)\cap B_{3L\varepsilon}(0) \cap\{u_\varepsilon=u_\varepsilon(0)\}\right)>1$.

\medskip

\subsubsection{Main novelty and key ingredients in our proof}\mbox{}\par
We resolve the above four difficulties by the following four key points.

\noindent\textbf{(i) Associating a varifold $V_i$ with each solution $u_i$ (via $w_i$).}

In order to define $V_i$ for each $w_i$ by \eqref{eq: 2.21}, we need to show that $\Omega \cap \{w_i=t\}$ is countably $(n-1)$-rectifiable and
has locally finite $\mathcal H^{n-1}$-measure for a.e.  $t\in\mathbb R$, so that $v(\Omega\cap\{w_i=t\})$ is well defined by \eqref{eq: a11}.

In Lemma \ref{lem: a1}, by the coarea formula, we show that $\Omega\cap\{w_i=t\}$ has locally finite $\mathcal H^{n-1}$-measure
for a.e. $t\in\mathbb R$ (see \eqref{eq: 2.19}).  By the implicit function theorem, we get that  $\Omega \cap \{w_i=t\} \cap \{\nabla w_i \ne0\}$ can be covered
by countably many graphs of $C^{1,\alpha}$ functions for some $\alpha\in(0,1)$ (see \eqref{eq: a12}).
Combining this with \eqref{eq: 2.20}, we obtain that $\Omega \cap \{w_i=t\}$ is countably $(n-1)$-rectifiable for a.e. $t\in\mathbb R$,
with approximate tangent plane $\nabla w_i(x)^\perp$ at $\mathcal H^{n-1}$-a.e. $x\in \Omega \cap\{w_i=t\}$.
Thus we can associate to each function $w_i=\Phi(u_i)$ a varifold $V_i$ defined by \eqref{eq: 2.21}.

\medskip

\noindent\textbf{(ii) Establishing a local Modica-type estimate for $P_\varepsilon$ in $\Omega$.}

Let $u(y):= u_\varepsilon(\varepsilon y)$ on $\varepsilon^{-1} \Omega$,
where $\varepsilon^{-1}\Omega:=\{y\in \mathbb R^n : \varepsilon y \in\Omega\}$.
Define
\[
Q:=\frac{p-1}{p} |\nabla u|^p -F(u) - G(u), \qquad  P:=\frac{p-1}{p} |\nabla u|^p -F(u),
\]
where $G \in C^2([-1,1])$ will be fixed later. Following the calculations in \cite[proof of Theorem 2.2]{CGS94}, we obtain (see \eqref{eq: 3.10})
\begin{equation}\label{eq: a13}
a_{ij} Q_{ij} - \frac{p F'(u)+ 2(p-1)G'}{|\nabla u|^2} \nabla u \cdot \nabla Q \ge (p-1) \left( G' F'(u)+ (G')^2 - G'' |\nabla u|^p \right)
\end{equation}
in the sense of distributions on $\{\nabla u \ne0\}$,  where $a_{ij}:=|\nabla u|^{p-2} \delta_{ij} + (p-2)|\nabla u|^{p-4} u_i u_j$.

Let $r\ge R>0$ and choose $x_0$ such that $B_{r+R}(x_0)  \subset\subset \varepsilon^{-1}\Omega$.
Suppose that $P\le M$ in $B_{r+R}(x_0)$, where $M$ satisfies \eqref{eq: 3.11}.
By choosing suitable functions $G$ and $\zeta$, from \eqref{eq: 3.10}, we obtain \eqref{eq: 3.22}.
Then, arguing by contradiction and applying the strong maximum principle to $\psi= P-G(u) + M \zeta$, we obtain (see \eqref{eq: 3.24})
\[
\sup_{B_r(x_0)} P \le 2A \left(\frac{M}{R}\right)^{\frac{p}{p+1}},
\]
where $A=A(n,p,F)>1$ is chosen in \eqref{eq: 3.21}. By iterating the estimate \eqref{eq: 3.24}, we obtain a local Modica-type estimate 
\eqref{eq: 3.27} for $P$. Rescaling back, for every compact $K \subset\subset \Omega$, we obtain the local Modica-type estimate for 
$P_\varepsilon$ (see \eqref{eq: a14})
\[
\|(P_\varepsilon)_+\|_{L^\infty(K)} \le C_K \varepsilon^{b_N-1} = C_K \varepsilon^{\alpha_p} \qquad 0<\varepsilon\le\varepsilon_K,
\]
where $\alpha_p=b_N-1>0$ and $C_K,\varepsilon_K>0$ depend only on $n,p,F$ and $\operatorname{dist}(K,\mathbb R^n\setminus\Omega)$.

\medskip

\noindent\textbf{(iii) Establishing pointwise and integral estimates of $e_i$
in the region where $u_i$ is close to $\pm1$.}
Let $u_\varepsilon$ be a weak solution of \eqref{eq: 1.2}, and let $D$ be a connected component of $\Omega\cap \{|u_\varepsilon|>1-b_*\}$,
and set $v_\varepsilon:= 1-|u_\varepsilon|$ in $D$.  By \eqref{eq: 1.2} and \eqref{eq: 2.3}, we obtain
\[
c_0 \varepsilon^{-p} v_\varepsilon^{m-1} \le \Delta_p v_\varepsilon \le C_0 \varepsilon^{-p} v_\varepsilon^{m-1}  \qquad \text{in }D
\]
in the weak sense, where $b_*=\frac{\bar d_F}{2}$. In Lemma \ref{lem: 3.7}, by constructing suitable radial
functions and applying the comparison principle, we obtain (see \eqref{eq: 3.41})
\[
v_\varepsilon(x) \le \bar C b_* \Psi_{m,p} \left(\frac{d_D(x)}{\varepsilon}\right) \qquad x\in D,
\]
where $d_D(x)=\operatorname{dist}(x, \partial D)$ and $\Psi_{m,p}$ is defined in \eqref{eq: 3.40}.
Combining \eqref{eq: 3.41} with a scaling argument (see \eqref{eq: 3.54}) and the interior gradient estimate given by \eqref{eq: 2.14},
we obtain (see \eqref{eq: 3.42})
\[
\frac{\varepsilon^{p-1}}{p} |\nabla u_\varepsilon(x)|^p + \frac{F(u_\varepsilon(x))}{\varepsilon}
\le \frac{\bar C}{\varepsilon} \left[ 1+ \left(\frac{\varepsilon}{d_D(x)}\right)^p \right]\left[\Psi_{m,p} \left(\frac{d_D(x)}{\varepsilon}\right)\right]^m  \qquad\text{in }D.
\]

To obtain the integral estimate, in Lemma \ref{lem: 5.1}, we use the convexity of $F$ near $\pm1$, which implies
\[
F(t)\le -F'(t)(1-t) \qquad\text{for } 1- \bar d_F \le t \le 1.
\]
Multiplying both sides of \eqref{eq: 2.4} by the test function $\eta H(u_i)$ (see \eqref{eq: 5.4}), integrating by parts and using
the above inequality together with Young's inequality, we obtain \eqref{eq: 5.6}.
Then \eqref{eq: 5.6}, applied to both $u_i$ and $-u_i$,  yields for $0< \varepsilon_i \le 1$ (see \eqref{eq: 5.2})
\[
E_{\varepsilon_i}(u_i; B_1\cap\{|u_i|\ge 1-b\}) \le C_*b  \qquad\text{for } 0< b \le \bar d_F/2,
\]
where $C_*$ is independent of $b$, $\varepsilon_i$ and $u_i$.

\medskip

\noindent\textbf{(iv) Replacing the separation property \eqref{eq: d13} by an energy estimate \eqref{eq: 5.20} when $1<m<p$.}
Let $I$ be a connected component of $\{|h|<1\}$, where $h$ is a one-dimensional $C^1$ solution of $|h'|^p = \frac{p}{p-1}F(h)$ in $\mathbb R$.
Since $F>0$ on $(-1,1)$, we have $|h'| >0$ on $I$, and hence $h$ is strictly monotone on $I$.
By separation of variables and \eqref{eq: 2.3}, we obtain
\[
|I| \le \int_{-1}^{1} \left(\frac{p}{p-1} F(t)\right)^{-\frac{1}{p}}\, \mathrm{d}t < \infty \qquad\text{for } 1<m<p.
\]
Moreover, since $h$ is strictly monotone on each connected component of $\{|h|<1\}$, distinct points of $\{h=t\}$ for $t\in(-1,1)$
belong to distinct connected components of $\{|h|<1\}$. Hence, on each such component $I$, $h$ connects $-1$ and $1$, and we have
\[
\int_I \left(\frac{1}{p} |h'|^p + F(h) \right) \,\mathrm{d}t =\sigma.
\]

By the above properties, in Proposition \ref{prop: 5.5}, instead of obtaining the separation property \eqref{eq: d13} for all points of
$Y\subset T^{-1}(0) \cap U \cap \{u_\varepsilon=u_\varepsilon(0)\}$, we divide $Y$ into subsets $\mathcal{C}_y$ ($y\in Y'$), where $Y'\subset Y$,
and choose a radius $\varepsilon \le a \le \varepsilon L$ such that
\[
\operatorname{diam} \mathcal{C}_y \le \frac{\kappa a}{2} \qquad \text{for } y\in Y' \qquad\text{and}\qquad |y-z|> 3a \qquad\text{for } y,z\in Y', \, y\ne z.
\]
For each $y\in Y'$, we estimate the energy corresponding to all points of $\mathcal{C}_y$ in a single ball $B_a(y)$, rather than
choosing a ball centered at each point of $\mathcal{C}_y$.  More precisely, rescaling back in \eqref{eq: 5.21},  we obtain
\[
\frac{1}{\omega_{n-1} a^{n-1}} \int_{B_a(y)} e_\varepsilon(x) \,\mathrm{d}x \ge \#\mathcal{C}_y\,\sigma - \frac{s}{N}   \qquad\text{for } y\in Y',
\]
where $N$ is a positive integer such that $\#Y\le N$ and $s\in(0,1)$ is arbitrarily small. Summing over $y\in Y'$ and using the fact that $\sum\limits_{y\in Y'} \#\mathcal{C}_y = \#Y$, we obtain the energy estimate (see \eqref{eq: 5.20})
\[
\sum_{y\in Y'} \frac{1}{a^{n-1}} \int_{B_a(y)} e_\varepsilon (x) \,\mathrm{d}x \ge \omega_{n-1}\left(\#Y \sigma-s\right).
\]
This allows us to apply Lemma \ref{lem: 5.3} to $Y'$ in the proof of the integrality of the limit varifold.

\medskip

The rest of the paper is organized as follows. In Section 2, we collect some preliminaries and construct the associated varifolds.
In Section 3, we derive a local Modica-type estimate for $P_\varepsilon$ in $\Omega$, the energy monotonicity formula and
the decay estimates of $u_\varepsilon$ near $\pm1$.
In Section 4, we show that the limit varifold $V$ is stationary and rectifiable.
In Section 5, we establish the integrality of the limit varifold $V$ and complete the proofs of our main results.

\section{Preliminaries}\label{sec: 2}

In this section, we introduce some notation and recall several preliminary results. For $a\in \mathbb R^n$ and $r>0$, set
\[
B_r(a):=\{x \in\mathbb R^n : |x-a|<r\}, \qquad B_r:=B_r(0).
\]
Let $\omega_k$ denote the volume of the unit ball in $\mathbb R^k$.
Let $C$ denote a positive constant that may change from line to line.

\Needspace{6\baselineskip}
\subsection{Easy consequences of Assumption \ref{ass: 1.1}}\label{subsec: 2.1}

Let $\{u_i\}_{i=1}^\infty$ be a sequence of $W^{1,p}_{\mathrm{loc}}(\Omega)$ that satisfies Assumption \ref{ass: 1.1}.
We now discuss a few immediate consequences. 

For $q=\frac{p}{p-1}$, set
\begin{equation}\label{eq: 2.6}
\Phi(t):= \int_0^t (qF(s))^\frac{1}{q} \,\mathrm{d}s,
\end{equation}
and define new functions $w_i:= \Phi(u_i)$ for each $i$. By the Young's inequality and \eqref{eq: 2.5}, we obtain
\begin{equation}\label{eq: 2.7}
\int_{\Omega} |\nabla w_i| \,\mathrm{d}x  =\int_{\Omega} (qF(u_i))^{1/q}|\nabla u_i|  \,\mathrm{d}x
\le \int_{\Omega} \frac{\varepsilon_i^{p-1}}{p} |\nabla u_i|^p + \frac{F(u_i)}{\varepsilon_i}  \,\mathrm{d}x
\le E_0,
\end{equation}
where $E_0$ is as in \eqref{eq: 2.5}.  It follows from \eqref{eq: 2.6} that $\Phi(-1) \le w_i=\Phi(u_i) \le \Phi(1)$. So, we have
\begin{equation}\label{eq: 2.8}
\|w_i\|_{BV(\Omega)}: =\int_{\Omega} |w_i| \,\mathrm{d}x + \int_{\Omega} |\nabla w_i| \,\mathrm{d}x  \le |\Omega| \max\{|\Phi(-1)|,|\Phi(1)|\} + E_0 <\infty.
\end{equation}
By the compactness theorem \cite[Theorem 5.5]{EG15} and lower semicontinuity \cite[Theorem 5.2]{EG15} for bounded variation functions,
there exists a subsequence also denoted by $w_i$ and an almost everywhere pointwise limit $w_\infty$ such that
\begin{equation}\label{eq:2.9}
\lim_{i\to\infty} \int_{\Omega} |w_i-w_\infty| \, \mathrm{d}x = 0
\qquad \text{and} \qquad   |D w_\infty|(\Omega) \leq \liminf_{i\to\infty} \int_{\Omega} |\nabla w_i| \, \mathrm{d}x,
\end{equation}
where $|D w_\infty|$ is the total variation of the vector-valued Radon measure $D w_\infty$.

Let $\Phi^{-1}$ be the inverse of $\Phi$ and let $u_\infty:= \Phi^{-1}(w_\infty)$. Then, by \eqref{eq:2.9}, we get $u_i \to u_\infty$ almost everywhere on $\Omega$.
This combining with the dominated convergence theorem implies
\begin{equation}\label{eq: 2.10}
\|u_i-u_\infty\|_{L^1(\Omega)} \to 0 \qquad\text{as }i\to\infty.
\end{equation}
Moreover, by Fatou's Lemma and \eqref{eq: 2.5}, one has
\[
0 \le \int_\Omega F(u_\infty) \,\mathrm{d}x \le \liminf_{i\to\infty} \int_\Omega F(u_i) \,\mathrm{d}x \le \lim_{i\to\infty} \varepsilon_i E_0=0.
\]
This combining with \eqref{eq: 2.2} shows that $u_\infty=\pm1$ a.e. on $\Omega$. From the base result of bounded  variation functions (see \cite{EG15}), we have
\begin{equation}\label{eq: 2.11}
\|\partial \{u_\infty (x)=1\}\|(\Omega) = \frac{1}{2} |D u_\infty|(\Omega)
=\frac{1}{\sigma} |D w_\infty|(\Omega)  \le \frac{E_0}{\sigma},
\end{equation}
where $\sigma = \int_{-1}^1 (qF(s))^{1/q} \,\mathrm{d}s$ and $\|\partial E\|=|D \chi_E|$ denotes the perimeter of $E$ in the measure theoretric sense.
By \eqref{eq: 2.11}, we obtain that the sets $\{u_\infty(x)=\pm1\}$ have finite perimeter in $\Omega$. By the structure theorem for sets of finite perimeter \cite[Theorem 5.15]{EG15}, we have
\begin{eqnarray}\label{eq: d11}
\|\partial \{u_\infty=1\}\| = \mathcal H^{n-1}\lfloor_{\partial_*\{u_\infty=1\}}  \qquad\text{in }\Omega,
\end{eqnarray}
where $\partial_*\{u_\infty=1\}$ is the reduced boundary of $\{u_\infty=1\}$ (see \cite[Definition 5.4]{EG15}).

In summary, we have the following Proposition.
\begin{prop}
Let a family $\{u_i\}_{i=1}^{\infty}$ be as in Assumption \ref{ass: 1.1}. Taking a subsequence if necessary, we have
\[
u_{i}\to u_\infty \in \text{BV }(\Omega;\{\pm1\})\, \text{a.e. and }\,\, |D u_\infty|(\Omega) \le \frac{2}{\sigma} E_0.
\]
\end{prop}

For each $u_i$ in Assumption \ref{ass: 1.1}(B), set $u(y):= u_i(\varepsilon_i y)$. Then $u$ satisfies the following equation
\begin{equation}\label{eq: 2.12}
 \Delta_p u=F'(u), \qquad |u|\le 1 \quad\text{in } \varepsilon_i^{-1} \Omega,
\end{equation}
where $\varepsilon_i \in(0,1)$, $\Omega \subset \mathbb{R}^n$ is a bounded open set with Lipschitz boundary $\partial \Omega$ and
write $\varepsilon_i^{-1}\Omega:=\{y: \varepsilon_i y \in\Omega\}$. By the regularity theory (see \cite{DiB83,GT01,Tol84}), we have
\begin{equation}\label{eq: 2.13}
u \in C_{loc}^{1, \alpha}(\varepsilon_i^{-1} \Omega) \cap C_{loc}^{2, \alpha}(\varepsilon_i^{-1} \Omega \cap\{\nabla u \neq 0\}),
\end{equation}
for same $\alpha \in (0,1)$. Since $\|F'\|_{L^\infty([-1,1])} < \infty$ and $|u|\le 1$, for every $K \subset\subset \Omega$ and all sufficiently large $i$,
we also have (see \cite{DiB83,EFMS2022,Tol84})
\begin{equation}\label{eq: 2.14}
 \|u\|_{C^{1,\alpha}(\varepsilon_i^{-1} K)}\le C_*,
\end{equation}
where $C_*=C(n,p,\|F'\|_{L^\infty([-1,1])})$ is independent of $i$ and $K$.

\Needspace{6\baselineskip}
\subsection{The associated varifolds}\label{subsec: 2.2}

In this subsection, we recall the notation of the varifold and associate to each solution of \eqref{eq: 2.4} in a varifold in a natural way.
We refer to \cite{All72,Sim83} for the detailed explanation on the varifold.

Let $G(n,n-1)$ denote the Grassmannian, namely, the space of unoriented $(n-1)$-dimensional subspaces of $\mathbb R^n$.
We also regard $S\in G(n,n-1)$ as representing the orthogonal projection of $\mathbb R^n$ onto $S$, and write $A\cdot B=\operatorname{trace}(A^t\circ B)$
for $A,B\in G(n,n-1)$. Let $G_{n-1}(\Omega):=\Omega\times G(n,n-1)$ be the product space endowed with the product topology.
We say that $V$ is an $(n-1)$-dimensional varifold in $\Omega\subset\mathbb R^n$ if $V$ is a Radon measure on $G_{n-1}(\Omega)$.
Convergence in the varifold sense means convergence in the usual sense of Radon measure.
Let $\mathbb V_{n-1}(\Omega)$ denote the set of all $(n-1)$-dimensional varifolds in $\Omega$. For $V\in \mathbb V_{n-1}(\Omega)$,
let the weight $\|V\|$ be the Radon measure in $\Omega$ defined by
\begin{equation}\label{eq: 2.15}
\|V\|(A):=V\bigl(\{(x,S)\mid x\in A,\ S\in G(n,n-1)\}\bigr)
\end{equation}
for each Borel set $A\subset \Omega$. We call $V\in \mathbb V_{n-1}(\Omega)$ rectifiable if there exist an $\mathcal H^{n-1}$-measurable countably $(n-1)$-rectifiable
set $M\subset\Omega$ (see \cite{Sim83}) and a locally $\mathcal H^{n-1}$-integrable function $\theta$ defined on $M$ such that
\begin{equation}\label{eq: 2.16}
V(\Psi)=\int_M\Psi(x,T_xM)\theta(x)\,\mathrm{d}\mathcal H^{n-1}(x)
\qquad\text{for } \Psi\in C_c(G_{n-1}(\Omega)).
\end{equation}
Here $T_x M$ is the approximate tangent plane of $M$ at $x$ which exists $\mathcal H^n$-almost everywhere on $M$ and we say $\theta$ the density of $V$.
If $\theta\in\mathbb N$ for $\mathcal H^{n-1}$-almost every $x\in M$, we say $V$ is integral varifold.

For $V\in\mathbb V_{n-1}(\Omega)$, we define the  first variation of $V$ by
\begin{equation}\label{eq: 2.17}
 \delta V(g):=\int_{G_{n-1}(\Omega)}Dg(x)\cdot S\,\mathrm{d}V(x,S)
\end{equation}
for any vector field $g\in C_c^1(\Omega;\mathbb R^n)$. We say that $V$ is stationary if $\delta V(g)=0$ for any vector field $g\in C_c^1(\Omega;\mathbb R^n)$.
We define the total variation $\|\delta V(g)\|(U)$ by
\[
\|\delta V\|(U):=\sup\{ |\delta V(g)|:g\in C_c^1(U;\mathbb R^n),\ \|g\|_\infty\le1 \}
\]
whenever $U\subset\Omega$ is open set. If $\|\delta V\|$ is locally finite, one can regard it as a Radon measure.

If $\|\delta V\|$ is a Radon measure and is absolutely continuous with respect to $\|V\|$, we define the generalized mean curvature vector $H$ of $V$ by
\[
\delta V(g) = -\int_\Omega g\cdot H \,\mathrm{d}\|V\| \qquad\text{for }g \in C_c^1(\Omega;\mathbb R^n),
\]
where $H$ is defined $\|V\|$-a.e. in $\Omega$.

From \eqref{eq: 2.13}, we have $u_i\in C^{1,\alpha}_{\mathrm{loc}}(\Omega)$ for some $\alpha\in(0,1)$. Together with $|u_i|\le1$ and
the definition of $\Phi$ implies $w_i=\Phi(u_i)\in C^{1,\alpha}_{\mathrm{loc}}(\Omega)$. This regularity of $w_i$ is insufficient for a direct
application of Sard's theorem to the level sets $\{w_i=t\}\subset\Omega$ for $t\in\mathbb R$, as in the construction of \cite{HT00}.
In order to associate a varifold $V_i$ with each function $w_i$, we need the following Lemma.

\begin{lem}\label{lem: a1}
Under Assumption \ref{ass: 1.1}, set $w_i=\Phi(u_i)$, where $\Phi$ is defined by \eqref{eq: 2.6}.
Then, for each $i$ and almost every $t\in\mathbb R$, the level set $\Omega\cap\{w_i=t\}$ is countably $(n-1)$-rectifiable,
has locally finite $\mathcal H^{n-1}$ measure, and has approximate tangent plane $\nabla w_i(x)^\perp$ at $\mathcal H^{n-1}$-almost every point.
\end{lem}

\begin{proof}
Since $w_i\in C^{1,\alpha}_{\mathrm{loc}}(\Omega)$ for some $\alpha\in(0,1)$, by the coarea formula \cite[Theorem 3.10]{EG15},
for every compact $K\subset\subset\Omega$ we have
\begin{equation}\label{eq: 2.18}
\int_{\mathbb R}\mathcal H^{n-1} \bigl(K\cap\{w_i=t\}\cap\{\nabla w_i=0\}\bigr)\,\mathrm{d}t =
\int_{K\cap\{\nabla w_i=0\}}|\nabla w_i|\,\mathrm{d}x =0,
\end{equation}
and
\begin{equation}\label{eq: 2.19}
\int_{\mathbb R}\mathcal H^{n-1} (K\cap\{w_i=t\})\,\mathrm{d}t =\int_K|\nabla w_i|\,\mathrm{d}x<\infty.
\end{equation}
Consequently, for each compact $K\subset\subset\Omega$ and almost every $t\in\mathbb R$, the set $K\cap\{w_i=t\}$ has finite $\mathcal H^{n-1}$ measure
and $K\cap\{w_i=t\}\cap\{\nabla w_i=0\}$ is $\mathcal H^{n-1}$-null.

Fix $i$. For any $j\in\mathbb N$, set
\[
 K_j:=\left\{x\in\Omega:
 |x|<j,\quad
 \operatorname{dist}(x,\mathbb R^n\setminus\Omega)
 \ge\frac{1}j\right\},
\]
with $\operatorname{dist}(x,\varnothing)=+\infty$. Then each $\overline{K_j}$ is a compact subset of $\Omega$, and
\[
\overline{K_j}\subset\operatorname{int}K_{j+1}
\qquad \Omega=\bigcup_{j=1}^{\infty} K_j.
\]
Let $N_i:=\bigcup_{j=1}^{\infty}N_{i,j}$, where $ N_{i,j}$ is defined by
\[
\begin{aligned}
 N_{i,j}:={}& \left\{t\in\mathbb R: \mathcal H^{n-1}(\overline{K_j}\cap\{w_i=t\}) =\infty\right\}\\
 &\qquad\qquad\cup \left\{t\in\mathbb R: \mathcal H^{n-1} (\overline{K_j}\cap\{w_i=t\}\cap\{\nabla w_i=0\}) >0\right\}.
\end{aligned}
\]
Applying \eqref{eq: 2.18} and \eqref{eq: 2.19} to $\overline{K_j}$, we obtain
$\mathcal L^1(N_{i,j})=0$. Hence, we have $\mathcal L^1(N_i)=0$.

Fix $t\in\mathbb R\setminus N_i$ throughout the following proof. For every compact $K\subset\subset\Omega$, there exists a large $j$ such that  $K\subset K_j$.
So, by \eqref{eq: 2.19}, we have
\[
 \mathcal H^{n-1}(K\cap\{w_i=t\})
 \le\mathcal H^{n-1}(\overline{K_j}\cap\{w_i=t\})
 <\infty.
\]
Hence $\Omega\cap\{w_i=t\}$ has locally finite $\mathcal H^{n-1}$ measure. Moreover, by \eqref{eq: 2.18}, we get
\begin{equation}\label{eq: 2.20}
\begin{aligned}
 \mathcal H^{n-1} (\Omega\cap\{w_i=t\}\cap\{\nabla w_i=0\})
 \le
 \sum_{j=1}^{\infty}\mathcal H^{n-1} (\overline{K_j}\cap\{w_i=t\}\cap\{\nabla w_i=0\})
 =0.
\end{aligned}
\end{equation}

For each $x_0\in\Omega\cap\{w_i=t\}\cap\{\nabla w_i\ne0\}$, the implicit function theorem implies that
there exists a ball $B_{r_{x_0}}(x_0) \subset\subset\Omega\cap \{\nabla w_i\ne0\}$ such that,
after a possible permutation of coordinates, $B_{r_{x_0}}(x_0)\cap\{w_i=t\}$ is the graph of a $C^{1,\alpha}$ function of $n-1$ variables.
Since $\mathbb R^n$ has a countable basis, we may select at most countably many of the above balls, denoted by $B_{r_k}(x_k)$, such that
\begin{equation}\label{eq: a12}
 \overline{B_{r_k}(x_k)} \subset\Omega\cap\{\nabla w_i\ne0\}
 \quad\text{and}\quad
 \Omega\cap\{w_i=t\}\cap\{\nabla w_i\ne0\} =\bigcup_{k} \bigl(B_{r_k}(x_k)\cap\{w_i=t\}\bigr).
\end{equation}
Combining this with \eqref{eq: 2.20} implies that $\Omega\cap\{w_i=t\}$ is countably $(n-1)$-rectifiable.

On each graph, differentiating $w_i=t$ identifies the tangent plane as
\[
 \{\zeta\in\mathbb R^n:\nabla w_i(x)\cdot\zeta=0\}
 =\nabla w_i(x)^\perp.
\]
Combining this with \eqref{eq: 2.20}, we obtain that $\nabla w_i(x)^\perp$ is the approximate tangent plane of $\Omega\cap\{w_i=t\}$
at $\mathcal H^{n-1}$-almost every point. Since $\mathcal L^1(N_i)=0$ and $i$ was arbitrary, the proof is complete.
\end{proof}

For a countably $(n-1)$-rectifiable set $M\subset\Omega$ with locally finite $\mathcal H^{n-1}$ measure,
let $v(M)$ denote the varifold in \eqref{eq: 2.16} with $\theta=1$.
By Lemma \ref{lem: a1}, for each $i$ and almost every $t\in\mathbb R$, we have
\begin{equation}\label{eq: a11}
 v(\Omega\cap\{w_i=t\})(U)  =\mathcal H^{n-1}\!\left( \left\{x\in\Omega\cap\{w_i=t\}\cap\{\nabla w_i\ne0\}: (x,\nabla w_i(x)^\perp)\in U\right\}\right)
\end{equation}
for every Borel set $U\subset G_{n-1}(\Omega)$.

By Lemma \ref{lem: a1}, we associate to each function $w_i$ a varifold $V_i\in\mathbb V_{n-1}(\Omega)$ defined by
\begin{equation}\label{eq: 2.21}
 V_i(U):=\int_{\Phi(-1)}^{\Phi(1)}
 v(\Omega\cap\{w_i=t\})(U)\,\mathrm{d}t
\end{equation}
for each Borel set $U\subset G_{n-1}(\Omega)$. Hence
\begin{equation}\label{eq: 2.22}
V_i(\Psi)= \int_{\Omega\cap\{\nabla w_i\ne0\}}
\Psi\bigl( x,\nabla w_i(x)^\perp \bigr) |\nabla w_i|\,\mathrm{d}x,
\qquad \Psi\in C_c(G_{n-1}(\Omega)).
\end{equation}
By the coarea formula \cite[Theorem 3.11]{EG15}, $V_i$ is a Radon measure with weight
\begin{equation}\label{eq: 2.23}
 \|V_i\|(A)
 =\int_{\Phi(-1)}^{\Phi(1)} \mathcal H^{n-1}(A\cap\{w_i=t\}) \,\mathrm{d}t
 =\int_A |\nabla w_i| \,\mathrm{d}x
\end{equation}
for each Borel set $A\subset\Omega$. By \eqref{eq: 2.17}, \eqref{eq: 2.21}, and the coarea formula, for each $g\in C_c^1(\Omega;\mathbb R^n)$ we obtain
\begin{equation}\label{eq: 2.24}
\begin{aligned}
 \delta V_i(g)
 &=\int_{G_{n-1}(\Omega)} Dg(x)\cdot S\,\mathrm{d}V_i(x,S)\\
 &=\int_{\Phi(-1)}^{\Phi(1)} \int_{\Omega\cap\{w_i=t\}} Dg(x)\cdot \bigl(I-\bar\nu_i(x)\otimes\bar\nu_i(x)\bigr) \,\mathrm{d}\mathcal H^{n-1}(x)\,\mathrm{d}t\\
 &=\int_{\Phi(-1)}^{\Phi(1)} \int_{\Omega\cap\{w_i=t\}} \bigl(\operatorname{div}g -\bar\nu_i\cdot(Dg\,\bar\nu_i)\bigr) \,\mathrm{d}\mathcal H^{n-1}\,\mathrm{d}t\\
 &=\int_\Omega \bigl(\operatorname{div}g -\bar\nu_i\cdot(Dg\,\bar\nu_i)\bigr) |\nabla w_i|\,\mathrm{d}x,
\end{aligned}
\end{equation}
where $\bar\nu_i:=\nabla w_i/|\nabla w_i|$ on $\{\nabla w_i\ne0\}$, $\bar\nu_i:=0$ on $\{\nabla w_i=0\}$, $I$ denotes $(n\times n)$-identity matrix
and $\otimes$ is the tensor product of two vectors.

\section{Local monotonicity formula}
\label{sec: 3}

\subsection{The local Modica-type estimate  for \texorpdfstring{$P_\varepsilon$}{P-epsilon}}\label{subsec: 3.1}

In the case of the classical Allen--Cahn equation, Modica's inequality \cite{Mod85} plays a key role in studying phase transition layers in \cite{HT00}.
For the quasilinear Allen--Cahn equation, we need a local Modica-type estimate of the form \eqref{eq: 3.2} under Assumption \ref{ass: 1.1}$(A)$.
We are not aware of a reference for such an estimate under these assumptions. 
Following the ideas in \cite[Lemma 3.6]{HT00} and \cite[Theorem 2.2]{CGS94}, we obtain the following proposition.

\begin{prop}\label{prop: 3.2}
Let $p>1$ and suppose that $F$ satisfies Assumption \ref{ass: 1.1}(A). Let $\Omega \subset \mathbb R^n$ be open  and
let $u_\varepsilon \in W^{1,p}_{\mathrm{loc}}(\Omega)$ be a weak solution of \eqref{eq: 1.2} with $|u_\varepsilon|\le 1$. Define
\begin{equation}\label{eq: 3.1}
 P_\varepsilon :=\frac{p-1}{p} \varepsilon^{p-1} |\nabla u_\varepsilon|^p - \frac{F(u_\varepsilon)}{\varepsilon} \qquad \text{in }\Omega.
\end{equation}
Then there exists $\alpha_p>0$, depending only on $p$, such that for every compact $K \subset\subset \Omega$ there are constants $C_K, \varepsilon_K >0$,
depending only on $n,p,F$ and $\operatorname{dist}(K, \mathbb R^n\setminus\Omega)$, for which
\begin{equation}\label{eq: 3.2}
\|(P_\varepsilon)_+\|_{L^\infty(K)} \le C_K \varepsilon^{\alpha_p}  \qquad \text{for } 0<\varepsilon\le\varepsilon_K,
\end{equation}
where $f_+:=\max\{f,0\}$ and $f_-:=\max\{-f,0\}$.
\end{prop}

\begin{proof}
Let $u\in W^{1,p}_{\mathrm{loc}}(\widetilde\Omega)$ be a weak solution of
\begin{equation}\label{eq: 3.3}
 \Delta_p u=F'(u),\qquad |u|\le1
 \quad\text{in } \widetilde\Omega,
\end{equation}
where $\widetilde\Omega \subset \mathbb R^n$ be an open set. By \eqref{eq: 2.13}, for some $\alpha\in(0,1)$, we have
\begin{equation}\label{eq: 3.4}
u \in C^{1,\alpha}_{\mathrm{loc}}(\widetilde\Omega) \cap C^{2,\alpha}_{\mathrm{loc}}(\widetilde\Omega \cap \{\nabla u\ne0\}).
\end{equation}
Let $a:=(a_{ij})$, where
\[
a_{ij}:=|\nabla u|^{p-2} \delta_{ij} +(p-2)|\nabla u|^{p-4} u_i u_j \qquad\text{in } \widetilde\Omega \cap \{\nabla u\ne0\}.
\]
Set
\begin{equation}\label{eq: 3.5}
 P:=\frac{p-1}{p} |\nabla u|^p - F(u) \qquad\text{in } \widetilde\Omega.
\end{equation}
Throughout this proof, repeated indices are understood to be summed from $1$ to $n$.


For any $G\in C^2([-1,1])$, set $Q:= P - G(u)$ in $\widetilde\Omega$, with $G'$ and $G''$ evaluated at $u$. By \eqref{eq: 3.5}, we obtain
\begin{equation}\label{eq: 3.6}
\begin{aligned}
\nabla Q = \nabla P - G'\nabla u =(p-1) |\nabla u|^{p-2} D^2 u \,\nabla u - (F'(u)+G') \nabla u \qquad\text{in } \widetilde\Omega \cap \{\nabla u\ne0\}.
\end{aligned}
\end{equation}
By the definition of $a$ and \eqref{eq: 3.3}, we have
\begin{equation}\label{eq: 3.7}
\begin{aligned}
a_{ij}u_{ij}
&=\left( |\nabla u|^{p-2} \delta_{ij} + (p-2)|\nabla u|^{p-4} u_i u_j \right) u_{ij}\\
&=|\nabla u|^{p-2} \Delta u + (p-2) |\nabla u|^{p-4}  D^2 u [\nabla u,\nabla u]\\
&=\operatorname{div}(|\nabla u|^{p-2} \nabla u) =F'(u)  \qquad\text{in }\widetilde\Omega \cap\{\nabla u\ne0\}.
\end{aligned}
\end{equation}
Differentiating \eqref{eq: 3.7} with respect to $x_k$, we obtain
\begin{equation}\label{eq: 3.8}
a_{ij} u_{ijk} = F''(u) u_k - (\partial_k a_{ij}) u_{ij}  \qquad\text{in } \widetilde\Omega \cap\{\nabla u\ne0\},
\end{equation}
in the sense of distributions. From \eqref{eq: 3.6}, \eqref{eq: 3.7}, \eqref{eq: 3.8}, and the definition of $a$, we obtain
\begin{equation}\label{eq: 3.9}
\begin{aligned}
 a_{ij} Q_{ij} = & (p-1)|\nabla u|^{2p-4} |D^2u|^2 + 2(p-1)(p-2) |\nabla u|^{2p-8} \left( D^2u[\nabla u,\nabla u] \right)^2\\
 &-(p-1)(p-2) |\nabla u|^{2p-6} D^2u[\nabla u,\nabla u] \Delta u  -  F'(u)(F'(u)+G')\\
 &+(p-1) |\nabla u|^p F''(u) -(p-1) |\nabla u|^p (F''(u)+G'')\\
 =&(p-1)|\nabla u|^{2p-4} |D^2u|^2 + p(p-1)(p-2) |\nabla u|^{2p-8} \left( D^2u[\nabla u,\nabla u] \right)^2\\
 &-(p-1)(p-2) F'(u) |\nabla u|^{p-4} D^2u[\nabla u,\nabla u]\\
 &- F'(u)(F'(u)+G') - (p-1) G''|\nabla u|^p
 \qquad\qquad\text{in } \widetilde\Omega \cap\{\nabla u\ne0\},
\end{aligned}
\end{equation}
in the sense of distributions.  By the Cauchy--Schwarz inequality, $p>1$, and substituting \eqref{eq: 3.6} into \eqref{eq: 3.9}, we arrive at
\begin{equation}\label{eq: 3.10}
\begin{aligned}
&\operatorname{div}(a \nabla Q) -\left( \operatorname{div} a + \frac{pF'(u)+2(p-1)G'}{|\nabla u|^2} \nabla u \right) \cdot \nabla Q\\
&\qquad= a_{ij}Q_{ij} - \frac{pF'(u)+2(p-1)G'}{|\nabla u|^2} \nabla u \cdot \nabla Q\\
&\qquad \ge \frac{(p-1)(\nabla u\cdot\nabla Q)^2}{|\nabla u|^4} + \frac{|\nabla u|^2|\nabla Q|^2-(\nabla u\cdot\nabla Q)^2}{(p-1)|\nabla u|^4}\\
&\qquad\quad + (p-1)\left( G'F'(u) + (G')^2 - G'' |\nabla u|^p \right),  \qquad\text{in } \widetilde\Omega \cap\{\nabla u\ne0\},
\end{aligned}
\end{equation}
in the sense of distributions.

Fix $M_0>0$, to be chosen below. Let $r\ge R>0$ and choose $x_0$ such that $B_{r+R}(x_0) \subset\subset \widetilde\Omega$. Suppose that $M>0$ satisfies
\begin{equation}\label{eq: 3.11}
\begin{gathered}
P\le M \quad\text{in }B_{r+R}(x_0),  \qquad \text{and }\; R^{-p} \le M \le M_0,  \qquad \frac{M}{R} \le 1.
\end{gathered}
\end{equation}
By \eqref{eq: 3.5} and \eqref{eq: 3.11}, we have
\begin{equation}\label{eq: 3.12}
|\nabla u| \le \left( q(M_0+\|F\|_{L^\infty([-1,1])})\right)^{1/p},  \qquad\text{in } B_{r+R}(x_0).
\end{equation}
Choose $\zeta \in C_c^\infty(B_{r+R}(x_0))$ such that $\zeta=1$ on $B_r(x_0)$ and
\begin{equation}\label{eq: 3.13}
0 \le \zeta \le1,  \qquad |\nabla \zeta| \le C(n) R^{-1},  \qquad  |D^2 \zeta| \le C(n) R^{-2},
\end{equation}
where $C(n)>0$ depends only on $n$.

By Assumption \ref{ass: 1.1}, we obtain that $F$ has a positive minimum on $[-1+ \bar d_F, 1- \bar d_F]$.  Choose $k=k(p,F) \ge1$ such that
\begin{equation}\label{eq: 3.14}
k \ge \frac{2 \|F'\|_{L^\infty([-1,1])}}{q \min_{[-1+\bar d_F,1-\bar d_F]}F},
\end{equation}
where $\bar d_F$ is defined by Assumption \ref{ass: 1.1}, and $q=\frac{p}{p-1}$.   For a constant $A>1$ to be fixed below, let $\delta:=A(M/R)^{p/(p+1)}$ and define
\begin{equation}\label{eq: 3.15}
\begin{gathered}
G(t):= \delta \left(1 - \frac{\cosh(kt)}{2\cosh k}\right) \quad\text{for } -1 \le t \le1,
\qquad \psi:=Q+M\zeta \quad\text{in }B_{r+R}(x_0).
\end{gathered}
\end{equation}
By the definition of $G(t)$, we get $\delta/2 \le G \le \delta$ on $[-1,1]$.

Suppose, to the contrary, that $P(x) > 2\delta$ for some $x\in B_r(x_0)$. By \eqref{eq: 3.13} and \eqref{eq: 3.15}, we have
\[
\psi(x) = P(x)-G(u(x))+M > M+\delta ,  
\]
for some $x\in B_r(x_0)$. Since $\zeta \in C_c^\infty(B_{r+R}(x_0))$, we have $\zeta=0$ near $\partial B_{r+R}(x_0)$.
By \eqref{eq: 3.11} and $G \ge \delta/2$, it follows that $\psi \le M-\delta/2$ in a neighborhood of $\partial B_{r+R}(x_0)$ inside $B_{r+R}(x_0)$. Consequently,
\[
\emptyset \ne \{x\in B_{r+R}(x_0) : \psi(x)> M+\delta\} \subset\subset B_{r+R}(x_0).
\]
On $\{x\in B_{r+R}(x_0) : \psi(x)>M+\delta\}$, we have $Q=\psi - M \zeta>\delta$. Combining this with the definition of $P$, we obtain
\begin{equation}\label{eq: 3.16}
|\nabla u|^p = q (F(u)+P ) = q (F(u)+Q+G(u))> q (F(u)+\delta) \ge q\delta,
\end{equation}
on $\{x\in B_{r+R}(x_0) : \psi(x) > M+\delta\}$. By the definition of $G$ and $|u|\le 1$, we have
\begin{equation}\label{eq: 3.17}
\begin{gathered}
|G'(u)| = \frac{k\delta|\sinh(ku)|}{2\cosh k} \le\frac{k\delta}{2},\\
-G''(u) = \frac{k^2\delta\cosh(ku)}{2\cosh k} \ge k|G'|,  \qquad
-G''(u) \ge \frac{k^2\delta}{2\cosh k}
\end{gathered}
\end{equation}
in $B_{r+R}(x_0)$.

On $\{\psi>M+\delta\}$, if $|u|\ge1-\bar d_F$, then \eqref{eq: 2.3} and \eqref{eq: 3.15} imply $G'F'(u)\ge0$. If $|u|\le1-\bar d_F$, then \eqref{eq: 3.14}, \eqref{eq: 3.16} and \eqref{eq: 3.17} yield
\[
(G'F'(u))_ - \le \frac{-G''}{k} \|F'\|_{L^\infty([-1,1])} \le \frac{-G''}{2} |\nabla u|^p.
\]
Thus, we obtain
\begin{equation}\label{eq: 3.18}
G'F'(u) + (G')^2 - G'' |\nabla u|^p \ge (G'F'(u))_+ + c_F\delta |\nabla u|^p  \qquad\text{in }\{\psi>M+\delta\},
\end{equation}
where $c_F:=\frac{k^2}{4 \cosh k}>0$.
By the definition of $\delta$ and \eqref{eq: 3.11}, we get
\begin{equation}\label{eq: 3.19}
\begin{aligned}
\frac{M}{R^2 \delta^{1+\frac{2}{p}}} & = A^{-\frac{p+2}{p}}(M R^p)^{-\frac{1}{p+1}} \le A^{-\frac{p+2}{p}},\\
\frac{M}{R\delta^{1+\frac{1}{p}}}   & =A^{-\frac{p+1}{p}},     \qquad  \frac{M}{R\delta} = A^{-1} \left(\frac{M}{R}\right)^\frac{1}{p+1} \le A^{-1}.
\end{aligned}
\end{equation}
On $\{\psi > M + \delta\}\cap\{|u|\ge 1 - \bar d_F\}$, it follows from the definition of $G$ that
\[
G' F'(u)=|G'||F'(u)| \ge \frac{k \sinh(k(1-\bar d_F))}{2 \cosh k} \delta|F'(u)|.
\]
On $\{\psi > M+\delta\} \cap \{|u| \le1-\bar d_F\}$, \eqref{eq: 3.16} implies $|\nabla u|^p \ge q \min_{[-1+ \bar d_F, 1- \bar d_F]}F>0$.
Combining this with \eqref{eq: 3.13}, and \eqref{eq: 3.19}, we obtain
\begin{equation}\label{eq: 3.20}
\begin{aligned}
M |a_{ij} \zeta_{ij}| + & M \left| \frac{pF'(u)+2(p-1)G'}{|\nabla u|^2} \nabla u\cdot \nabla\zeta \right|
\le C|\nabla u|^{p-2}\frac{M}{R^2} +C_F(|F'(u)|+\delta) \frac{M}{R|\nabla u|}\\
&\qquad\le C_F \left( A^{-\frac{p+2}{p}}+A^{-\frac{p+1}{p}}+A^{-1} \right) \delta |\nabla u|^p + C_F A^{-\frac{p+1}{p}} (G'F'(u))_+,
\end{aligned}
\end{equation}
in $\{\psi>M+\delta\}$, where $C = C(n,p)>0$ and $C_F = C_F(n,p,F)>0$ are independent of $M,R,A$. Choose $A=A(n,p,F)>1$ such that
\begin{equation}\label{eq: 3.21}
C_F \left( A^{-\frac{p+2}{p}} + A^{-\frac{p+1}{p}} + A^{-1} \right) \le \frac{p-1}{2} c_F,  \qquad  C_F A^{-\frac{p+1}{p}} \le \frac{p-1}{2}.
\end{equation}
By \eqref{eq: 3.10}, \eqref{eq: 3.18}, and \eqref{eq: 3.20}, we obtain
\begin{equation}\label{eq: 3.22}
\begin{aligned}
a_{ij} \psi_{ij} - \frac{pF'(u)+2(p-1)G'}{|\nabla u|^2} & \nabla u \cdot \nabla\psi \ge \frac{p-1}{2} c_F \delta |\nabla u|^p + \frac{p-1}{2} (G'F'(u))_+\\
&\ge \frac{p-1}{2} c_F \delta |\nabla u|^p > 0 \qquad\quad \text{in } \{\psi > M+\delta\},
\end{aligned}
\end{equation}
in the sense of distributions, where $c_F = \frac{k^2}{4\cosh k}>0$ and $k$ is as in \eqref{eq: 3.14}.

By \eqref{eq: 3.4} and \eqref{eq: 3.12}, \eqref{eq: 3.16}, we get
\[
(q\delta)^{1/p} \le |\nabla u| \le \left(q(M_0+\|F\|_{L^\infty([-1,1])})\right)^\frac{1}{p}  \qquad\text{on } \overline{\{\psi>M+\delta\}}.
\]
Since $|u|\le1$, by \eqref{eq: 3.4}, we obtain $\nabla u(x)=0$ whenever $x\in \{x\in \widetilde\Omega : u(x)=\pm1\}$.
Thus $u(\overline{\{\psi>M+\delta\}}) \subset\subset (-1,1)$. By \eqref{eq: 3.4}, $a\in C^1$ and $\psi \in C^1\cap W^{1,2}$ on
a neighborhood of $\overline{\{\psi>M+\delta\}}$. The definition of $a$ implies, for every $\xi \in \mathbb R^n$,
\[
\min\{1,p-1\} |\nabla u|^{p-2} |\xi|^2 \le a_{ij} \xi_i \xi_j \le \max\{1,p-1\} |\nabla u|^{p-2} |\xi|^2    \qquad\text{on }\{\psi>M+\delta\}.
\]
Hence $a$ is bounded and uniformly elliptic on $\{\psi>M+\delta\}$, and
\[
\left\| \operatorname{div}a + \frac{pF'(u)+2(p-1)G'}{|\nabla u|^2} \nabla u \right\|_{L^\infty(\{\psi>M+\delta\})}  < \infty.
\]
From \eqref{eq: 3.22}, we get
\begin{equation}\label{eq: 3.23}
\begin{aligned}
\operatorname{div}(a \nabla\psi) & - \left( \operatorname{div}a + \frac{pF'(u)+2(p-1)G'}{|\nabla u|^2} \nabla u \right) \cdot \nabla\psi\\
&= a_{ij} \psi_{ij} -\frac{pF'(u)+2(p-1)G'}{|\nabla u|^2} \nabla u \cdot \nabla\psi > 0      \qquad\text{on }\{\psi>M+\delta\},
\end{aligned}
\end{equation}
in the sense of distributions. Since $\psi \in C^1\cap W^{1,2}$ in a neighborhood of $\overline{\{\psi > M + \delta\}}$ and attains a positive maximum in $\{\psi > M+\delta\}$,
the strong maximum principle \cite[Theorem 8.19]{GT01}, applied to $\psi$ in \eqref{eq: 3.23}, implies that $\psi$ is constant on
the connected component of $\{\psi > M+\delta\}$ containing a maximum point.
This implies
\[
0=a_{ij} \psi_{ij} - \frac{pF'(u)+2(p-1)G'}{|\nabla u|^2} \nabla u\cdot \nabla\psi
\]
in the sense of distributions on that component of $\{\psi > M+\delta\}$.  This contradicts \eqref{eq: 3.23}. Therefore, we obtain
\begin{equation}\label{eq: 3.24}
\sup_{B_r(x_0)}P \le 2 \delta \le 2A \left(\frac{M}{R}\right)^{\frac{p}{p+1}}=2A M^{\frac{p}{p+1}} R^{-\frac{p}{p+1}},
\end{equation}
where $A$ is chosen as in \eqref{eq: 3.21}, and $M$ and $R$ satisfy \eqref{eq: 3.11}.

By \eqref{eq: 2.14} and \eqref{eq: 3.12}, for every $x \in \{y\in \widetilde\Omega : \operatorname{dist}(y,\partial\widetilde\Omega)>3\}$,  we have
\[
|\nabla u(x)|\le C_*,
\]
where $C_*=C(n,p,\|F'\|_{L^\infty([-1,1])})>0$. Choose $M_0$ and $R_0$ so that
\begin{equation}\label{eq: 3.25}
M_0 \ge \max\left\{1, \frac{p-1}{p} C_*^p, (2A)^{p+1}\right\},  \qquad R_0 = \max\{3,M_0\}.
\end{equation}
Set
\begin{equation}\label{eq: 3.26}
b_j: = p \left(1-\left(\frac{p}{p+1}\right)^j\right)   \qquad j=0,1,2,\ldots.
\end{equation}
Then, we have $b_0=0$, $0\le b_j<p$, and $b_{j+1} = \frac{p(b_j+1)}{p+1}$. Since $p>1$, choose $N=N(p)$ satisfying $b_N>1$.

Let $R\ge R_0$ and suppose that $u$ solves \eqref{eq: 3.3} in $B_{(N+2)R}$. For every $x\in B_{(N+1)R}$, we have
\[
\operatorname{dist}(x, \partial B_{(N+2)R}) = (N+2)R-|x| > R \ge3.
\]
Hence $|\nabla u|\le C_*$ on $B_{(N+1)R}$. By \eqref{eq: 3.5} and \eqref{eq: 3.25}, we have
\begin{equation*}
P\le \frac{p-1}{p} |\nabla u|^p \le \frac{p-1}{p} C_*^p \le M_0 =M_0 R^{-b_0}. \quad\text{in }B_{(N+1)R}.
\end{equation*}
Assume that
\begin{equation}\label{eq: a15}
\sup_{B_{(N+1-j)R}} P \le M_0 R^{-b_j}
\end{equation}
holds for some integer $0\le j<N$. We prove that the estimate holds with $j$ replaced by $j+1$. Set $M=M_0R^{-b_j}$ and $r=(N-j)R$. Then, we have
\[
B_{r+R} = B_{(N+1-j)R} \subset\subset B_{(N+2)R}.
\]
Applying \eqref{eq: 3.24} with $x_0=0$, $M = M_0 R^{-b_j}$ and $r=(N-j)R$, together with \eqref{eq: 3.25} and \eqref{eq: 3.26}, yields
\[
\sup_{B_{(N-j)R}} P  \le 2A M_0^{\frac{p}{p+1}} R^{-\frac{p(b_j+1)}{p+1}} = 2A M_0^{\frac{p}{p+1}} R^{-b_{j+1}} \le M_0 R^{-b_{j+1}}.
\]
By induction, we obtain
\begin{equation}\label{eq: 3.27}
\sup_{B_{(N+1-j)R}}P\le M_0R^{-b_j}, \qquad \text{for } 0\le j\le N.
\end{equation}

Fix a compact set $K \subset\subset \Omega$ and set
\[
s:= \min\left\{ 1,\frac{1}{2} \operatorname{dist}(K, \mathbb R^n\setminus\Omega) \right\},
\]
with $s=1$ if $\Omega= \mathbb R^n$.
Then $B_s(x) \subset\subset \Omega$ for every $x\in K$. For $0< \varepsilon \le \frac{s}{(N+2)R_0}$, changing variables in \eqref{eq: 1.2} shows
that $u_\varepsilon(x + \varepsilon\, \cdot)$ satisfies \eqref{eq: 3.3} on $B_{\frac{s}{\varepsilon}}$. Apply \eqref{eq: 3.27} with $j=N$
and $R=\frac{s}{(N+2)\varepsilon} \ge R_0$.  By \eqref{eq: 3.1}, we obtain
\begin{equation}\label{eq: a14}
\varepsilon P_\varepsilon(x) = \frac{p-1}{p} \bigl|\nabla[u_\varepsilon(x+ \varepsilon\, \cdot)](0)\bigr|^p - F(u_\varepsilon(x))
\le M_0 \left(\frac{(N+2)\varepsilon}{s}\right)^{b_N}.
\end{equation}
Dividing by $\varepsilon$ proves \eqref{eq: 3.2} with
\[
\alpha_p=b_N-1>0,\qquad C_K = M_0 \left(\frac{N+2}{s}\right)^{b_N},  \qquad \varepsilon_K = \frac{s}{(N+2)R_0},
\]
where $\alpha_p,C_K,\varepsilon_K$ are independent of $x\in K$ and $u_\varepsilon$. This completes the proof.
\end{proof}

\begin{cor}\label{cor: 3.3}
Let $p>1$ and let $F$ satisfy Assumption \ref{ass: 1.1}$(A)$. If $u\in W^{1,p}_{\mathrm{loc}}(\mathbb R^n)$ is a weak solution of
\[
\Delta_pu=F'(u),\qquad |u|\le 1 \quad\text{in }\mathbb R^n,
\]
then, for every $x\in\mathbb R^n$, we have
\begin{equation}\label{eq: 3.28}
\frac{p-1}{p} |\nabla u(x)|^p \le F(u(x)).
\end{equation}
\end{cor}

\begin{proof}
Fix every $x_0 \in \mathbb R^n$ and let $u_\varepsilon(x):=u(x_0 + \varepsilon^{-1} x)$ for $\varepsilon>0$. Then, $u_\varepsilon$ is a weak solution of
\[
\varepsilon^{p-1} \Delta_p u_\varepsilon =\frac{F'(u_\varepsilon)}{\varepsilon}, \qquad |u_\varepsilon|\le 1 \quad\text{in }\mathbb R^n.
\]
Let $P_\varepsilon$ be defined by \eqref{eq: 3.1} for $u_\varepsilon$. By the regularity of $u_\varepsilon$,  we get $P_\varepsilon$ is continuous.
Applying Proposition \ref{prop: 3.2} in $B_2$ with $K=\overline{B_1}$, we obtain, for all sufficiently small $\varepsilon>0$,
\begin{equation}\label{eq: 3.29}
0 \le \left(\frac{p-1}{p}| \nabla u(x_0)|^p -F(u(x_0))\right)_+  =\varepsilon (P_\varepsilon(0))_+ \le  C \varepsilon^{1+\alpha_p},
\end{equation}
where $C=C(n,p,F)>0$ is independent of $\varepsilon$.
Since $x_0$ was arbitrary, letting $\varepsilon \to 0$ in \eqref{eq: 3.29} yields \eqref{eq: 3.28}. This completes the proof.
\end{proof}




\subsection{Local monotonicity formula}

Let $u_\varepsilon \in W^{1,p}_{\mathrm{loc}}(\Omega)$ be a weak solution of \eqref{eq: 1.2}. For each $B_r(x) \subset\subset \Omega$, let
\begin{equation}\label{eq: 3.30}
I(r,x):=\frac{1}{r^{n-1}} \int_{B_r(x)} \left(\frac{\varepsilon^{p-1}}{p} |\nabla u_\varepsilon|^p + \frac{F(u_\varepsilon)}{\varepsilon} \right) \mathrm{d}y
\qquad B_r(x) \subset\subset \Omega.
\end{equation}

\begin{lem}\label{lem: 3.4}
Assume $1<p<\infty$. Let $u_\varepsilon\in W^{1,p}_{\mathrm{loc}}(\Omega)$ be a weak solution of \eqref{eq: 1.2} in $\Omega$ with $|u_\varepsilon| \le 1$.
Then, for every $g\in C_c^1(\Omega;\mathbb R^n)$, we have
\begin{equation}\label{eq: 3.31}
\int_\Omega \left[ \left(\frac{\varepsilon^{p-1}}{p} |\nabla u_\varepsilon|^p  +\frac{F(u_\varepsilon)}{\varepsilon} \right) \operatorname{div}g
- \varepsilon^{p-1} |\nabla u_\varepsilon|^{p-2}  Dg[\nabla u_\varepsilon, \nabla u_\varepsilon] \right] \,\mathrm{d}x=0.
\end{equation}
\end{lem}

\begin{proof}
Fix $g = (g^1, g^2, \cdots, g^n) \in C_c^1(\Omega; \mathbb{R}^n)$ and $\delta > 0$, take $G_{\delta} \in C^\infty(\mathbb{R})$ satisfies
\[
G_{\delta}(t) = 0\quad \text{for } |t| \le \delta,\qquad
G_{\delta}(t) = 1\quad \text{for } |t| \ge 2\delta, \qquad
|G_{\delta}'(t)| \le 3/\delta \quad \text{for } t \in \mathbb{R}.
\]
Let $\xi_{\delta} : = (\nabla{u_{\varepsilon}} \cdot g)G_{\delta}(|\nabla{u_{\varepsilon}}|)$. From \eqref{eq: 2.13}, we get $\xi_{\delta} \in W^{1,p}_0(\Omega)$.
Mutltiply both sides of \eqref{eq: 1.2} by $\xi_{\delta}$. Then, after integration by parts, we get
\[
\int_{\Omega} \left(\varepsilon^{p-1}|\nabla{u_{\varepsilon}}|^{p-2} \nabla{u_\varepsilon} \cdot \nabla{\xi_{\delta}}
+ \frac{1}{\varepsilon} F'(u_{\varepsilon})\xi_{\delta}\right) \mathrm{d}y = 0.
\]
which together with the fact that $F'(u_{\varepsilon}) \nabla{u_{\varepsilon}} = \nabla F(u_{\varepsilon})$, we obtain
\begin{equation}\label{eq: 3.32}
\int_{\Omega} {\varepsilon^{p-1} |\nabla{u_{\varepsilon}}|^{p-2} \nabla{u_{\varepsilon}}\cdot\nabla{\xi_{\delta}}} \,\mathrm{d}y
= -\int_{\Omega}{\frac{1}{\varepsilon}(\nabla{F(u_{\varepsilon})} \cdot g)G_{\delta}(|\nabla{u_{\varepsilon}}|)} \,\mathrm{d}y.
\end{equation}
From the definition of $\xi_{\delta}$, we have
\begin{equation}\label{eq: 3.33}
\begin{aligned}
&\nabla{u_{\varepsilon}}\cdot\nabla{\xi_{\delta}}
= \nabla{u_{\varepsilon}}\cdot\nabla({(\nabla{u_{\varepsilon}} \cdot g)G_{\delta}(|\nabla{u_{\varepsilon}}|)}) \\
& = G_{\delta}(|\nabla{u_{\varepsilon}}|)\sum_{i,j=1}^{n}{(u_{\varepsilon,x_i,x_j}u_{\varepsilon,x_i}g^j+u_{\varepsilon,x_i}u_{\varepsilon,x_j}g^j_{x_i})}
+ (\nabla{u_{\varepsilon}} \cdot g)\frac{G_{\delta}'(|\nabla{u_{\varepsilon}}|)}{|\nabla{u_{\varepsilon}}|}
\sum_{i,j=1}^{n} u_{\varepsilon,x_i} u_{\varepsilon,x_j}u_{\varepsilon,x_i,x_j}.
\end{aligned}
\end{equation}
By the integration by parts, we obtain
\begin{align*}\label{eq: d5}
 & \int_{\Omega}{\varepsilon^{p-1}|\nabla{u_{\varepsilon}}|^{p-2}G_{\delta}(|\nabla{u_{\varepsilon}}|)\sum_{i,j=1}^{n}{u_{\varepsilon,x_i,x_j}u_{\varepsilon,x_i}g^j}}{\mathrm{d}y} \\
= & -\int_{\Omega}{\varepsilon^{p-1}\sum_{i,j=1}^{n}{(|\nabla{u_{\varepsilon}}|^{p-2}G_{\delta}(|\nabla{u_{\varepsilon}}|)u_{\varepsilon,x_i}g^j)_{x_j}u_{\varepsilon,x_i}}}{\mathrm{d}y} \\
= & -\int_{\Omega}\varepsilon^{p-1}\sum_{i,j=1}^{n}\bigg(
(p-2)|\nabla{u_{\varepsilon}}|^{p-4}G_{\delta}(|\nabla{u_{\varepsilon}}|)\sum_{k=1}^{n}{u_{\varepsilon,x_k}u_{\varepsilon,x_k,x_j}u_{\varepsilon,x_i}^2g^j} \\
& \qquad\qquad\qquad\quad + |\nabla{u_{\varepsilon}}|^{p-2}\frac{G_{\delta}'(|\nabla{u_{\varepsilon}}|)}{|\nabla{u_{\varepsilon}}|}\sum_{k=1}^{n}{u_{\varepsilon,x_k}u_{\varepsilon,x_k,x_j}u_{\varepsilon,x_i}^2g^j} \\
& \qquad\qquad\qquad\quad + |\nabla{u_{\varepsilon}}|^{p-2}G_{\delta}(|\nabla{u_{\varepsilon}}|)u_{\varepsilon,x_i,x_j}u_{\varepsilon,x_i}g^j
+ |\nabla{u_{\varepsilon}}|^{p-2}G_{\delta}(|\nabla{u_{\varepsilon}}|)u_{\varepsilon,x_i}^2g^j_{x_j}
\bigg){\mathrm{d}y} \\
= & -\int_{\Omega}{(p-1)\varepsilon^{p-1}|\nabla{u_{\varepsilon}}|^{p-2}G_{\delta}(|\nabla{u_{\varepsilon}}|)\sum_{i,j=1}^{n}{u_{\varepsilon,x_i,x_j}u_{\varepsilon,x_i}g^j}}{\mathrm{d}y} \\
& - \int_{\Omega}{\varepsilon^{p-1}|\nabla{u_{\varepsilon}}|^p\frac{G_{\delta}'(|\nabla{u_{\varepsilon}}|)}{|\nabla{u_{\varepsilon}}|}\sum_{i,j=1}^{n}{u_{\varepsilon,x_i,x_j}u_{\varepsilon,x_i}g^j}}{\mathrm{d}y}
- \int_{\Omega}{\varepsilon^{p-1}|\nabla{u_{\varepsilon}}|^pG_{\delta}(|\nabla{u_{\varepsilon}}|)\text{div}{g}} \, \mathrm{d}y.
\end{align*}
This combining with \eqref{eq: 3.33}, we get
\[
\begin{aligned}
& \int_{\Omega}{\varepsilon^{p-1}|\nabla{u_{\varepsilon}}|^{p-2}\nabla{u_{\varepsilon}}\cdot\nabla{\xi_{\delta}}}{\mathrm{d}y} \\
= & -\frac{\varepsilon^{p-1}}{p}\int_{\Omega}{|\nabla{u_{\varepsilon}}|^pG_{\delta}(|\nabla{u_{\varepsilon}}|)\text{div}{g}}{\mathrm{d}y}
- \int_{\Omega}{\frac{\varepsilon^{p-1}}{p}|\nabla{u_{\varepsilon}}|^p\frac{G_{\delta}'(|\nabla{u_{\varepsilon}}|)}{|\nabla{u_{\varepsilon}}|}\sum_{i,j=1}^{n}{u_{\varepsilon,x_i,x_j}u_{\varepsilon,x_i}g^j}}\, \mathrm{d}y \\
& + \int_{\Omega}{\varepsilon^{p-1}|\nabla{u_{\varepsilon}}|^{p-2}G_{\delta}(|\nabla{u_{\varepsilon}}|)\sum_{i,j=1}^{n}{u_{\varepsilon,x_i}u_{\varepsilon,x_j}g^j_{x_i}}}{\mathrm{d}y} \\
& + \int_{\Omega}{\varepsilon^{p-1}|\nabla{u_{\varepsilon}}|^{p-2}(\nabla{u_{\varepsilon}} \cdot g)\frac{G_{\delta}'(|\nabla{u_{\varepsilon}}|)}{|\nabla{u_{\varepsilon}}|}
    \sum_{i,j=1}^{n}{u_{\varepsilon,x_i}u_{\varepsilon,x_j}u_{\varepsilon,x_i,x_j}}}\, \mathrm{d}y
\end{aligned},
\]
which implies
\[
\begin{aligned}
& -\frac{\varepsilon^{p-1}}{p}\int_{\Omega}{|\nabla{u_{\varepsilon}}|^pG_{\delta}(|\nabla{u_{\varepsilon}}|)\text{div}{g}}\,{\mathrm{d}y}
- \int_{\Omega}{\frac{\varepsilon^{p-1}}{p}|\nabla{u_{\varepsilon}}|^p\frac{G_{\delta}'(|\nabla{u_{\varepsilon}}|)}{|\nabla{u_{\varepsilon}}|}\sum_{i,j=1}^{n}{u_{\varepsilon,x_i,x_j}u_{\varepsilon,x_i}g^j}}{\mathrm{d}y} \\
& + \int_{\Omega}{\varepsilon^{p-1}|\nabla{u_{\varepsilon}}|^{p-2}G_{\delta}(|\nabla{u_{\varepsilon}}|)\sum_{i,j=1}^{n}{u_{\varepsilon,x_i}u_{\varepsilon,x_j}g^j_{x_i}}}{\mathrm{d}y} \\
& + \int_{\Omega}{\varepsilon^{p-1}|\nabla{u_{\varepsilon}}|^{p-2}(\nabla{u_{\varepsilon}} \cdot g)
  \frac{G_{\delta}'(|\nabla{u_{\varepsilon}}|)}{|\nabla{u_{\varepsilon}}|}\sum_{i,j=1}^{n}{u_{\varepsilon,x_i}u_{\varepsilon,x_j}u_{\varepsilon,x_i,x_j}}}{\mathrm{d}y} \\
= & -\int_{\Omega}{\frac{1}{\varepsilon}(\nabla{F(u_{\varepsilon})} \cdot g)G_{\delta}(|\nabla{u_{\varepsilon}}|)}{\mathrm{d}y}.
\end{aligned}
\]
That is
\[
\int_{\Omega}{\left[\frac{\varepsilon^{p-1}}{p}|\nabla{u_{\varepsilon}}|^p\text{div}{g}
-\frac{1}{\varepsilon}(\nabla{F(u_{\varepsilon})} \cdot g)-\varepsilon^{p-1}|\nabla{u_{\varepsilon}}|^{p-2}
\sum_{i,j=1}^{n}{u_{\varepsilon,x_i}u_{\varepsilon,x_j}g^j_{x_i}}\right]G_{\delta}(|\nabla{u_{\varepsilon}}|)}{\mathrm{d}y} = I_{\delta} + J_{\delta},
\]
where
\[
I_{\delta} := \int_{\Omega}{\varepsilon^{p-1}|\nabla{u_{\varepsilon}}|^{p-2}(\nabla{u_{\varepsilon}} \cdot g)
\frac{G_{\delta}'(|\nabla{u_{\varepsilon}}|)}{|\nabla{u_{\varepsilon}}|}\sum_{i,j=1}^{n}{u_{\varepsilon,x_i}u_{\varepsilon,x_j}u_{\varepsilon,x_i,x_j}}}{\mathrm{d}y},
\]
and
\[
J_{\delta} := -\int_{\Omega}{\frac{\varepsilon^{p-1}}{p}|\nabla{u_{\varepsilon}}|^p
\frac{G_{\delta}'(|\nabla{u_{\varepsilon}}|)}{|\nabla{u_{\varepsilon}}|}\sum_{i,j=1}^{n}{u_{\varepsilon,x_i,x_j}u_{\varepsilon,x_i}g^j}}{\mathrm{d}y}.
\]

Fix $\varepsilon>0$. Since $|u_\varepsilon|\le1$ and $F'\in C([-1,1])$, we have
\[
 \|\varepsilon^{-p}F'(u_\varepsilon)\|_{L^\infty(\Omega)}
 \le\varepsilon^{-p}\|F'\|_{L^\infty([-1,1])}
 <\infty.
\]
Applying \cite[Theorem 1.4]{ACF23} to $-\Delta_pu_\varepsilon=-\varepsilon^{-p}F'(u_\varepsilon)$ locally in $\Omega$, and covering $\operatorname{supp}g$
by finitely many interior balls, we obtain
\[
\int_{\operatorname{supp}g\cap \{|\nabla u_\varepsilon|>0\}} |\nabla u_\varepsilon|^{2(p-2)} |D^2u_\varepsilon|^2\,\mathrm{d}y<\infty.
\]
By the definitions of $I_\delta,J_\delta$, the bound of $|G_\delta'|\le3/\delta$, and the Cauchy--Schwarz inequality, we have
\[
\begin{aligned}
|I_\delta|+|J_\delta| &\le C\varepsilon^{p-1}\|g\|_\infty
 \int_{\operatorname{supp}g\cap \{\delta<|\nabla u_\varepsilon|<2\delta\}} |\nabla u_\varepsilon|^{p-1} |D^2u_\varepsilon|\,\mathrm{d}y\\
&\le C\varepsilon^{p-1}\|g\|_\infty
 \left(
\int_{\operatorname{supp}g\cap\{0<|\nabla u_\varepsilon|<2\delta\}} |\nabla u_\varepsilon|^2\,\mathrm{d}y
 \right)^{1/2}\\
 &\qquad{}\times
 \left(
 \int_{\operatorname{supp}g\cap \{|\nabla u_\varepsilon|>0\}} |\nabla u_\varepsilon|^{2(p-2)} |D^2u_\varepsilon|^2\,\mathrm{d}y
 \right)^{1/2}\\
 &\le 2C\varepsilon^{p-1}\|g\|_\infty \delta\,|\operatorname{supp}g|^{1/2}
 \left( \int_{\operatorname{supp}g\cap \{|\nabla u_\varepsilon|>0\}} |\nabla u_\varepsilon|^{2(p-2)}|D^2u_\varepsilon|^2\,\mathrm{d}y
 \right)^{1/2}
 \to 0,
\end{aligned}
\]
as $\delta\to0$, where $C=C(n,p)>0$ is independent of $\varepsilon,\delta$, and $g$.

By Lebesgue Dominated Convergence Theorem, we have
\[
\int_{\Omega} {\left[\frac{\varepsilon^{p-1}}{p}|\nabla{u_{\varepsilon}}|^p \text{div}{g}
 -\frac{1}{\varepsilon}(\nabla{F(u_{\varepsilon})} \cdot g)-\varepsilon^{p-1}|\nabla{u_{\varepsilon}}|^{p-2}
 \sum_{i,j=1}^{n}{u_{\varepsilon,x_i}u_{\varepsilon,x_j}g^j_{x_i}}\right]}{\mathrm{d}y} = 0.
\]
Finally, integrate by parts yields
\[
\int_{\Omega}{\left[\left(\frac{\varepsilon^{p-1}}{p}|\nabla{u_{\varepsilon}}|^p+\frac{1}{\varepsilon}F(u_{\varepsilon})\right)
\text{div}{g}-\varepsilon^{p-1}|\nabla{u_{\varepsilon}}|^{p-2}\sum_{i,j=1}^{n}{u_{\varepsilon,x_i}u_{\varepsilon,x_j}g^j_{x_i}}\right]}{\mathrm{d}y} = 0.
\]
This completes the prove of the Lemma.
\end{proof}

\begin{lem}\label{lem: 3.5}
Let $u_\varepsilon\in W^{1,p}_{\mathrm{loc}}(U)$ be a weak solution of \eqref{eq: 1.2} with $|u_\varepsilon|\le1$.
Then, for every $x\in U$ and $0<r_1<r_2$ with $B_{r_2}(x)\subset\subset U$, we have
\begin{equation}\label{eq: 3.34}
 \begin{aligned}
 I(r_2,x)-I(r_1,x)
 =&\int_{r_1}^{r_2} \frac{1}{\tau^n} \int_{B_\tau(x)} \left(\frac{F(u_\varepsilon)}\varepsilon
  -\frac{p-1}{p} \varepsilon^{p-1} |\nabla u_\varepsilon|^p\right) \mathrm{d}y\,\mathrm{d}\tau\\
 &+\varepsilon^{p-1} \int_{B_{r_2}(x)\setminus B_{r_1}(x)} |\nabla u_\varepsilon|^{p-2} \frac{((y-x)\cdot\nabla u_\varepsilon)^2}{|y-x|^{n+1}} \,\mathrm{d}y.
 \end{aligned}
\end{equation}
\end{lem}

\begin{proof}
Let $x=0$ by a suitable translation and let $g^j(y) = y_j\rho(|y|)$, where $j\in\{1,\cdots,n\}$ and $\rho(|y|)$ is a smooth approximation to the characteristic function $\chi_{B(0,\tau)}$. For a fixed radius $\tau=|y|$, \eqref{eq: 3.31} becomes
\[
\int_{U} \left[ \left(\frac{\varepsilon^{p-1}}{p}|\nabla u_{\varepsilon}|^p + \frac{1}{\varepsilon} F(u_{\varepsilon}) \right)\left(|y| \rho' + n\rho\right)
- \varepsilon^{p-1}\frac{\rho'}{|y|} |\nabla u_{\varepsilon}|^{p-2} \left(y \cdot \nabla u_{\varepsilon}\right)^2
- \varepsilon^{p-1}\rho |\nabla u_{\varepsilon}|^p \right] {\mathrm{d}y} = 0.
\]
By letting $\rho \to \chi_{B_\tau(0)}$, we obtain
\begin{equation*}
\begin{aligned}
- \tau \int_{\partial B(0,\tau)} \bigg(\frac{\varepsilon^{p-1}}{p} |\nabla u_{\varepsilon}|^p
&+ \frac{1}{\varepsilon} F(u_{\varepsilon}) \bigg)  \mathrm{d}{\sigma_y} + n \int_{B(0,\tau)}\left( \frac{\varepsilon^{p-1}}{p} |\nabla u_{\varepsilon}|^p
 + \frac{1}{\varepsilon} F(u_{\varepsilon}) \right) \mathrm{d}y \\
& + \frac{\varepsilon^{p-1}}{\tau} \int_{\partial{B(0,\tau)}} |\nabla u_{\varepsilon}|^{p-2} (y \cdot \nabla u_{\varepsilon})^2 \,\mathrm{d}{\sigma_y}
 -  \int_{B(0,\tau)} \varepsilon^{p-1} |\nabla u_{\varepsilon}|^p \;\mathrm{d}y = 0.
\end{aligned}
\end{equation*}
By rearranging terms, we get
\begin{equation*}
\begin{aligned}
-(n-1) \int_{B(0,\tau)} \bigg(& \frac{\varepsilon^{p-1}}{p} |\nabla u_{\varepsilon}|^p  + \frac{1}{\varepsilon} F(u_{\varepsilon})\bigg) {\mathrm{d}y}
+ \tau \int_{\partial{B(0,\tau)}} \left(\frac{\varepsilon^{p-1}}{p}|\nabla u_{\varepsilon}|^p + \frac{1}{\varepsilon}F(u_{\varepsilon})\right) {\mathrm{d}{\sigma_y}} \\
= & \int_{B(0,\tau)} \left( \frac{1}{\varepsilon} F(u_{\varepsilon}) - \frac{p-1}{p} \varepsilon^{p-1} |\nabla u_{\varepsilon}|^p \right)  {\mathrm{d}y}
 + \frac{\varepsilon^{p-1}}{\tau} \int_{\partial{B(0,\tau)}} |\nabla u_{\varepsilon}|^{p-2} (y \cdot \nabla u_{\varepsilon})^2  \,{\mathrm{d}{\sigma_y}} .
\end{aligned}
\end{equation*}
By deviding the above expression by $\tau^n$ and by integrating over the interval $[r_1, r_2]$, we obtain \eqref{eq: 3.34}.
\end{proof}


For $U\subset\subset\Omega$, apply Proposition \ref{prop: 3.2} on $\overline U$, we obtain $\|(P_\varepsilon)_+\|_{L^\infty(U)} \le C_U \varepsilon^{\alpha_p}$
for sufficiently small $\varepsilon$, where $\alpha_p>0$ depending only on $p$ and $C_U$ depending only on $n,p,F$
and $\operatorname{dist}(U,\mathbb R^n\setminus\Omega)$.

Splitting $P_\varepsilon=(P_\varepsilon)_+ - (P_\varepsilon)_-$ in \eqref{eq: 3.34} and using $\tau^{-n}|B_\tau|=\omega_n$,
we obtain, for $0 < r_1 < r_2$ with $B_{r_2}(x) \subset\subset U$,
\begin{equation}\label{eq: 3.35}
\begin{aligned}
 I(r_2,x)-&I(r_1,x) \ge \int_{r_1}^{r_2}\tau^{-n} \int_{B_\tau(x)} (P_\varepsilon)_- \,\mathrm{d}y\,\mathrm{d}\tau\\
 &+\varepsilon^{p-1} \int_{B_{r_2}(x)\setminus B_{r_1}(x)} |\nabla u_\varepsilon|^{p-2} \frac{((y-x)\cdot\nabla u_\varepsilon)^2}{|y-x|^{n+1}}\,\mathrm{d}y
 - \omega_n \|(P_\varepsilon)_+\|_{L^\infty(U)}(r_2-r_1).
\end{aligned}
\end{equation}
Thus, for each fixed $x\in U$, the function
\[
 I(r,x) + \omega_n \|(P_\varepsilon)_+\|_{L^\infty(U)} r
\]
is nondecreasing in $r$ whenever $B_r(x)\subset\subset U$.

\subsection{The decay estimates of $u_\varepsilon$ near $\pm1$}

In this subsection, we first prove the following weak comparison principle.

\begin{prop}\label{prop: 3.6}
Let $\Omega\subset\mathbb R^n$ be a bounded open set, let $C>0$ and $\ell>1$, and let $w,Q\in W^{1,p}(\Omega)\cap L^\infty(\Omega)$ be nonnegative.
Assume that every nonnegative $\phi\in W^{1,p}_0(\Omega)$ satisfies
\begin{align}
\int_\Omega |\nabla w|^{p-2} \nabla w\cdot\nabla\phi \,\mathrm{d}x  +C \int_\Omega w^{\ell-1}\phi \,\mathrm{d}x  &\le0,  \label{eq: 3.36}\\
\int_\Omega |\nabla Q|^{p-2} \nabla Q\cdot\nabla\phi \,\mathrm{d}x  +C \int_\Omega Q^{\ell-1}\phi \,\mathrm{d}x  &\ge0.   \label{eq: 3.37}
\end{align}
If
\[
(w-Q)_+ \in W^{1,p}_0(\Omega)
\]
then $w\le Q$ almost everywhere in $\Omega$.
\end{prop}

\begin{proof}
For the completeness, we provide here. Testing \eqref{eq: 3.36} and \eqref{eq: 3.37} with $(w-Q)_+$ and subtracting,
we obtain by monotonicity of $\xi \mapsto |\xi|^{p-2}\xi$ and $t\mapsto t^{\ell-1}$ on $[0,\infty)$,
\begin{equation}\label{eq: 3.38}
\begin{aligned}
0 \ge &\int_{\{w>Q\}\cap\Omega} \left( |\nabla w|^{p-2} \nabla w - |\nabla Q|^{p-2} \nabla Q \right) \cdot (\nabla w-\nabla Q) \,\mathrm{d}x\\
 & + C\int_{\{w>Q\}\cap\Omega} (w^{\ell-1}-Q^{\ell-1})(w-Q) \,\mathrm{d}x \ge 0.
\end{aligned}
\end{equation}
Since $C>0$ and $\ell>1$, the second integrand in \eqref{eq: 3.38} is strictly positive on $\{w>Q\}\cap\Omega$. Hence $\mathcal L^n(\{w>Q\}\cap\Omega)=0$,
which proves $w\le Q$ almost everywhere in $\Omega$.
\end{proof}

To simplify the computations below, we set
\begin{equation}\label{eq: 3.39}
 b_*:=\frac{\bar d_F}{2}\in(0,1/2).
\end{equation}
where $\bar d_F$ is defined by Assumption \ref{ass: 1.1}$(A)$.

\begin{lem}\label{lem: 3.7}
Let $u_\varepsilon \in W^{1,p}_{\mathrm{loc}}(\Omega)$ be a weak solution of \eqref{eq: 1.2} in $\Omega$ with $|u_\varepsilon|\le 1$, where $F$ satisfies
Assumption \ref{ass: 1.1}$(A)$, and let $D\subset \Omega$ be a connected component of either
\[
\{u_\varepsilon>1-b_*\}\cap\Omega  \quad\text{or}\quad \{u_\varepsilon<-1+b_*\}\cap\Omega,
\]
where $b_*$ is defined by \eqref{eq: 3.39}. Let $d_D(x):=\operatorname{dist}(x,\partial D)$ for $x\in D$, and define
\[
v_\varepsilon=1-u_\varepsilon  \quad\text{or}\quad  v_\varepsilon=1+u_\varepsilon.
\]
There exists constants $\bar c,\bar C>0$, depending only on $n,p,m,b_*,c_0,C_0$, such that,
\begin{equation}\label{eq: 3.41}
v_\varepsilon(x) \le \bar C b_* \Psi_{m,p} \, \left( \frac{d_D(x)}\varepsilon \right)  \qquad x \in D,\, d_D(x)<\infty,
\end{equation}
where
\begin{equation}\label{eq: 3.40}
\begin{aligned}
\Psi_{m,p}(s): &= e^{-\bar c s},   \qquad &&\text{for } s>0, \qquad \text{if } 1<m\le p,\\
\Psi_{m,p}(s): &= (1+s)^{-\frac{p}{m-p}},\qquad &&\text{for } s>0, \qquad \text{if } m>p.
\end{aligned}
\end{equation}
Moreover, for $0<d_D(x)<\infty$, we have
\begin{equation}\label{eq: 3.42}
\frac{\varepsilon^{p-1}}{p} |\nabla u_\varepsilon(x)|^p  +\frac{F(u_\varepsilon(x))}{\varepsilon}
\le \frac{\bar C}{\varepsilon}  \left[ 1+\left(\frac{\varepsilon}{d_D(x)}\right)^p \right] \left[\Psi_{m,p} \, \left(\frac{d_D(x)}\varepsilon\right)\right]^m   \quad\text{in }D.
\end{equation}
If $d_D(x)=\infty$, then $v_\varepsilon=0$ on $D$.
\end{lem}

\begin{proof}
For $0\le t\le b_*$, set
\[
f(t):=-F'(1-t)  \quad\text{in } \{u_\varepsilon>1-b_*\}, \qquad
f(t):= F'(-1+t) \quad\text{in } \{u_\varepsilon<-1+b_*\}.
\]
By \eqref{eq: 2.3} and \eqref{eq: 3.39}, we get $f(0)=0$ and $f(t) \ge c_0 t^{m-1}$ for $0 \le t \le b_*$, where $c_0$ is as in \eqref{eq: 2.3}.
In both cases, substituting $u_\varepsilon = 1-v_\varepsilon$ or $u_\varepsilon= -1 + v_\varepsilon$ into \eqref{eq: 1.2} yields
\begin{equation}\label{eq: 3.43}
\int_D |\nabla v_\varepsilon|^{p-2} \nabla v_\varepsilon \cdot \nabla\phi \,\mathrm{d}y + \varepsilon^{-p} \int_D f(v_\varepsilon)\phi \,\mathrm{d}y=0,
\qquad \forall\, \phi\in C_c^\infty(D).
\end{equation}

Suppose first that $1<m\le p$ and set $\lambda:=c_0 b_*^{m-p}$. By \eqref{eq: 2.3}, for $0\le t\le b_*$ we have $f(t) \ge c_0 t^{m-1} \ge \lambda t^{p-1}$.
Choose constant $\bar c>0$, depending only on $n,p,m,b_*,c_0$, such that
\begin{equation}\label{eq: 3.44}
 (2 \bar c q)^{p-1}\bigl[n+2 \bar c q(p-1)\bigr] \le \lambda.
\end{equation}
where $q=\frac{p}{p-1}$. Now, by induction, we will prove that
\begin{equation}\label{eq: 3.45}
 v_\varepsilon(x) \le b_* e^{-2\bar c k} \quad \text{for }\quad  x\in D,\, d_D(x)>k\varepsilon, \qquad k=0,1,2,\ldots.
\end{equation}
The case $k=0$ follows from $0\le v_\varepsilon < b_*$. Suppose \eqref{eq: 3.45} holds for $k$. Fix a point $x_0\in D$ satisfying $d_D(x_0) > (k+1)\varepsilon$.
Then, by the definition of $d_D$, we obtain $\overline{B_\varepsilon(x_0)} \subset\subset D$ and $d_D(y)> k\varepsilon$ for $y\in \overline{B_\varepsilon(x_0)}$,
also when $D=\mathbb R^n$. Define
\begin{equation}\label{eq: 3.46}
 Q(y):=b_* e^{-2 \bar c k} \exp\,\left(2 \bar c \left[ \left(\frac{|y-x_0|}{\varepsilon}\right)^q - 1\right]\right)
 \qquad\forall\, y\in\overline{B_\varepsilon(x_0)}.
\end{equation}
where $q=\frac{p}{p-1}$. Hence, by a direct differentiation, we have
\begin{equation}\label{eq: 3.47}
\Delta_p Q =(2 \bar c q)^{p-1} \varepsilon^{-p} Q^{p-1} \left[n+2 \bar c q(p-1) \left(\frac{|y-x_0|}{\varepsilon} \right)^q\right]
\le \lambda \varepsilon^{-p} Q^{p-1}  \qquad\text{in } B_\varepsilon(x_0).
\end{equation}
By \eqref{eq: 3.45}, we have $v_\varepsilon\le b_*e^{-2\bar c k}=Q$ on $\partial B_\varepsilon(x_0)$,
which implies $(v_\varepsilon-Q)_+ \in W^{1,p}_0(B_\varepsilon(x_0))$.
Since $Q, v_\varepsilon \in W^{1,p}(B_\varepsilon(x_0)) \cap L^\infty(B_\varepsilon (x_0))$, we can apply Proposition \ref{prop: 3.6} to $Q, v_\varepsilon$ and obtain
\[
 v_\varepsilon(x_0)\le Q(x_0) = b_* e^{-2 \bar c (k+1)}.
\]
This proves \eqref{eq: 3.45}.

For $s=\frac{d_D(x)}{\varepsilon} \in(0,\infty)$, choose $k=\max\{0,\lceil s\rceil -1\}$. Then $s-1 \le k < s$. So we have
\begin{equation}\label{eq: 3.48}
 v_\varepsilon(x) \le b_* e^{-2 \bar c k} \le e^{2 \bar c} b_* e^{-2 \bar c s}.
\end{equation}
Hence \eqref{eq: 3.41} holds for $1<m\le p$.

Suppose now that $m>p$. Fix $x_0\in D$ satisfying $d_D(x_0)<\infty$, and set $R:=\frac{d_D(x_0)}{\varepsilon}$ and $\widetilde v(y):=v_\varepsilon(x_0+\varepsilon y)$
for $y\in B_R$. Since $B_{d_D(x_0)}(x_0) \subset D$, rescaling \eqref{eq: 3.43} and using $f(t)\ge c_0 t^{m-1}$ yields
\begin{equation}\label{eq: 3.49}
 \int_{B_R}| \nabla\widetilde v|^{p-2} \nabla\widetilde v  \cdot \nabla\phi \,\mathrm{d}y +c_0 \int_{B_R} \widetilde v^{m-1}\phi \,\mathrm{d}y \le0
 \qquad 0 \le \phi \in C_c^\infty(B_R).
\end{equation}

Set $\alpha:=\frac{p}{m-p}$ and, for $A>0$ to be fixed, define
\begin{equation}\label{eq: 3.50}
 Q(y):=A R^{-\alpha} \left[ 1-\left(\frac{|y|}{R}\right)^q \right]^{-\alpha} \qquad y \in B_R.
\end{equation}
Using $(\alpha+1)(p-1)+1=\alpha (m-1)$, direct differentiation yields
\begin{align*}
\Delta_p Q =(\alpha q)^{p-1} A^{p-m} Q^{m-1} & \left[ n(1-t^q)+(\alpha+1)(p-1)q t^q \right]\\
&\le (\alpha q)^{p-1} \left[n+(\alpha+1)(p-1)q \right] A^{p-m} Q^{m-1}, \qquad \text{in }B_R,
\end{align*}
where $t=\frac{|y|}{R}$ and $q=\frac{p}{p-1}$.  Choose $A$ satisfying
\begin{equation}\label{eq: 3.51}
 A \ge \left(\frac{(\alpha q)^{p-1} [n+(\alpha+1)(p-1)q]}{c_0} \right)^{\frac{1}{m-p}}.
\end{equation}
Hence, for every $0<r<R$, we have
\begin{equation}\label{eq: 3.52}
\int_{B_r} |\nabla Q|^{p-2} \nabla Q \cdot \nabla\phi \,\mathrm{d}y +c_0 \int_{B_r} Q^{m-1}\phi \,\mathrm{d}y\ge0 \qquad 0 \le \phi \in W^{1,p}_0(B_r).
\end{equation}
By the definition of $Q$, we have $Q\to\infty$ as $|y|\to R$. Then, there exists $0<r<R$ such that $Q\ge b_*$ on $\partial B_r$.
Then $(\widetilde v-Q)_+ \in W^{1,p}_0(B_r)$, and $Q, \widetilde v \in W^{1,p}(B_r)\cap L^\infty(B_r)$. Proposition \ref{prop: 3.6},
applied with $C=c_0$ and $\ell=m$ and combined with \eqref{eq: 3.49} and \eqref{eq: 3.52}, implies $v_\varepsilon(x_0) =\widetilde v(0) \le Q(0)$.
Since $v_\varepsilon\le b_*$, we obtain
\[
v_\varepsilon(x_0) \le \min\{b_*,Q(0)\} =\min\{b_*, A R^{-\alpha}\} \le 2^\alpha \max\{1, \frac{A}{b_*}\} \, b_* (1+R)^{-\alpha},
\]
where $A$ be chosen in \eqref{eq: 3.51} and $\alpha=\frac{p}{m-p}$. Since $R = \frac{d_D(x_0)}{\varepsilon}$, this proves \eqref{eq: 3.41} for $m>p$.

If $d_D(x)=\infty$, then $\partial D=\varnothing$ and $D=\mathbb R^n$. For $m>p$, the preceding comparison yields $v_\varepsilon(x) \le A R^{-\alpha}$
for every $R>0$, so $v_\varepsilon(x)=0$. For $m\le p$, letting $k\to\infty$ in \eqref{eq: 3.45} yields the same conclusion. Since the argument applies at every point of $D$, $v_\varepsilon=0$ on $D$.

Fix $x\in D$ with $d:=d_D(x)<\infty$. On $B_{d/2}(x)$, for every $y\in B_{d/2}(x)$, we have $\operatorname{dist}(y,\partial D) >d/2$. For $m>p$,
\[
\left(1+ \frac{d}{2\varepsilon}\right)^{-\frac{p}{m-p}} \le 2^{\frac{p}{m-p}} \Psi_{m,p}\left(\frac{d}{\varepsilon}\right).
\]
Together \eqref{eq: 3.48} for $m\le p$ and \eqref{eq: 3.41} for $m>p$, this implies
\begin{equation}\label{eq: 3.53}
 0\le v_\varepsilon \le C b_* \, \Psi_{m,p}\left(\frac{d}{\varepsilon}\right)
 \quad\text{in }B_{d/2}(x).
\end{equation}
Let $A_d:=C b_*\Psi_{m,p}\left(\frac{d}{\varepsilon}\right)$, and define
\begin{equation}\label{eq: 3.54}
 H(z):=\frac{v_\varepsilon(x+\rho z)}{A_d}\quad z\in B_1, \qquad \rho:=\min\{d/4,\varepsilon A_d^{(p-m)/p}\}
\end{equation}
Hence $0\le H\le1$ in $B_1$. Using \eqref{eq: 2.3} at $0\le v_\varepsilon<b_*$ and rescaling \eqref{eq: 3.43} by \eqref{eq: 3.54}, we obtain in the weak sense
\begin{equation}\label{eq: 3.55}
 \begin{aligned}
 |\Delta_pH(z)| =(\rho/\varepsilon)^pA_d^{1-p} f(v_\varepsilon(x+\rho z)) \le C_0(\rho/\varepsilon)^pA_d^{m-p}\le C_0 \qquad z\in B_1.
 \end{aligned}
\end{equation}
By \eqref{eq: 3.55}, the interior estimate used in \eqref{eq: 2.14} yields $|\nabla H(0)|\le C(n,p,C_0)$. Returning to the variables in \eqref{eq: 3.54} yields
\[
|\nabla v_\varepsilon(x)|\le C\frac{A_d}{\rho} \le C\left(\frac{A_d}{d}+\frac{A_d^{m/p}}{\varepsilon}\right), 
\]
hence
\begin{equation}\label{eq: 3.56}
\varepsilon^{p-1}|\nabla u_\varepsilon|^p \le C \left(\frac{\varepsilon^{p-1}A_d^p}{d^p}+\frac{A_d^m}{\varepsilon}\right). 
\end{equation}
If $m\le p$, then $A_d^p \le C \Psi_{m,p}\left(\frac{d}{\varepsilon}\right)^m$. If $m>p$, setting $s=\frac{d}{\varepsilon}$, we have
\[
s^{-p} \Psi_{m,p}(s)^p =s^{-p}(1+s)^p \Psi_{m,p}(s)^m \le C (1+s^{-p}) \Psi_{m,p}(s)^m.
\]
Combining these bounds with \eqref{eq: 3.53}, \eqref{eq: 3.56}, and \eqref{eq: 2.3} proves \eqref{eq: 3.42}. All constants depend only on $n,p,m,b_*,c_0,C_0$.
This completes the proof of the Lemma.
\end{proof}

\section{Rectifiability of the limit varifold}
\label{sec: 4}

Throughout this section, in addition to Assumption \ref{ass: 1.1}, let  $U \subset\subset \Omega$ be an arbitrarily open set. Let
\begin{equation}\label{eq: 4.1}
\mu_i(\varphi): = \int_{\Omega} \left( \frac{\varepsilon_i^{p-1}}{p} |\nabla u_i|^p + \frac{F(u_i)}{\varepsilon_i} \right) \varphi \,\mathrm{d}x
\qquad \text{for } \varphi \in C_c(\Omega;[0,\infty)).
\end{equation}
From Assumption \ref{ass: 1.1} and the compactness of Radon measure, taking a subsequence if necessary, it follows that there is the limit measure $\mu$ on $\Omega$,
defined by
\begin{equation}\label{eq: 4.2}
\mu(\varphi) = \lim_{i\to\infty} \mu_i(\varphi) = \lim_{i\to\infty} \int_{\Omega} \left( \frac{\varepsilon_i^{p-1}}{p} |\nabla u_i|^p
+ \frac{F(u_i)}{\varepsilon_i} \right) \varphi \,\mathrm{d}x
\end{equation}
for $\varphi \in C_c(\Omega;[0,\infty))$. By \eqref{eq: 2.7} and \eqref{eq: 2.23}, we have
\[
 V_i(G_{n-1}(\Omega)) = \|V_i\|(\Omega) \le \mu_i(\Omega) \le E_0.
\]
Thus $\{V_i\}$ is relatively compact in the weak topology of Radon measures on $G_{n-1}(\Omega)$.
Passing to a subsequence if necessary, we obtain that there is a varifold $V \in \mathbb V_{n-1}(\Omega)$ such that $V_i \rightharpoonup V$ in the varifold sense on $\Omega$. In the following, we use the restrictions of $\mu_i,\mu,V_i$ and $V$ to $U$ when appropriate.

Define
\begin{equation}\label{eq: 4.3}
e_i:=\frac{\varepsilon_i^{p-1}}{p} |\nabla u_i|^p + \frac{F(u_i)}{\varepsilon_i},  \qquad\text{and} \qquad \mathrm{d}\mu_i:=e_i \,\mathrm{d}x.
\end{equation}

\begin{lem}\label{lem: 4.1}
There exist constants $0<D_1\le D_2<\infty$ and $r_0>0$, which depending only on $E_0,n,p,F$ and $\operatorname{dist}(U, \partial\Omega)$, such that
\begin{equation}\label{eq: 4.4}
D_1r^{n-1}  \le  \mu(B_r(x))  \le  D_2 r^{n-1}.
\end{equation}
for all $0<r<r_0$, $x\in\operatorname{supp}\mu \cap U$ and and $B_r(x)\subset U$.
\end{lem}

\begin{proof}
Set $d_0:=\operatorname{dist}(U,\partial\Omega)$ and $\widehat U:=\{y:\operatorname{dist}(y, U) < d_0/2\}$. Choose $0< r_0 < d_0/8$.
Then, we have $\widehat U \subset\subset \Omega$, $\operatorname{dist}(\widehat U,\partial\Omega)\ge d_0/2$, and $B_{2r_0}(x) \subset\subset \widehat U$
for every $x\in  U$.
Applying \eqref{eq: 3.2} in $\Omega$ with
$K=\overline{\widehat U}$, we obtain, for all sufficiently large $i$,
\begin{equation}\label{eq: 4.5}
\| (P_{\varepsilon_i})_+ \|_{L^\infty(\widehat U)} \le C \varepsilon_i^{\alpha_p},
\end{equation}
where the constants $C=C(n,p,F,d_0)>0$ and $\alpha_p>0$ are independent of $i$.

From \eqref{eq: 2.5}, \eqref{eq: 3.35} and \eqref{eq: 4.2}, for $x \in  U$, we have
\begin{equation}\label{eq: 4.6}
\begin{aligned}
\frac{\mu(B_r(x))}{r^{n-1}}
&\le \liminf_{i\to\infty} \frac{\mu_i(B_r(x))}{r^{n-1}}\\
&\le \limsup_{i\to\infty} \left[ \frac{\mu_i(B_{r_0}(x))}{r_0^{n-1}} + \omega_n \|(P_{\varepsilon_i})_+\|_{L^\infty(\widehat U)} (r_0-r) \right]
\le \frac{E_0}{r_0^{n-1}},   \qquad 0<r<r_0,
\end{aligned}
\end{equation}
for all sufficiently large $i$. This proves the existence of $D_2$ in \eqref{eq: 4.4}.

To extablish the lower bounded, let $x\in\operatorname{supp}\mu\cap U$.
New we show that, on passing to a subsequence there exist $x_i\in U$ such that
\begin{equation}\label{eq: 4.7}
|u_i(x_i)| < 1-b_*/2 \quad \text{and} \quad x_i\to x \text{ as } i\to\infty
\end{equation}

Suppose the converse. Then there exists some $s>0$ such that $B_{2s}(x) \subset U$ and $B_{2s}(x) \cap \{|u_i|<1-b_*/2\} = \emptyset$ for all sufficiently large $i$.
By the continuity of $u_i$ and the connectedness of
$B_{2s}(x)$, we obtain that either $u_i \ge 1-b_*/2$ on $B_{2s}(x)$ or $u_i \le -1+b_*/2$ on $B_{2s}(x)$.
Since $1-b_*/2>1-b_*$, there is a connected component $D_i$ of either $\Omega\cap\{u_i>1-b_*\}$ or $\Omega\cap\{u_i<-1+b_*\}$ such that $B_{2s}(x)\subset D_i$.
Then, we have
\[
d_{D_i}(y)=\operatorname{dist}(y, \partial D_i) \ge 2s-|y-x|>s \qquad\text{for }y\in B_s(x).
\]
By Lemma \ref{lem: 3.7}, we obtain, for $\varepsilon_i\le s$,
\begin{equation}\label{eq: 4.8}
\begin{aligned}
\|e_i\|_{L^\infty(B_s(x))} & \le \frac{C}{\varepsilon_i} \left(\Psi_{m,p}\left(\frac{s}{\varepsilon_i}\right)\right)^m \le C_s \varepsilon_i^{\frac{pm}{m-p}-1},         \qquad  & m>p,\\
\|e_i\|_{L^\infty(B_s(x))} & \le \frac{C}{\varepsilon_i} \left(\Psi_{m,p}\left(\frac{s}{\varepsilon_i}\right)\right)^m \le C_s \varepsilon_i^{-1} e^{-\frac{\bar c m s}{\varepsilon_i}},  &m\le p,
\end{aligned}
\end{equation}
where $C_s=C(n,p,m,b_*,c_0,C_0,s)$ independent of $i$. For $m>p$, we have
\[
\frac{pm}{m-p}-1 = \frac{m(p-1)+p}{m-p} > 0.
\]
By \eqref{eq: 4.2} and \eqref{eq: 4.8}, we get
\[
0<\mu(B_s(x)) \le \liminf_{i\to\infty} \mu_i(B_s(x)) \le \limsup_{i\to\infty} |B_s(x)| \|e_i\|_{L^\infty(B_s(x))}=0.
\]
This contradiction proves \eqref{eq: 4.7}.

Set
\begin{equation}\label{eq: 4.9}
a:=\min\left\{1,\frac{b_*}{4\max\{1,C_*\}}\right\}, \qquad F_*:=\inf_{|t|\le1-b_*/4} F(t)>0,
\end{equation}
where $C_*$ is defined by \eqref{eq: 2.14} and $b_*$ is defined by \eqref{eq: 3.39}. For large $i$, \eqref{eq: 4.7} implies $B_{r_0}(x_i) \subset\subset \widehat U$
and $a\varepsilon_i<r_0$. Applying \eqref{eq: 2.14} on $\overline{\widehat U}$ together with \eqref{eq: 4.9}, we arrive at
\begin{equation}\label{eq: 4.10}
\begin{aligned}
&|u_i(y)| \le |u_i(x_i)| + \frac{C_*}{\varepsilon_i}|y-x_i|\le 1- \frac{b_*}{2} +C_*a \le 1- \frac{b_*}{4},\qquad y\in B_{a\varepsilon_i}(x_i),\\
&\mu_i(B_{a\varepsilon_i}(x_i)) \ge \varepsilon_i^{-1} \inf_{|t|\le 1- b_*/4} F(t) \, |B_{a\varepsilon_i}(x_i)|
=\omega_n a^n \inf_{|t|\le1-b_*/4} F(t) \varepsilon_i^{n-1}.
\end{aligned}
\end{equation}

Fix $0<r<r_0$. For large $i$, \eqref{eq: 4.7} implies $a\varepsilon_i<r/2$ and $B_{r/2}(x_i) \subset \overline{B_{3r/4}(x)} \subset B_r(x)$.
By \eqref{eq: 3.35}, \eqref{eq: 4.2}, \eqref{eq: 4.5} and \eqref{eq: 4.10}, we obtain
\[
\begin{aligned}
 \frac{\mu(B_r(x))}{r^{n-1}}
 &\ge \limsup_{i\to\infty} \frac{\mu_i(B_{\frac{r}{2}}(x_i))}{r^{n-1}}\\
 &\ge \limsup_{i\to\infty} \left[(2a\varepsilon_i)^{1-n}  \mu_i(B_{a\varepsilon_i}(x_i))
 - 2^{1-n}\omega_n \|(P_{\varepsilon_i})_+\|_{L^\infty(\widehat U)} \left(\frac{r}{2} - a\varepsilon_i\right)\right]\\
 &\ge \frac{\omega_n a}{2^{n-1}} \inf_{|t|\le 1- \frac{b_*}{4}} F(t)=:D_1>0.
\end{aligned}
\]
This together with \eqref{eq: 4.6} proves \eqref{eq: 4.4}.
\end{proof}

\begin{lem}\label{lem: 4.3}
Either $u_i\to+1$ or $u_i\to-1$ uniformly on each connected compact subset of $U\setminus\operatorname{supp}\mu$. In particular, we have
\[
U\cap \operatorname{supp}\|\partial \{u_\infty = 1\}\| \subset \operatorname{supp}\mu.
\]
The terms $\frac{\varepsilon_i^{p-1}}{p} |\nabla u_i|^p$ and $\varepsilon_i^{-1} F(u_i)$ converge uniformly to zero on compact subsets of
$U \setminus \operatorname{supp}\mu$.
\end{lem}

\begin{proof}
Let $x\in U \setminus \operatorname{supp}\mu$ and choose $r>0$ such that $\overline{B_{4r}(x)} \subset  U \setminus \operatorname{supp}\mu$.
Suppose that there exist $y_i \in B_{2r}(x)$ with $|u_i(y_i)|\le 1-b_*$ for arbitrarily large $i$.
By \eqref{eq: 4.10} and \eqref{eq: 3.35}, we have
\[
0< \omega_n a r^{n-1} \inf_{|t|\le1-b_*/4} F(t) \le \liminf_{i\to\infty}\mu_i(B_r(y_i)) \le \mu(\overline B_{3r}(x))=0.
\]
Hence $|u_i|>1-b_*$ on $B_{2r}(x)$ for all sufficiently large $i$.

By the continuity of $u_i$ and the connectedness of $B_{2r}(x)$, we obtain that either $u_i>1-b_*$ on $B_{2r}(x)$ or $u_i<-1+b_*$ on $B_{2r}(x)$.
In the following, without loss of generality, we may assume that $u_i>1-b_*$ on $B_{2r}(x)$ for all sufficiently large $i$. Let $D_i$ be a connected component of $\Omega \cap \{u_i>1-b_*\}$
such that $B_{2r}(x)\subset D_i$. The case $u_i<-1+b_*$ on $B_{2r}(x)$ can be proven in the same way.

Since $B_{2r}(x)\subset D_i$, we have
\[
d_{D_i}(y) = \operatorname{dist}(y, \partial D_i) \ge 2r-|y-x| > r   \qquad \text{for } y\in B_r(x).
\]
By \eqref{eq: 3.41} and \eqref{eq: 3.42}, for all sufficiently large $i$, we have
\begin{equation}\label{eq: 4.11}
\begin{aligned}
&\|u_i-1\|_{L^\infty(B_r(x))} \le C b_* \Psi_{m,p}(r/\varepsilon_i),\\
&\|e_i\|_{L^\infty(B_r(x))} = \left\|\frac{\varepsilon_i^{p-1}}{p} |\nabla u_i|^p + \frac{F(u_i)}{\varepsilon_i}\right\|_{L^\infty(B_r(x))}
\le\frac C{\varepsilon_i} \left[\Psi_{m,p}\left(\frac{r}{\varepsilon_i}\right)\right]^m,
\end{aligned}
\end{equation}
where $C=C(n,p,m,b_*,c_0,C_0)>0$ is independent of $i$. So, we obtain that $u_i\to+1$ uniformly on each connected compact subset of $U\setminus\operatorname{supp}\mu$,
and $\frac{\varepsilon_i^{p-1}}{p} |\nabla u_i|^p$ and $\varepsilon_i^{-1} F(u_i)$ converge uniformly to zero on compact subsets of $U\setminus\operatorname{supp}\mu$.

Finally, since $u_\infty$ is constant a.e. on each connected component of $U\setminus\operatorname{supp}\mu$,
we have
\[
|D\chi_{\{u_\infty=1\}}| \bigl( U\setminus\operatorname{supp}\mu \bigr)=0.
\]
Hence $U\cap\operatorname{supp}\|\partial\{u_\infty=1\}\| \subset \operatorname{supp}\mu$.
\end{proof}


\begin{prop}\label{prop: 4.5}
Let
\[
P_{\varepsilon_i}:=\frac{p-1}{p} \varepsilon_i^{p-1} |\nabla u_{\varepsilon_i}|^p  - \frac{F(u_{\varepsilon_i})}{\varepsilon_i}.
\]
Then we have
\begin{eqnarray}\label{eq: d12}
|P_{\varepsilon_i}|\to0,\qquad \text{in }  L^1_{\mathrm{loc}}(U),
\end{eqnarray}
as $i\to\infty$. Moreover, both $\varepsilon_i^{p-1} |\nabla u_i|^p - |\nabla w_i|$ and
$\frac{q}{\varepsilon_i} F(u_i) - |\nabla w_i|$ also converge to zero in $L^1_{\mathrm{loc}}(U)$.
\end{prop}

\begin{proof}
By \eqref{eq: 3.1} and \eqref{eq: 4.5}, we have
\begin{equation}\label{eq: 4.12}
|P_{\varepsilon_i}| = \left|\frac{p-1}{p} \varepsilon_i^{p-1} |\nabla u_{\varepsilon_i}|^p -\frac{F(u_{\varepsilon_i})}{\varepsilon_i} \right|
\le \max\{p-1,1\} \left|\frac{\varepsilon_i^{p-1}}{p} |\nabla u_i|^p +\frac{F(u_i)}{\varepsilon_i} \right|.
\end{equation}
By the compactness of Radon measure, taking a subsequence if necessary, there exists a Radon measure $\zeta$ on $U$ such that
\begin{equation}\label{eq: 4.13}
\zeta(\varphi)=\lim_{i\to\infty} \int_U |P_{\varepsilon_i}| \varphi \,\mathrm{d}x  \qquad\text{for } 0\le \varphi \in C_c(U).
\end{equation}
From \eqref{eq: 4.2}, \eqref{eq: 4.12} and \eqref{eq: 4.13}, we have $0 \le \zeta\le\max\{p-1,1\}\mu$.

We first prove that
\begin{equation}\label{eq: 4.14}
\liminf_{r\to 0} \frac{1}{r^{n-1}} \zeta(B_r(x))=0  \qquad\text{for all } x\in \operatorname{supp}\zeta\cap U.
\end{equation}
We suppose the converse, that is, there exist $x \in \operatorname{supp}\zeta\cap U$, $R>0$, and $b>0$ such that
$R < \min\{r_0, \operatorname{dist}(x,\partial U)\}$ and $\zeta(B_r(x)) \ge b r^{n-1}$ for all $0< r \le R$, where $r_0$ is as in Lemma \ref{lem: 4.1}. Define
\[
r_1=R/2 \qquad\text{and}\qquad r_2 = r_1 \min\{e^{-8 D_2/b}, 1/2\}<r_1.
\]
Using \eqref{eq: 4.4} and the definition of $\zeta$, we choose a large $i$ such that
\begin{equation}\label{eq: 4.15}
\begin{gathered}
 \frac{1}{r_1^{n-1}}\mu_i(B_{r_1}(x)) \le 2D_2,
 \qquad
 \frac{1}{\tau^{n-1}}\int_{B_\tau(x)} |P_{\varepsilon_i}| \,\mathrm{d}y \ge \frac{3b}{4}.
\end{gathered}
\end{equation}
for all $r_2\le\tau\le r_1$. By \eqref{eq: 3.2} and definition of $r_1$, we have
\begin{equation}\label{eq: 4.16}
\begin{gathered}
 2\omega_n r_1\|(P_{\varepsilon_i})_+\|_{L^\infty(U)}
 \le\frac{b}{4}.
\end{gathered}
\end{equation}
Since $-P_{\varepsilon_i}=|P_{\varepsilon_i}|-2(P_{\varepsilon_i})_+$, we have
\begin{equation}\label{eq: 4.17}
\frac{1}{\tau^{n-1}} \int_{B_\tau(x)} (-P_{\varepsilon_i}) \,\mathrm{d}y \ge \frac{3b}{4} -2\omega_n\tau \|(P_{\varepsilon_i})_+\|_{L^\infty(U)} \ge \frac{b}{2},
\end{equation}
for all $r_2\le\tau\le r_1$.
From \eqref{eq: 3.34}, it follows that
\begin{equation}\label{eq: 4.18}
\begin{aligned}
2D_2
&\ge \frac{1}{r_1^{n-1}} \int_{B_{r_1}(x)} \left( \frac{\varepsilon_i^{p-1}}{p} |\nabla u_i|^p + \frac{F(u_i)}{\varepsilon_i} \right) \mathrm{d}y\\
&\ge \int_{r_2}^{r_1} \frac{1}{\tau^n} \int_{B_\tau(x)} \left( \frac{F(u_i)}{\varepsilon_i} - \frac{p-1}{p} \varepsilon_i^{p-1} |\nabla u_i|^p \right) \mathrm{d}y\,\mathrm{d}\tau
+\frac{\mu_i(B_{r_2}(x))}{r_2^{n-1}}\\
&\ge \frac{b}{2} \int_{r_2}^{r_1} \frac{\mathrm{d}\tau}{\tau} =\frac{b}{2} \log\frac{r_1}{r_2} \ge  4 D_2,
\end{aligned}
\end{equation}
which is a contradiction, and so we have proved \eqref{eq: 4.14}.

Combined with Lemma \ref{lem: 4.1} and $\operatorname{supp}\zeta\subset\operatorname{supp}\mu$, we have
\begin{equation}\label{eq: 4.19}
\liminf_{r\to 0} \frac{\zeta(\overline{B_r(x)})}{\mu(\overline{B_r(x)})}=0   \qquad\text{for all } x\in\operatorname{supp}\zeta.
\end{equation}
A standard result in measure theory \cite[Lemma 1.2]{EG15} then shows that $\zeta=0$. This concludes that $|P_{\varepsilon_i}|\to0$ in $L^1_{\mathrm{loc}}(U)$.

By \eqref{eq: 2.6} and the definition of $w_i$, we have
\[
|\nabla w_i| =\left(\varepsilon_i^{p-1} |\nabla u_i|^p\right)^\frac{1}{p} \left(\frac{qF(u_i)}{\varepsilon_i}\right)^\frac{1}{q},
\]
where $q=\frac{p}{p-1}$. Since $1/p+1/q=1$, we have $|\nabla w_i|$ lies between $\varepsilon_i^{p-1} |\nabla u_i|^p$ and $\frac{qF(u_i)}{\varepsilon_i}$. Thus
\begin{equation}\label{eq: 4.20}
\begin{aligned}
\left| \varepsilon_i^{p-1} |\nabla u_i|^p - |\nabla w_i| \right| + \left| \frac{qF(u_i)}{\varepsilon_i}-|\nabla w_i| \right|
= \left| \varepsilon_i^{p-1} |\nabla u_i|^p - \frac{qF(u_i)}{\varepsilon_i} \right|
=q |P_{\varepsilon_i}|.
\end{aligned}
\end{equation}
This implies the remaining claims in the proposition.
\end{proof}

As a consequence, we deduce that the limiting varifold is rectifiable and stationary.

\begin{prop}\label{prop: 4.6}
The limit Radon measure $\mu$ satisfies
\begin{equation}\label{eq: 4.21}
\mu=\|V\|=\lim_{i\to\infty} \|V_i\|
\end{equation}
as Radon measures on $U$. Moreover, $V$ is rectifiable and stationary in $U$, and $\sigma \|\partial \{x\in\Omega : u_\infty (x)=1\}\| \le \|V\|$ as Radon measures on $U$.
\end{prop}

\begin{proof}
By \eqref{eq: 2.23}, we have $\|V\|=\lim\limits_{i\to\infty} \|V_i\|$ and $\|V_i\|=|\nabla w_i|\,\mathrm d x$. By the definition of $e_i$ and $P_{\varepsilon_i}$,
it following that $e_i=\varepsilon_i^{p-1} |\nabla u_i|^p - P_{\varepsilon_i}$. From Proposition \ref{prop: 4.5} and the definition of $\mu$, we obtain $\mu=\|V\|$.
This proves \eqref{eq: 4.21}.

Fix $g\in C_c^1(U;\mathbb R^n)$ and let $K:=\operatorname{supp} g$. On $\{\nabla u_i \ne0\}$, we have $|u_i|<1$ and
\[
\frac{\nabla w_i}{|\nabla w_i|}=\frac{\nabla u_i}{|\nabla u_i|}= \bar\nu_i.
\]
On $\{\nabla u_i=0\}$, we use the zero extension of $\bar\nu_i$ fixed in Section \ref{subsec: 2.2}. Next, by the definition of $\delta V_i$ and \eqref{eq: 3.31},
we have
\begin{align*}
&\delta V_i(g)=\int_U \left( \operatorname{div}g - \sum_{j,k=1}^n g^j_{x_k}\bar\nu_i^j\bar\nu_i^k \right)|\nabla w_i| \,\mathrm{d}x\\
&=\int_U \left( \operatorname{div}g - \sum_{j,k=1}^n g^j_{x_k} \bar\nu_i^j \bar\nu_i^k \right)
\left( |\nabla w_i| -\varepsilon_i^{p-1}|\nabla u_i|^p + P_{\varepsilon_i} \right)\mathrm{d}x
+ \int_U P_{\varepsilon_i}\sum_{j,k=1}^n g^j_{x_k} \bar\nu_i^j \bar\nu_i^k \,\mathrm{d}x.
\end{align*}
Combined with Proposition \ref{prop: 4.5}, this implies
\begin{equation}\label{eq: 4.22}
\begin{aligned}
|\delta V_i(g)|
\le C(n)\|Dg\|_\infty
\int_K \left( |P_{\varepsilon_i}| +\left| \varepsilon_i^{p-1} |\nabla u_i|^p -|\nabla w_i| \right| \right) \mathrm{d}x \to 0.
\end{aligned}
\end{equation}
Hence, it follows from $V_i\rightharpoonup V$ in the varifold sense that $V$ is stationary. Moreover, since $\|\delta V\|=0$ and the lower density estimate
in Lemma \ref{lem: 4.1} holds for $\mu=\|V\|$, we conclude that $V$ is rectifiable by Allard's rectifiability theorem \cite[5.5(1)]{All72}.

Fix an open set $\widetilde U\subset\subset U$, and let $D_1>0$ be the constant in the lower density bound \eqref{eq: 4.4} on a relatively compact neighborhood
of $\overline{\widetilde U}$. By \cite[Theorem 3.2(1)]{Sim83}, we obtain
\begin{equation}\label{eq: 4.23}
\mathcal H^{n-1}(A) \le \frac{C(n)}{D_1}\mu(A)
\end{equation}
for every Borel set $A\subset\operatorname{supp}\mu\cap\widetilde U$, where $C(n)$ depends only on $n$.

Since $V$ is rectifiable and $\mu=\|V\|$, by \eqref{eq: 2.16}, we obtain that there exist an $\mathcal H^{n-1}$-measurable countably $(n-1)$-rectifiable
set $M\subset U$ and a locally $\mathcal H^{n-1}$-integrable function $\theta$ on $M$ such that
\[
\mu=\theta \mathcal H^{n-1}\lfloor_M.
\]
Hence $\mu(U\setminus M)=0$.
Since $\mu(U\setminus\operatorname{supp}\mu)=0$, the representation of $\mu$ implies
\[
\int_{M\setminus\operatorname{supp}\mu} \theta \,\mathrm{d} \mathcal H^{n-1} = \mu(U\setminus\operatorname{supp}\mu)=0.
\]
Hence
\[
\mu=\theta\mathcal H^{n-1} \lfloor_{M\cap\operatorname{supp}\mu}.
\]
By the outer regularity of $\mu$, we obtain that there exists a Borel set $B\subset U$ satisfying $\mu(B)=0$ such that
\[
\operatorname{supp}\mu \setminus M\subset B.
\]
Choose open sets $U_j$ such that
\[
U_j \subset\subset U_{j+1} \subset\subset U,
\qquad\text{and}\qquad U=\bigcup_{j=1}^{\infty} U_j.
\]
Since $\mu(B)=0$, applying \eqref{eq: 4.23} to $B\cap\operatorname{supp}\mu\cap U_j$ yields
\[
\mathcal H^{n-1}(B \cap \operatorname{supp}\mu \cap U_j)=0  \qquad\text{for } j \in \mathbb N.
\]
Therefore,
\[
\mathcal H^{n-1}(\operatorname{supp}\mu \setminus M) \le \sum_{j=1}^{\infty} \mathcal H^{n-1}(B\cap\operatorname{supp}\mu\cap U_j) =0.
\]
Thus $\operatorname{supp}\mu$ is countably $(n-1)$-rectifiable and, by \eqref{eq: 4.23}, has locally finite $\mathcal H^{n-1}$ measure. Extending $\theta$
by zero on $\operatorname{supp}\mu\setminus M$, we obtain
\begin{equation}\label{eq: 4.24}
\mu= \theta\mathcal H^{n-1}\lfloor_{\operatorname{supp}\mu}.
\end{equation}

Since $w_i\to w_\infty$ in $L^1_{\mathrm{loc}}(U)$, by lower semicontinuity of total variation, \eqref{eq: 2.23} and \eqref{eq: 4.21}, we have
\[
\begin{aligned}
\int_U \varphi \,\mathrm{d}|Dw_\infty|  \le \liminf_{i\to\infty} \int_U \varphi|\nabla w_i| \,\mathrm{d}x
=\lim_{i\to\infty} \int_U \varphi \, \mathrm{d}\|V_i\|
=\int_U \varphi \,\mathrm{d}\|V\| =\int_U \varphi \,\mathrm{d}\mu,
\end{aligned}
\]
for every $0\le\varphi\in C_c(U)$.
Since $w_\infty = \Phi(-1) + \sigma\chi_{\{w_\infty=\Phi(1)\}}$ a.e. on $U$, we have $D w_\infty = \sigma D\chi_{\{w_\infty=\Phi(1)\}}$.
Together with $\|\partial \{w_\infty=\Phi(1)\}\|=|D\chi_E|$ implies
\begin{equation}\label{eq: 4.25}
\sigma\|\partial \{w_\infty=\Phi(1)\}\| = |D w_\infty| \le \|V\|=\mu.
\end{equation}
as Radon measures on $U$. Hence $\sigma \|\partial \{x\in\Omega : u_\infty (x)=1\}\| \le \|V\|$ as Radon measures on $U$.
\end{proof}

\begin{prop}\label{prop: 4.7}
For each open set $U\subset\subset\Omega$ and $0<b<1$, $U\cap\{|u_i|\le1-b\}$ converges to $U\cap\operatorname{supp}\|V\|$ locally in the Hausdorff distance sense in $U$.
\end{prop}

\begin{proof}
Fix $0<b<1$ and a compact set $K\subset\subset U$.
By Lemma \ref{lem: 4.3} and Proposition \ref{prop: 4.6}, we have
\begin{equation}\label{eq: 4.27}
\sup_{x \in K \cap\{|u_i|\le 1-b\}} \operatorname{dist}(x, U \cap \operatorname{supp}\mu)\to 0,
\end{equation}
as $i\to\infty$.

We now show that
\begin{equation}\label{eq: 4.28}
\sup_{x\in K\cap\operatorname{supp}\mu} \operatorname{dist}(x,U\cap\{|u_i|\le1-b\}) \to 0,
\end{equation}
as $i\to\infty$.
Suppose otherwise. By compactness of $K$, there exist $x \in K\cap\operatorname{supp}\mu$ and $r>0$ with $B_{2r}(x) \subset\subset U$ such that
\[
B_{2r}(x)\cap\{|u_i|\le 1-b\}=\emptyset
\]
along a subsequence. Without loss of generality, we may assume that $u_i>1-b$ on $B_{2r}(x)$.

By \eqref{eq: 2.2} and \eqref{eq: 2.3}, choose $\lambda \ge 0$ such that $q\lambda F(t)\ge F'(t)$ for $1-b \le t\le1$. Set $H(t)=e^{-\lambda t}(t-1)$. Then
\[
qF(t) H'(t)+F'(t) H(t) =e^{-\lambda t} \left[qF(t) + (1-t)(q\lambda F(t)-F'(t))\right]  \ge q e^{-\lambda}F(t),
\]
for $1-b \le t\le1$. Choose $\eta\in C_c^\infty(B_{2r}(x))$ with $0\le\eta\le1$
and $\eta=1$ on $B_r(x)$.
Taking $\eta H(u_i)$ as a test function in \eqref{eq: 2.4},
we obtain
\[
\begin{aligned}
q e^{-\lambda} \int_{B_r(x)} \frac{F(u_i)}{\varepsilon_i} \,\mathrm{d}y
&\le -q \int_{B_{2r}(x)} \eta H'(u_i)P_{\varepsilon_i} \,\mathrm{d}y - \varepsilon_i^{p-1} \int_{B_{2r}(x)} H(u_i) |\nabla u_i|^{p-2} \nabla u_i \cdot \nabla\eta \,\mathrm{d}y\\
&\le C\int_{B_{2r}(x)} |P_{\varepsilon_i}| \,\mathrm{d}y + C\varepsilon_i^{\frac{p-1}{p}} \to 0, \qquad \text{as }i\to\infty,
\end{aligned}
\]
where we used Proposition \ref{prop: 4.5} and the H\"older's inequality. By \eqref{eq: 4.20} and \eqref{eq: 4.21}, we obtain $\mu(B_r(x))=0$, which is a contradiction. So, we obtain \eqref{eq: 4.28}. By \eqref{eq: 4.27} and \eqref{eq: 4.28}, we complete the proof of this Lemma.
\end{proof}

\section{Integrality of the limit varifold}\label{sec: 5}

In this section, we show that $\sigma^{-1}V$ is an integral varifold and complete the proofs of Theorem \ref{thm: 1.2}.

\begin{lem}\label{lem: 5.1}
Assume $p>1$ and $n\ge1$. Let $u_i \in W^{1,p}(B_3)$ be a weak of \eqref{eq: 2.4} in $B_3$. Suppose that $|u_i| \le 1$, $E_{\varepsilon_i}(u_i;B_2) \le E_0$,
and $F$ satisfies Assumption \ref{ass: 1.1}$(A)$.
There exist constants $C_p,C_{n,p}>0$, depending only on $p$ and on $n,p$, respectively, such that
\begin{equation}\label{eq: 5.1}
E_{\varepsilon_i} \left(u_i; B_1 \cap \{|u_i|\ge 1-b\} \right) \le C_p E_0 \frac{b}{\bar{d}_{F}-b} + C_{n,p} \varepsilon_i^{p-1} b(\bar{d}_{F}-b)^{p-1}
\end{equation}
for every $0<b\le\bar d_F/2$, where $\bar{d}_{F}$ is defined by Assumption \ref{ass: 1.1}$(A)$.
In particular, for $0<\varepsilon_i\le1$, we have
\begin{equation}\label{eq: 5.2}
E_{\varepsilon_i}\left(u_i; B_1\cap\{|u_i|\ge 1-b\} \right) \le C_* b,
\end{equation}
where $C_*:=\frac{2C_pE_0}{\bar d_F} + C_{n,p} \bar d_F^{p-1}$ is independent of $b$, $\varepsilon_i$, and $u_i$.
Consequently, for every $s>0$, choosing
\[
b_s := \min\left\{ \frac{\bar{d}_{F}}{2}, \;\frac{s}{2C_*} \right\}
\]
we have
\begin{equation}\label{eq: 5.3}
\int_{B_1\cap\{|u_i| \ge 1-b_s\}} \frac{F(u_i)}{\varepsilon_i} \,\mathrm{d}x < s
\qquad\text{for all }\; 0<\varepsilon_i\le 1.
\end{equation}
\end{lem}
\begin{proof}
Fix $0< b \le \frac{\bar d_F}{2}$ and set $q_b= \frac{b}{\bar d_F-b} \in(0,1]$. Define
\begin{equation}\label{eq: 5.4}
 H(s):=
 \begin{cases}
 0,                  & -1 \le s \le 1- \bar d_F,\\
 q_b(s-1+\bar d_F),  & 1-\bar d_F <s< 1-b,\\
 1-s,                & 1 \ge s \ge 1-b.
 \end{cases}
\end{equation}
Then, we have $H\in C^{0,1}([-1,1])$, $0\le H(s)\le b$ for $s\in[-1,1]$, and $-1\le H'(s) \le q_b$ for a.e. $s\in(-1,1)$.
Choose $\eta\in C_c^\infty(B_2)$ with $0\le\eta\le1$, $\eta=1$ on $B_1$, and $|\nabla\eta|\le4$. By the local $C^1$ regularity of $u_i$,
the implicit function theorem implies
\[
 \mathcal L^n\bigl( B_2\cap\{u_i=t\}\cap\{|\nabla u_i|>0\} \bigr)=0 \qquad\text{as } t\in\{1-\bar d_F,1-b\}.
\]
Then
\[
\nabla u_i=0  \quad\text{a.e. on } B_2\cap\{u_i=t\},  \qquad\text{as } t\in\{1-\bar d_F, 1-b\}.
\]
Consequently, $\eta H(u_i) \in W_0^{1,p}(B_2)$, with
\[
\nabla \bigl[\eta H(u_i)\bigr] = H(u_i) \nabla\eta + \eta H'(u_i) \nabla u_i  \qquad\text{a.e. in } B_2.
\]
Moreover,
\[
|\nabla u_i|^{p-2} \nabla u_i \in L^q(B_2; \mathbb R^n),  \qquad F'(u_i)\in L^\infty(B_2).
\]
Since $C_c^\infty(B_2)$ is dense in $W_0^{1,p}(B_2)$, taking $\eta H(u_i)$ as a test function in \eqref{eq: 2.4}, we obtain
\[
\begin{aligned}
0= &\varepsilon_i^{p-1} \int_{B_2} \eta H'(u_i) |\nabla u_i|^p \,\mathrm{d}x +  \varepsilon_i^{p-1} \int_{B_2} H(u_i)|\nabla u_i|^{p-2} \nabla u_i\cdot \nabla\eta \,\mathrm{d}x\\
& +\frac{1}{\varepsilon_i} \int_{B_2} \eta F'(u_i) H(u_i) \,\mathrm{d}x.
\end{aligned}
\]
This combining with \eqref{eq: 5.4}, we get
\begin{equation}\label{eq: 5.5}
\begin{aligned}
&\varepsilon_i^{p-1} \int_{B_2\cap\{u_i\ge1-b\}} \eta|\nabla u_i|^p \,\mathrm{d}x
- \frac{1}{\varepsilon_i} \int_{B_2} \eta F'(u_i)H(u_i) \,\mathrm{d}x\\
&\qquad = q_b \varepsilon_i^{p-1} \int_{B_2\cap\{1-\bar d_F<u_i<1-b\}} \eta|\nabla u_i|^p \,\mathrm{d}x
+\varepsilon_i^{p-1} \int_{B_2} H(u_i) |\nabla u_i|^{p-2} \nabla u_i \cdot \nabla\eta  \,\mathrm{d}x.
\end{aligned}
\end{equation}

By the definition of $F$, we have $F(u_i)\le -F'(u_i)(1-u_i)$ on $B_1\cap\{u_i\ge 1-b\}$. On $B_1\cap\{u_i\ge 1-b\}$, from the chain rule,
we get $H(u_i)=1-u_i$ and $H'(u_i)|\nabla u_i|^p=-|\nabla u_i|^p$ a.e.. Moreover, $F'(u_i) H(u_i)\le 0$ on $B_2$. By \eqref{eq: 5.5} and the Young's inequality, we obtain
\begin{equation}\label{eq: 5.6}
\begin{aligned}
&E_{\varepsilon_i}(u_i; B_1\cap\{u_i\ge1-b\})\\
&\le \varepsilon_i^{p-1} \int_{B_1\cap\{u_i\ge1-b\}} |\nabla u_i|^p \,\mathrm{d}x - \varepsilon_i^{-1} \int_{B_1\cap\{u_i\ge1-b\}} F'(u_i)(1-u_i) \,\mathrm{d}x\\
&\le q_b\varepsilon_i^{p-1} \int_{B_2}|\nabla u_i|^p\,\mathrm{d}x + b\varepsilon_i^{p-1} \int_{B_2} |\nabla u_i|^{p-1} |\nabla\eta| \,\mathrm{d}x\\
&\le 2q_b\varepsilon_i^{p-1} \int_{B_2}|\nabla u_i|^p\,\mathrm{d}x + C_p\varepsilon_i^{p-1} q_b^{1-p} b^p \int_{B_2} |\nabla\eta|^p \,\mathrm{d}x\\
&\le C_p E_0 \frac{b}{\bar d_F-b} + C_{n,p} \varepsilon_i^{p-1} b (\bar d_F-b)^{p-1}.
\end{aligned}
\end{equation}
where $C_p$ and $C_{n,p}$ depend only on $p$ and on $n,p$, respectively. Since $\Delta_p(-u_i)=-\Delta_p u_i$,
the function $-u_i$ solves \eqref{eq: 2.4} with potential $s\mapsto F(-s)$ and has the same energy.
The same argument shows that \eqref{eq: 5.6} bounds the energy on $B_1\cap\{u_i\le-1+b\}$ as well. This proves \eqref{eq: 5.1}.

For $0<\varepsilon_i<1$, the inequalities $(\bar d_F-b)^{-1} \le \frac{2}{\bar d_F}$ and $(\bar d_F-b)^{p-1}\le\bar d_F^{p-1}$ imply \eqref{eq: 5.2}.
By the choice of $b_s$,
\[
\int_{B_1\cap\{|u_i|\ge1-b_s\}} \frac{F(u_i)}{\varepsilon_i} \,\mathrm{d}x
\le E_{\varepsilon_i} \bigl(u_i;B_1\cap\{|u_i|\ge1-b_s\}\bigr) \le C_* b_s \le \frac{s}{2}<s.
\]
This proves \eqref{eq: 5.3}.
\end{proof}

Let $u_\varepsilon$ be a weak solution of \eqref{eq: 1.2} in an open set $U$. For convenience, we recall the definitions of $e_\varepsilon$ and $P_\varepsilon$
\begin{equation}\label{eq: 5.7}
\begin{aligned}
e_\varepsilon = \frac{\varepsilon^{p-1}}{p} |\nabla u_\varepsilon|^p + \frac{F(u_\varepsilon)}{\varepsilon}
\qquad P_\varepsilon = \frac{p-1}{p} \varepsilon^{p-1} |\nabla u_\varepsilon|^p - \frac{F(u_\varepsilon)}{\varepsilon}.
\end{aligned}
\end{equation}
Hence, we have
\[
e_\varepsilon = \varepsilon^{p-1} |\nabla u_\varepsilon|^p - P_\varepsilon,
\]
Define $T:\mathbb R^n \to \mathbb R^{n-1}$ by $T(x)=(x_1, \cdots, x_{n-1})$ and $T^\bot(x)=x_n$, where $x=(x_1, \cdots, x_{n-1}, x_n)$. Moreover, define
\[
\nu_{\varepsilon}:=
\left\{
\begin{aligned}
& \frac{\nabla u_{\varepsilon}}{|\nabla u_{\varepsilon}|}, & \text{if} \quad |\nabla u_{\varepsilon}| \neq 0, \\
& 0, & \text{if} \quad |\nabla u_{\varepsilon}| = 0.
\end{aligned}
\right.
\]

\begin{lem}\label{lem: 5.2}
Suppose
\begin{enumerate}
\item[(1)] $N \ge 1$ is an integer, $Y$ is a subset of $\mathbb R^n$, $0<R<\infty$, $0<\eta<1$, $0<a<\infty$,
$0<\varepsilon<\infty$, $\max\{1,N-1\} < M <\infty$, $0<E_0<\infty$ and $-\infty \le  t_1<t_2 \le \infty$.
\item[(2)] $2\le \#Y \le N+1$, $T(y)=0$ for all $y\in Y$, $Y \subset \{t_1+a < x_n < t_2-a\}$ and $|y-x|>3a$ for any distinct $x,y\in Y$.
\item[(3)] $(M+1)\operatorname{diam}Y < R$, and denote $\widetilde R \equiv M \operatorname{diam}Y$.
\item[(4)] On $\{x\in\mathbb R^n : \operatorname{dist}(x,Y)<R\} \subset U$, $u_\varepsilon$ is a weak solution of
$\varepsilon^{p-1} \Delta_p u_\varepsilon=\varepsilon^{-1} F'(u_\varepsilon)$ on $U$, and
\[
|u_\varepsilon| \le 1, \qquad H:=\|(P_\varepsilon)_+ \|_{L^\infty(\{x : \operatorname{dist}(x,Y)<R\})}<\infty.
\]
\item[(5)] For each $x=(x_1,\cdots,x_n)\in Y$,
\[
\begin{aligned}
\int_0^R\frac{1}{\tau^n} \int_{B_\tau(x)\cap\{y_n=t_j\}} & \left| e_\varepsilon(y)(y_n-x_n)
- \varepsilon^{p-1} u_{\varepsilon,x_n} (y-x) \cdot \nabla u_\varepsilon |\nabla u_\varepsilon|^{p-2} \right| \, \mathrm{d}\mathcal H^{n-1}(y)\,\mathrm{d}\tau\\
&\quad \le \gamma:=6(N+1)^2M (\eta + E_0^{1/2} \eta^{1/2})
\end{aligned}
\]
for $j=1,2$ (note that in case of $t_1=-\infty$ or $t_2=\infty$, the above condition holds trivially).
\item[(6)] For each $x\in Y$ and $a \le  r \le  R$
\begin{equation}\label{eq: 5.8}
\begin{aligned}
&\int_{B_r(x)} \left( |P_\varepsilon(y)| +(1-\nu_{\varepsilon,n}^2) \varepsilon^{p-1}|\nabla u_\varepsilon(y)|^p \right) \, \mathrm{d}y \le \eta r^{n-1},\\
&\int_{B_r(x)} \varepsilon^{p-1} |\nabla u_\varepsilon(y)|^p \,\mathrm{d}y  \le  E_0 r^{n-1}.
\end{aligned}
\end{equation}
\end{enumerate}
Then the following holds:
\begin{enumerate}
\item[(A)] There exists $t_3\in(t_1,t_2)$ such that $|x_n-t_3|>a$ and
\begin{equation}\label{eq: 5.9}
\begin{aligned}
&\int_0^{\widetilde R} \frac{1}{\tau^n} \int_{B_\tau(x)\cap\{y_n=t_3\}} \left| e_\varepsilon(y)(y_n-x_n)
- \varepsilon^{p-1} u_{\varepsilon,x_n} (y-x) \cdot \nabla u_\varepsilon |\nabla u_\varepsilon|^{p-2} \right| \,\mathrm{d}\mathcal H^{n-1}(y)\,\mathrm{d}\tau\\
&\quad \le  3 (N+1) N M (\eta+E_0^{1/2}\eta^{1/2}) \le \gamma
\end{aligned}
\end{equation}
for each $x\in Y$, where $\gamma$ be defined in $(5)$
\item[(B)] Let
\[
\begin{aligned}
&Y_1:=Y\cap\{x:t_1<x_n<t_3\},\qquad Y_2:=Y\cap\{x:t_3<x_n<t_2\},\\
&S_0:=\{x:t_1<x_n<t_2 \,\text{and}\, \operatorname{dist}(x,Y)<R\},\\
&S_1:=\{x:t_1<x_n<t_3 \,\text{and}\, \operatorname{dist}(x,Y_1)<\widetilde R\},\\
&S_2:=\{x:t_3<x_n<t_2 \, \text{and}\, \operatorname{dist}(x,Y_2)<\widetilde R\},
\end{aligned}
\]
then $Y_1$ and $Y_2$ are non-empty and for any $x\in Y$,
\begin{equation}\label{eq: 5.10}
\begin{aligned}
&\frac{1}{\widetilde R^{n-1}} \left\{ \int_{S_1} e_\varepsilon(y) \,\mathrm{d}y  + \int_{S_2} e_\varepsilon(y) \,\mathrm{d}y\right\}\\
&\quad \le \left( 1+\frac{1}{M} \right)^{n-1} \left\{\frac{1}{R^{n-1}} \int_{S_0} e_\varepsilon(y) \,\mathrm{d}y + 2\gamma+\omega_n H R\right\}.
\end{aligned}
\end{equation}
Moreover, $(M+1)\operatorname{diam}Y_j<\widetilde R$ for $j=1,2$.
\end{enumerate}
\end{lem}

\begin{proof}
Let $\rho_2:\mathbb R\to[0,1]$ be a smooth approximation to the characteristic function of the set $S\equiv\{y\in\mathbb R^n:t_1<y_n<t_2\}$
which depends only on $y_n$.
Let $x\in Y$ (and change the coordinates so that $x=0$) and let $0 \le \rho_1(|y|) \le 1$ be a smooth approximation of the characteristic function of $B_r(0)$,
where $0<r<R$.

In \eqref{eq: 3.31}, we let $g(y)=\rho_1(|y|)\rho_2(y_n)y$,
\[
\begin{aligned}
&\int_U e_\varepsilon \bigl(n \rho_1(|y|) \rho_2(y_n) + \rho_1'(|y|) \rho_2(y_n) |y| + \rho_1(|y|)\rho_2'(y_n)y_n \bigr)\,\mathrm{d}y\\
&=\int_U \varepsilon^{p-1} |\nabla u_\varepsilon|^{p-2} \biggl( |\nabla u_\varepsilon|^2 \rho_1(|y|) \rho_2(y_n)
+ \frac{(y\cdot\nabla u_\varepsilon)^2}{|y|} \rho_1'(|y|) \rho_2(y_n)\\
&\qquad\qquad + u_{\varepsilon,x_n} (y\cdot\nabla u_\varepsilon) \rho_1(|y|)\rho_2'(y_n) \biggr)\,\mathrm{d}y.
\end{aligned}
\]
After letting $\rho_1\to\chi_{B_r(0)}$ and dividing by $r^n$, we have
\[
\begin{aligned}
&\frac{1}{r^n} \int_{B_r} (n e_\varepsilon - \varepsilon^{p-1} |\nabla u_\varepsilon|^p) \rho_2(y_n)\,\mathrm{d}y
+ \frac{1}{r^n} \int_{B_r} \bigl( e_\varepsilon y_n - \varepsilon^{p-1} |\nabla u_\varepsilon|^{p-2} (y\cdot \nabla u_\varepsilon) u_{\varepsilon,x_n} \bigr) \rho_2'(y_n) \,\mathrm{d}y\\
&=\frac{1}{r^{n-1}} \int_{\partial B_r} e_\varepsilon\rho_2(y_n)\,\mathrm{d}\sigma(y)
- \frac{\varepsilon^{p-1}}{r^{n+1}} \int_{\partial B_r} |\nabla u_\varepsilon|^{p-2} (y\cdot \nabla u_\varepsilon)^2 \rho_2(y_n) \,\mathrm{d}\sigma(y),
\end{aligned}
\]
which implies
\[
\begin{aligned}
\frac{d}{dr}& \left\{\frac{1}{r^{n-1}} \int_{B_r} e_\varepsilon \rho_2(y_n) \,\mathrm{d}y\right\}=(1-n)\frac{1}{r^n} \int_{B_r} e_\varepsilon \rho_2(y_n)\,\mathrm{d}y
+ \frac{1}{r^{n-1}} \int_{\partial B_r} e_\varepsilon\rho_2(y_n) \,\mathrm{d}\sigma(y)\\
&=\frac{1}{r^n} \int_{B_r} e_\varepsilon \rho_2(y_n)\,\mathrm{d}y+\frac{1}{r^{n-1}} \int_{\partial B_r} e_\varepsilon\rho_2(y_n)\,\mathrm{d}\sigma(y)
- \frac{1}{r^n} \int_{B_r} \varepsilon^{p-1}|\nabla u_\varepsilon|^p \rho_2(y_n)\,\mathrm{d}y\\
&\quad+\frac{1}{r^n}\int_{B_r} \bigl( e_\varepsilon y_n - \varepsilon^{p-1}|\nabla u_\varepsilon|^{p-2} (y\cdot\nabla u_\varepsilon)u_{\varepsilon,x_n} \bigr) \rho_2'(y_n)\,\mathrm{d}y\\
&\quad - \frac{1}{r^{n-1}}\int_{\partial B_r} e_\varepsilon\rho_2(y_n)\,\mathrm{d}\sigma(y)
+\frac{\varepsilon^{p-1}}{r^{n+1}} \int_{\partial B_r}|\nabla u_\varepsilon|^{p-2}(y\cdot\nabla u_\varepsilon)^2\rho_2(y_n) \,\mathrm{d}\sigma(y)\\
&=-\frac{1}{r^n}\int_{B_r}P_\varepsilon\rho_2(y_n)\,\mathrm{d}y
+\frac{1}{r^n}\int_{B_r}\bigl( e_\varepsilon y_n - \varepsilon^{p-1}|\nabla u_\varepsilon|^{p-2} (y\cdot\nabla u_\varepsilon)u_{\varepsilon,x_n} \bigr) \rho_2'(y_n) \,\mathrm{d}y\\
&\quad + \frac{\varepsilon^{p-1}}{r^{n+1}} \int_{\partial B_r}|\nabla u_\varepsilon|^{p-2} (y\cdot\nabla u_\varepsilon)^2\rho_2(y_n) \,\mathrm{d}\sigma(y).
\end{aligned}
\]
After integrating over $[r,R]$ and letting $\rho_2\to\chi_S$,
\begin{equation}\label{eq: 5.11}
\begin{aligned}
&\frac{1}{R^{n-1}}\int_{S\cap B_R}e_\varepsilon\,\mathrm{d}y
=\frac{1}{r^{n-1}}\int_{S\cap B_r}e_\varepsilon\,\mathrm{d}y - \int_r^R\frac{1}{\tau^n}\int_{B_\tau\cap S} P_\varepsilon \,\mathrm{d}y\,\mathrm{d}\tau\\
&+\varepsilon^{p-1}\int_{(B_R\setminus B_r)\cap S} |\nabla u_\varepsilon|^{p-2} \frac{(y\cdot\nabla u_\varepsilon)^2}{|y|^{n+1}} \,\mathrm{d}y\\
&\quad -\sum_{\substack{j=1,2\\t_j\in\mathbb R}}(-1)^j \int_r^R\frac{1}{\tau^n} \int_{B_\tau\cap\{y_n=t_j\}} \bigl[ e_\varepsilon y_n
- \varepsilon^{p-1}|\nabla u_\varepsilon|^{p-2} u_{\varepsilon,x_n}(y\cdot\nabla u_\varepsilon) \bigr] \,\mathrm{d}\mathcal H^{n-1}(y)\,\mathrm{d}\tau\\
& \ge \frac{1}{r^{n-1}}\int_{S\cap B_r}e_\varepsilon\,\mathrm{d}y - \omega_nH(R-r)\\
&\quad - \int_r^R\frac{1}{\tau^n}\int_{B_\tau\cap\partial S} \left| e_\varepsilon y_n - \varepsilon^{p-1}|\nabla u_\varepsilon|^{p-2}
u_{\varepsilon,x_n}(y\cdot\nabla u_\varepsilon) \right| \,\mathrm{d}\mathcal H^{n-1}(y)\,\mathrm{d}\tau\\
& \ge \frac{1}{r^{n-1}}\int_{S\cap B_r}e_\varepsilon\,\mathrm{d}y - 2\gamma-\omega_nH(R-r),
\end{aligned}
\end{equation}
where we using the fact that $P_\varepsilon \le  H$ and $(5)$.

Next, since $Y$ has no more that $N+1$ elements, choose $\widetilde y,\widetilde z\in Y$ such that $\widetilde z_n-\widetilde y_n
\ge \operatorname{diam}Y/N$ and that there is no element of $Y$ in $\{x\in\mathbb R^n : \widetilde y_n < x_n < \widetilde z_n\}$.
Let $\widetilde t_1=\widetilde y_n+\frac{\widetilde z_n-\widetilde y_n}{3}$ and $\widetilde t_2=\widetilde z_n-\frac{\widetilde z_n-\widetilde y_n}{3}$.
Now, we will prove that there exists $t\in[\widetilde t_1,\widetilde t_2]$ which satisfies $(A)$. For $t\in[\widetilde t_1,\widetilde t_2]$ and $x\in Y$,
we have $|x_n-t| \ge (\widetilde z_n-\widetilde y_n)/3>a$, so $B_\tau(x)\cap\{y_n=t\}=\emptyset$ for $0<\tau \le  a$.

We first observe, for $x\in Y$ and $y\in B_r(x)$,
\[
\begin{aligned}
I&\equiv\left| e_\varepsilon(y)(y_n-x_n) - \varepsilon^{p-1} |\nabla u_\varepsilon|^{p-2} u_{\varepsilon,x_n}(y-x)\cdot \nabla u_\varepsilon \right|\\
&=\left|(-P_\varepsilon)(y_n-x_n) + \varepsilon^{p-1}|\nabla u_\varepsilon|^p \bigl((y_n-x_n)-\nu_{\varepsilon,n} (y-x)\cdot\nu_\varepsilon\bigr) \right|\\
& \le  |P_\varepsilon|r + \varepsilon^{p-1}|\nabla u_\varepsilon|^p r \left(1-\nu_{\varepsilon,n}^2 + \sqrt{1-\nu_{\varepsilon,n}^2} \right).
\end{aligned}
\]
Using $(6)$, we compute
\[
\begin{aligned}
\sum_{x\in Y}\int_{\widetilde t_1}^{\widetilde t_2}
\int_0^{\widetilde R} \frac{1}{\tau^n} \int_{B_\tau(x)\cap\{y_n=t\}} I \,\mathrm{d}\mathcal H^{n-1}(y)\,\mathrm{d}\tau \,\mathrm{d}t
&=\sum_{x\in Y}\int_a^{\widetilde R}\frac{1}{\tau^n} \int_{B_\tau(x)\cap\{\widetilde t_1<y_n<\widetilde t_2\}} I \,\mathrm{d}y \,\mathrm{d}\tau\\
&\le (N+1) \widetilde R (\eta+E_0^{1/2}\eta^{1/2}).
\end{aligned}
\]
Thus, we may choose $t_3\in[\widetilde t_1,\widetilde t_2]$ such that
\[
\int_0^{\widetilde R}\frac{1}{\tau^n} \int_{B_\tau(x)\cap\{y_n=t_3\}} I \,\mathrm{d}\mathcal H^{n-1}(y)\,\mathrm{d}\tau
 \le  \frac{(N+1) \widetilde R (\eta+E_0^{1/2}\eta^{1/2})}{\widetilde t_2-\widetilde t_1}
\]
for all $x\in Y$. Since $\widetilde t_2-\widetilde t_1 \ge \operatorname{diam}Y/(3N)$, we have $\widetilde R/(\widetilde t_2-\widetilde t_1) \le 3 N M$,
and we obtain $(A)$.

Define $S_1$ and $S_2$ as in $(B)$. For any $x\in Y$, we have $S_1\cup S_2\subset B_{\widetilde R + \operatorname{diam}Y}(x)\cap S$, thus
\[
\begin{aligned}
\frac{1}{\widetilde R^{n-1}} \left\{\int_{S_1} e_\varepsilon(y)\,\mathrm{d}y + \int_{S_2}e_\varepsilon(y)\,\mathrm{d}y\right\}
&\le \frac{1}{\widetilde R^{n-1}} \int_{B_{\widetilde R+\operatorname{diam}Y}(x)\cap S} e_\varepsilon(y)\,\mathrm{d}y\\
&\le \left(1+\frac{1}{M} \right)^{n-1} \left\{\frac{1}{R^{n-1}}\int_{B_R(x)\cap S}e_\varepsilon(y)\,\mathrm{d}y + 2\gamma+\omega_nHR\right\}
\end{aligned}
\]
where using \eqref{eq: 5.11} and $(3)$ in the last inequality. Finally, noting that $B_R(x)\cap S\subset S_0$, we obtain \eqref{eq: 5.10}. Moreover, we also have
\[
\begin{aligned}
(M+1)\operatorname{diam}Y_j
& \le (M+1)\bigl(\operatorname{diam}Y - (\widetilde z_n-\widetilde y_n)\bigr)\\
& \le (M+1)\frac{N-1}{N} \operatorname{diam}Y < M\operatorname{diam}Y = \widetilde R  \qquad\text{for } j=1,2.
\end{aligned}
\]
This proves $(B)$.
\end{proof}


\begin{lem}\label{lem: 5.3}
Given $0<R<\infty$, $0<E_0<\infty$, $0<s<1$ and $N$ is a positive integer, there exists $\eta=\eta(n,p,N,E_0,R,s)>0$ with the following property:
Assume
\begin{enumerate}
\item[(1)] $Y\subset\mathbb R^n$ has $N$ elements, $T(y)=0$ for all $y\in Y$, $0<a\le R$, $|y-z|>3a$ for all distinct $y,z\in Y$
and $\operatorname{diam}Y \le \eta R$.
\item[(2)] On $\{x\in\mathbb R^n : \operatorname{dist}(x,Y)<R\}\subset U$, $u_\varepsilon$ is a weak solution of
$\varepsilon^{p-1} \Delta_pu_\varepsilon = \varepsilon^{-1} F'(u_\varepsilon)$ on $U$, and
\[
|u_\varepsilon| \le 1,\qquad
H:=\|(P_\varepsilon)_+\|_{L^\infty (\{x:\operatorname{dist}(x,Y)<R\})}<\infty.
\]
\item[(3)] For each $x\in Y$ and $a \le  r \le  R$,
\begin{equation}\label{eq: a4}
\int_{B_r(x)} \left( |P_\varepsilon(y)| + (1-\nu_{\varepsilon,n}(y)^2) \varepsilon^{p-1} |\nabla u_\varepsilon(y)|^p \right) \,\mathrm{d}y  \le \eta r^{n-1},
\end{equation}
and
\[
\int_{B_r(x)} \varepsilon^{p-1} |\nabla u_\varepsilon(y)|^p \,\mathrm{d}y \le E_0 r^{n-1}.
\]
\end{enumerate}
Then there exist $-\infty=t_0<t_1<\cdots<t_{N-1}<t_N=\infty$ such that, for each $x\in Y$, we can choose a set  $S_x=\{z:t_{j-1}<z_n<t_j\}$
so that $S_x\cap Y=\{x\}$, $B_a(x)\subset S_x$ and
\begin{equation}\label{eq: 5.12}
\begin{aligned}
\sum_{x\in Y}\frac{1}{a^{n-1}} \int_{S_x \cap B_a(x)} e_\varepsilon(y) \,\mathrm{d}y
& \le  s+\frac{1+s}{R^{n-1}} \int_{\{y:\operatorname{dist}(y,Y)<R\}} e_\varepsilon(y) \,\mathrm{d}y + C(n,N)\, H R
\end{aligned}
\end{equation}
holds, where $C=C(n,N)>0$ depends only on $n$ and $N$.
\end{lem}

\begin{proof}
For given $R$, $s$ and $N$, choose $M>\max\{1,N\}$ sufficiently large such that
\begin{eqnarray}\label{eq: e4}
\left( 1 + \frac{1}{M} \right)^{(n-1)(N-1)} \le 1+s
\end{eqnarray}
and take $\eta$ sufficiently small such that $(M+1)\eta<1$.

For $N\ge 2$, starting $t_1=-\infty$ and $t_2=\infty$. By Lemma \ref{lem: 5.2},
there exists $t_3 \in (t_1, t_2)$ such that
\[
Y_1 = Y \cap \{x_n < t_3\}, \qquad Y_2 =Y \cap \{x_n > t_3\},
\]
where $Y_1$ and $Y_2$ are non-empty, $Y_1 \cup Y_2=Y$ and $Y_1 \cap Y_2 =\emptyset$.
Since $Y\subset\mathbb R^n$ has $N$ elements, we inductively apply Lemma \ref{lem: 5.2} to each subset of $Y$ with at least two elements
After $N-1$ divisions, we obtain $-\infty = t_0 < t_1 < \cdots < t_{N-1} < t_N=\infty$ such that, for each $x\in Y$, we can choose
\[
S_x:=\{z : t_{j-1} < z_n <t_j\},
\]
so that
\[
S_x \cap Y= \{x\},  \qquad  B_a(x) \subset S_x,
\]
where $a$ is as in $(1)$.

By applying \eqref{eq: 5.10} inductively $N-1$ times  and using \eqref{eq: 5.11} with $S_x\cap B_a(x)$, we obtain
\[
\begin{aligned}
\sum_{x\in Y} \frac{1}{a^{n-1}} \int_{S_x \cap B_a(x)} e_\varepsilon(y) \,\mathrm{d}y
&\le \left( 1+\frac{1}{M} \right)^{(n-1)(N-1)} \frac{1}{R^{n-1}} \int_{\{y : \operatorname{dist}(y,Y)<R\}}e_\varepsilon(y) \,\mathrm{d}y\\
&\quad + \left[ N+\sum_{j=1}^{N-1} \left(1+\frac{1}{M}\right)^{(n-1)j} \right](2\gamma + \omega_n H R)\\
\end{aligned}
\]
where $\gamma$ is defined in $(5)$ of Lemma \ref{lem: 5.2} and $H$ is as in $(2)$.
By the choice of $M$, we have
\[
N+\sum_{j=1}^{N-1} \left( 1+\frac{1}{M} \right)^{(n-1)j} \le 3 N-2.
\]
Combining this with \eqref{eq: e4} and taking $\eta$ sufficiently small such that $2(3N-2)\gamma\le s$, we get
\[
\sum_{x\in Y} \frac{1}{a^{n-1}} \int_{S_x \cap B_a(x)} e_\varepsilon(y) \,\mathrm{d}y \le \frac{1+s}{R^{n-1}}\int_{\{y : \operatorname{dist}(y,Y)<R\}} e_\varepsilon(y) \,\mathrm{d}y + s + C(n,N)\, H R,
\]
where $C=C(n,N)>0$ depends only on $n$ and $N$.
For $N=1$, the conclusion follows directly from \eqref{eq: 5.11}. This proves \eqref{eq: 5.12}.
\end{proof}

\begin{prop}\label{prop: 5.4}
Assume that $m\ge p>1$ and that $F$ satisfies Assumption \ref{ass: 1.1}$(A)$. Given $0<s<1$ and $0<b<1$, for every large $L>1$, there exist $0<\eta<1$
(which also depend on $p,n,F$ and $L$) with the following property:

Assume $0<\varepsilon<1$, $|u_\varepsilon(0)| \le 1-b$ and $u_\varepsilon$ is a weak solution of
$\varepsilon^{p-1}\Delta_pu_\varepsilon =\varepsilon^{-1}F'(u_\varepsilon)$ with $|u_\varepsilon| \le 1$ on $B_{4\varepsilon L}(0)$, and
\begin{equation}\label{eq: 5.13}
\int_{B_{4\varepsilon L}(0)}\left[|P_\varepsilon(x)|+(1-\nu_{\varepsilon,n}^2(x))\varepsilon^{p-1} |\nabla u_\varepsilon(x)|^p\right]\,\mathrm{d}x
\le \eta(4\varepsilon L)^{n-1}.
\end{equation}
Then, we have
\begin{equation}\label{eq: d13}
T^{-1}(0) \cap \{x \in B_{2\varepsilon L}(0) \,:\, u_\varepsilon(x)=u_\varepsilon(0)\}=\{0\}
\end{equation}
and
\begin{equation}\label{eq: 5.14}
 \left|\frac{1}{\omega_{n-1}(\varepsilon L)^{n-1}} \int_{B_{\varepsilon L}(0)} e_\varepsilon(x)\,\mathrm{d}x-\sigma\right| \le s.
\end{equation}
\end{prop}

\begin{proof}
We rescale the domain by $\varepsilon$ for convenience. Set $u(y)=u_\varepsilon(\varepsilon y)$ and $\nu_n(y)=\nu_{\varepsilon,n}(\varepsilon y)$
for $y\in B_{4L}(0)$. Then $u$ satisfies $\Delta_p u = F'(u)$ in $B_{4L}(0)$.

Let $g:\mathbb R\to[-1,1]$ be the unique solution of the ODE
\[
\left\{
\begin{aligned}
& g'(t)=\left(\frac{p}{p-1}F(g(t))\right)^\frac{1}{p} \ge 0, \quad \text{in } \mathbb R, \\
& g(0)=u_\varepsilon(0), \quad \lim_{t\to\pm\infty}g(t)=\pm1.
\end{aligned}
\right.
\]
We note that
\[
\int_{-\infty}^{+\infty} |g'(t)|^p \,\mathrm{d}t = \int_{-\infty}^{+\infty} \left(\frac{p}{p-1}F(g(t))\right)^\frac{p-1}{p}|g'(t)| \,\mathrm{d}t
=\int_{-1}^{+1} \left(\frac{p}{p-1}F(s)\right)^\frac{p-1}{p}\,\mathrm{d}s=\sigma.
\]
We also identify $g$ on $\mathbb R^n$ by $g(x_1,\ldots,x_n)=g(x_n)$.

For given $s$ and $b$, we fix a suitable $L>0$ so that
\begin{equation}\label{eq: d21}
\left|\int_{-L}^{L} \left(1-\frac{t^2}{L^2}\right)^{(n-1)/2} \left(\frac{1}{p}|g'(t)|^p+F(g(t))\right) \,\mathrm{d}t-\sigma\right| \le \frac{s}{2},
\end{equation}
whenever $|g(0)| \le 1-b$. Then, we obtain
\begin{equation}\label{eq: 5.15}
\left|\frac{1}{\omega_{n-1}L^{n-1}} \int_{B_L(0)} \left(\frac{1}{p}|\nabla g(x)|^p+F(g(x))\right) \,\mathrm{d}x-\sigma\right| \le \frac{s}{2},
\end{equation}
whenever $|g(0)| \le 1-b$.

From \eqref{eq: 2.3} and $m\ge p$, there exists $C=C(p,F)>0$ such that $-F'(t)\le C(1-t)^{p-1}$ and $F'(t)\le C(1+t)^{p-1}$ for every $t\in[-1,1]$.
Then, we obtain in the weak sense
\[
\begin{aligned}
 -\Delta_p (1-u) + C(1-u)^{p-1} &=F'(u)+C(1-u)^{p-1} \ge0, \qquad \text{in } B_{4L}\\
 -\Delta_p (1+u) + C(1+u)^{p-1} &=-F'(u)+C(1+u)^{p-1} \ge0, \qquad \text{in } B_{4L}.
\end{aligned}
\]
Since $|u(0)| \le 1-b<1$ in $B_{4L}$, the strong maximum principle \cite[Theorem 5]{Vaz84} implies that $1-u>0$ and $1+u>0$ in $B_{4L}$. Hence $|u|<1$ in $B_{4L}$.

We now show that $|u| \le 1-b_0$ on $\overline B_{3L}$ for some $b_0=b_0(n,p,F,b,L)>0$.
Otherwise, by the interior estimate used in \eqref{eq: 2.14} and the Arzel\`{a}--Ascoli theorem, after passing to a subsequence
we have $u_j\to v$ in $C^1(\overline B_{7L/2})$.
Then we obtain that $v$ is a weak solution of $\Delta_p v = F'(v)$ in $B_{7L/2}$. Since $|v(0)| \le 1-b$ and $\max\limits_{\overline B_{3L}} |v|=1$,
this contradicts the strong maximum principle.

Define a function $z:B_{3L}\to\mathbb R$ by setting
\[
z(y)=g^{-1}(u(y)).
\]
where $g^{-1}:(-1,1)\to\mathbb R$ is the inverse function of $g$. Since $|u| \le 1-b_0$ on $B_{3L}$, $z$ is well-defined and
\[
g'(z(y))=\left(\frac{p}{p-1} F(g(z(y))) \right)^\frac{1}{p} = \left(\frac{p}{p-1}F(u(y))\right)^\frac{1}{p}
\ge \min_{|t| \le 1-b_0}\left(\frac{p}{p-1}F(t)\right)^\frac{1}{p}>0
\]
for $y\in B_{3L}$.

By the interior estimate \eqref{eq: 2.14} and the bounds for $g^{-1}$ on $[-1+b_0,1-b_0]$, we have $z\in C^{1,\alpha}(B_{3L})$
and $\|z\|_{C^{1,\alpha}(B_{3L})} \le  C$, where $C$ depends only on $n,p,F,b,L$. Thus, with
\[
\frac{p-1}{p} |\nabla u|^p-F(u)=\frac{p-1}{p}(g'(z))^p |\nabla z|^p - \frac{p-1}{p}(g'(z))^p=\frac{p-1}{p} (g'(z))^p(|\nabla z|^p-1),
\]
\[
(1-\nu_n^2) |\nabla u|^p=(g'(z))^p |\nabla z|^{p-2} (|\nabla z|^2-z_{y_n}^2),
\]
where the right-hand side of the second identity is defined to be zero at $\nabla z=0$, which together with \eqref{eq: 5.13} yields
\begin{equation*}
\begin{aligned}
\eta(4\varepsilon L)^{n-1}  \ge  & \int_{B_{3\varepsilon L}(0)} \left( |P_\varepsilon(x)|
+ (1-\nu_{\varepsilon,n}^2(x)) \varepsilon^{p-1} |\nabla u_\varepsilon(x)|^p \right)\,\mathrm{d}x \\
= & \int_{B_{3\varepsilon L}(0)} \left(\left| \frac{p-1}{p} \varepsilon^{p-1}|\nabla u_\varepsilon(x)|^p - \frac{1}{\varepsilon}F(u_\varepsilon(x)) \right|
+ (1-\nu_{\varepsilon,n}^2(x)) \varepsilon^{p-1} |\nabla u_\varepsilon(x)|^p\right)\,\mathrm{d}x \\
= & \varepsilon^{n-1}\int_{B_{3L}(0)} \left( \left|\frac{p-1}{p}|\nabla u(y)|^p-F(u(y))\right| + (1-\nu_n(y)^2) |\nabla u(y)|^p \right)\,\mathrm{d}y \\
= & \varepsilon^{n-1}\int_{B_{3L}(0)} (g'(z))^p\left( \frac{p-1}{p}\left||\nabla z|^p -1\right|+|\nabla z|^{p-2} (|\nabla z|^2-z_{y_n}^2) \right)\,\mathrm{d}y.
\end{aligned}
\end{equation*}
Combining this with $(g'(z))^p=qF(u) \ge \min_{|t| \le 1-b_0} qF(t)>0$ on $B_{3L}$, we have
\begin{equation}\label{eq: 5.16}
\eta\frac{(4L)^{n-1}}{\min\limits_{|t| \le 1-b_0}qF(t)}  \ge  \int_{B_{3L}(0)}\left(\frac{p-1}{p}\left||\nabla z(y)|^p-1\right|
 +|\nabla z(y)|^{p-2}\left||\nabla z(y)|^2-z_{y_n}^2(y)\right|\right)\,\mathrm{d}y.
\end{equation}

Let
\[
f(y)=\frac{p-1}{p}\left||\nabla z(y)|^p-1\right|+|\nabla z(y)|^{p-2}\left||\nabla z(y)|^2-z_{y_n}^2(y)\right|.
\]
For $p>1$, the maps $\xi\mapsto|\xi|^p$ and $\xi\mapsto|\xi|^{p-2}|\xi'|^2$ are locally Lipschitz, where the second map is defined to be zero at $\xi=0$.
Hence $\|f\|_{C^{0,\alpha}(B_{3L})} \le  C$. Take $x_0\in B_{2L}$ such that
\[
\|f\|_{L^\infty(B_{2L})} \le 2f(x_0).
\]
For any $0<r<L$ and $y\in B_r(x_0)\subset B_{3L}$, we have
\[
|f(x_0)| \le  |f(y)|+\|f\|_{C^{0,\alpha}(B_{3L})}r^\alpha.
\]
Integrating over $B_r(x_0)$ and using \eqref{eq: 5.16}, we obtain
\[
|f(x_0)| \le  C\left(\frac{1}{r^n}\eta+r^\alpha\right).
\]
By taking $r=\eta^{\frac{1}{n+1}}<L$, we conclude $|f(x_0)| \le  C(\eta^{\frac{1}{n+1}}+\eta^{\frac{\alpha}{n+1}})$. This implies that
\begin{equation}\label{eq: 5.17}
\left\||\nabla z|^p-1\right\|_{L^\infty(B_{2L})} \le  q\|f\|_{L^\infty(B_{2L})} \le  C\eta^{\frac{\alpha}{n+1}}
\end{equation}
and
\begin{equation}\label{eq: 5.18}
\left\||\nabla z|^{p-2}\left||\nabla z|^2-z_{y_n}^2\right|\right\|_{L^\infty(B_{2L})} \le \|f\|_{L^\infty(B_{2L})} \le  C\eta^{\frac{\alpha}{n+1}}.
\end{equation}

By \eqref{eq: 5.17} and \eqref{eq: 5.18}, taking $\eta$ sufficiently small, we obtain
\[
\|z(y)\pm y_n\|_{C^1(B_{2L})} \le  C\eta^{\alpha/(2(n+1))}.
\]
Combining with the definition of $z(y)$, we have that $u$ is uniformly $C^1$ close to either $g(y_n)$ or $g(-y_n)$ on $B_{2L}$ as $\eta\to0$.
Taking $\eta$ sufficiently small, we obtain \eqref{eq: 5.14} from \eqref{eq: 5.15}. Also, $u_{y_n}=g'(z)z_{y_n} \neq 0$ on $B_{2L}$,
which implies the asserted uniqueness on the vertical line.
\end{proof}

\begin{prop}\label{prop: 5.5}
Assume that $1<m<p$ and that $F$ satisfies Assumption \ref{ass: 1.1}$(A)$. Given $0<s<1$, $0<b<1$ and integer $N>0$,
there exist $0<\eta<1$ and $1<L<\infty$ (which also depend on $p,n$ and $F$) with the following property:

Let $\varepsilon>0$, and let $u_\varepsilon$ be a weak solution of
\[
\varepsilon^{p-1} \Delta_p u_\varepsilon=\varepsilon^{-1}F'(u_\varepsilon),\qquad |u_\varepsilon| \le 1, \qquad \text{in } U,
\]
where $U\subset\mathbb R^n$ is an open set. Assume that $Y$ is a nonempty subset of $T^{-1}(0)\cap U\cap\{u_\varepsilon=t\}$ with at most $N$ points,
where $|t| \le 1-b$. Assume in addition that $B_{4\varepsilon L}(y)\subset U$ for every $y\in Y$ and that
\begin{equation}\label{eq: 5.19}
\int_{B_{4\varepsilon L}(y)} \left[ |P_\varepsilon(x)| + (1-\nu_{\varepsilon,n}^2(x))  \varepsilon^{p-1} |\nabla u_\varepsilon(x)|^p \right] \,\mathrm{d}x
 \le  \eta(4\varepsilon L)^{n-1}.
\end{equation}
Then $\partial_nu_\varepsilon(y)\ne0$ for every $y\in Y$. Moreover, there exist $\varepsilon \le a \le \varepsilon L$ and a nonempty subset $Y'\subset Y$
such that $|y-z|>3a$ for all distinct $y,z\in Y'$ and
\begin{equation}\label{eq: 5.20}
 \sum_{y\in Y'}\frac{1}{a^{n-1}}
 \int_{B_a(y)}e_\varepsilon(x)\,\mathrm{d}x
  \ge \omega_{n-1}\,(\#Y\,\sigma-s).
\end{equation}
\end{prop}

\begin{proof}
Let $u(x)=u_\varepsilon(\varepsilon x)$ in $\varepsilon^{-1}U$, where $\varepsilon^{-1}U:= \{y\in \mathbb R^n : \varepsilon y\in U \}$.
We also write $Y$ for the rescaled set $\varepsilon^{-1}Y$. Then $u$ is a weak solution of
\[
\Delta_pu=F'(u)\qquad \text{in } \varepsilon^{-1}U.
\]
By \eqref{eq: 5.19}, we have
\[
\int_{B_{4L}(y)} \left[ \left|\frac{p-1}{p}|\nabla u|^p-F(u)\right| + |\nabla u|^{p-2}\bigl(|\nabla u|^2-u_{x_n}^2\bigr) \right]\,\mathrm{d}x
 \le  \eta (4L)^{n-1}
\qquad y\in Y,
\]
where the second term is defined to be zero on $\{\nabla u=0\}$.

From \eqref{eq: 2.3} and $m<p$, we have
\[
 D:=\int_{-1}^{1}(qF(t))^{-\frac{1}{p}} \,\mathrm{d}t < \infty.
\]
For $s$, $\sigma$ and $N$, there exists a constant $0<\kappa<1/2$ such that
\begin{equation}\label{eq: c1}
 (1-\kappa^2)^{\frac{n-1}{2}}\sigma>\sigma-\frac{s}{2N^2}.
\end{equation}
Choose $L_0>1$ so that $D<2^{-1}\kappa L_0$, and choose $L_{j+1}> \frac{6NL_j}{\kappa}$ for $0 \le  j<N-1$. Set $L:=L_{N-1}$. Hence
\begin{equation}\label{eq: e3}
D < 2^{-1}\kappa \min\limits_{j}{L_j}.
\end{equation}

By the definition of $Y$, we may write $Y:=\{y_1,\ldots,y_{\#Y}\}$, which satisfies $(y_1)_n<\cdots<(y_{\#Y})_n$.
From the choice of $L_j$, the $N$ intervals $(\kappa L_j/(2N), 3L_j]$ are pairwise disjoint for $0 \le  j \le N-1$.
Since $\#Y \le N$, we may choose $a\in\{L_0, \ldots, L_{N-1}\}$ such that
\[
\bigl\{ (y_{i+1})_n-(y_i)_n : 1 \le  i< \#Y \bigr\} \cap \left(\frac{\kappa a}{2N}, 3a\right]=\emptyset.
\]
Let
\begin{equation}\label{eq: a1}
Y':=\{y_1\} \cup \bigl\{y_{i+1} : 1 \le  i<\#Y,\ (y_{i+1})_n-(y_i)_n > 3a \bigr\}.
\end{equation}
For each $y_i\in Y'$, set
\[
C_{y_i}:= \left\{y_k:i \le  k \le \#Y,\quad (y_{\ell+1})_n-(y_\ell)_n \le \frac{\kappa a}{2N} \ \text{for all }i \le \ell<k\right\}.
\]
Then
\[
Y = \bigcup_{y \in Y'}{C_y}
\]
By definition of $Y$, we have
$T(y)=0$ for every $y\in Y$. Combining the definition of $C_y$,
\[
\operatorname{diam}C_y  \le (\#C_y-1)\frac{\kappa a}{2N} \le \frac{\kappa a}{2} \quad \text{for } y\in Y',
\]
and $|y-z|>3a$ for every $y,z\in Y'$ and $y\ne z$.

Let $\eta_k>0$ and $\eta_k\to0$ as $k\to\infty$. Let $\{(u_{\varepsilon_k},Y_k)\}$ satisfy \eqref{eq: 5.19} with $\eta=\eta_k$. For $y_k\in Y_k$, define
\[
u_k(x): = u_{\varepsilon_k}(y_k+\varepsilon_k x), \qquad x\in B_{4L}(0).
\]
By \eqref{eq: 2.14} and the
Arzel\`a--Ascoli theorem, after passing to a subsequence, we have
\[
u_k \to v \qquad\text{in }C^1(\overline B_{2L}).
\]
From \eqref{eq: 5.19}, we obtain
\[
\frac{p-1}{p}|\nabla v|^p - F(v)=0,\qquad
|\nabla v|^{p-2} \bigl(|\nabla v|^2-v_{x_n}^2\bigr)=0
\qquad\text{in }B_{2L}.
\]
So, we have $v_{x_j}=0$ for all $1 \le  j \le  n-1$.
Thus there exists a function $h:[-2L,2L]\to[-1,1]$ such that $v(x)=h(x_n)$ on $\overline B_{2L}$ and $u_k\to h(x_n)$ in $C^1(\overline B_{2L})$,
where $h$ is a solution of
\begin{equation}\label{eq: a2}
\left\{
\begin{aligned}
& |h'(t)|=\left(\frac{p}{p-1} F(h(t))\right)^{1/p}  \qquad \text{in }(-2L,2L),\\
& h(0)=\lim_{k\to\infty} u_k(0)\in[-1+b,1-b].
\end{aligned}
\right.
\end{equation}

We now prove that $\partial_n u_\varepsilon(y)\ne0$ for every $y\in Y$ whenever $\eta$ is sufficiently small. Suppose otherwise.
Then we may choose positive sequences $\{\eta_k\}$ with $\eta_k\to0$ as $k\to\infty$ and $\{(u_{\varepsilon_k},Y_k)\}$ satisfying \eqref{eq: 5.19} with $\eta=\eta_k$,
together with points $y_k\in Y_k$ such that
$\partial_nu_{\varepsilon_k}(y_k)=0$.
Setting $u_k(x):=u_{\varepsilon_k}(y_k+\varepsilon_k x)$, we have
\[
\partial_nu_k(0)= \varepsilon_k \partial_n u_{\varepsilon_k}(y_k)=0,  \qquad |u_k(0)| \le 1-b.
\]
After passing to a subsequence as above, we have $u_k(x) \to h(x_n)$ in $C^1(\overline B_{2L})$ and $|h(0)| \le 1-b$. Since $F>0$ on $(-1,1)$, \eqref{eq: a2} implies
\[
0=\lim_{k\to\infty}|\partial_n u_k(0)|^p = |h'(0)|^p = qF(h(0))>0,
\]
a contradiction. So, we have $\partial_n u_\varepsilon(y)\ne0$ for every $y\in Y$ whenever $\eta$ is sufficiently small.

We now show that, for $\eta$ sufficiently small,
\begin{equation}\label{eq: 5.21}
\frac{1}{\omega_{n-1} a^{n-1}} \int_{B_a(y)} \left(\frac{1}{p} |\nabla u|^p +F(u)\right)\,\mathrm{d}x  \ge  \#C_y \,\sigma-\frac{s}{N}
\qquad y\in Y'.
\end{equation}
Suppose otherwise. Then we may choose $\eta_k>0$ with $\eta_k\to0$ as $k\to\infty$ and $(u_{\varepsilon_k},Y_k)$ satisfying \eqref{eq: 5.19} with $\eta=\eta_k$.
For each $k$, choose $a_k\in\{L_0,\ldots,L_{N-1}\}$ and $y_k\in C_{y_k}\subset Y_k$ such that
\begin{equation}\label{eq: 5.22}
(y_k)_n = \min_{z\in C_{y_k}} z_n  \quad\text{and}\quad
\frac{1}{\omega_{n-1}(\varepsilon_k a_k)^{n-1}} \int_{B_{\varepsilon_k a_k}(y_k)} e_{\varepsilon_k}(x)\,\mathrm{d}x < \#C_{y_k} \sigma - \frac{s}{N}.
\end{equation}
Since $(a_k,\#C_{y_k})\in \{L_0,\ldots,L_{N-1}\} \times \{1,\ldots,N\}$, after passing to a subsequence, still indexed by $k$, we have
\[
a_k = a \quad\text{and}\quad \#C_{y_k}=\#C_{y_1} \qquad\text{for }k \ge 1.
\]
Set
\begin{equation}\label{eq: e1}
u_k(x):=u_{\varepsilon_k}(y_k+\varepsilon_k x), \qquad x\in B_{4L}(0).
\end{equation}
By the preceding argument, after passing to a subsequence we have $u_k(x) \to h(x_n)$ in $C^1(\overline B_{2L})$.

Let $\{z_{1,k},\ldots,z_{\#C_{y_k},k}\} \subset C_{y_k}$ such that
\[
(z_{\ell,k})_n < (z_{\ell+1,k})_n \qquad\text{for }1 \le \ell<\#C_{y_k}.
\]
Then $z_{1,k}=y_k$. Since  $\operatorname{diam}C_{y_k} \le
\kappa a \varepsilon_k/2$, we have
\begin{equation}\label{eq: e2}
0 \le  s_{\ell,k}:= \frac{(z_{\ell,k})_n-(y_k)_n}{\varepsilon_k} \le \frac{\operatorname{diam}C_{y_k}}{\varepsilon_k}  \le \frac{\kappa a}{2},
\end{equation}
which together with \eqref{eq: e1} and definition of $C_{y_k} \subset Y$,
\[
u_k(s_{\ell,k}e_n) = u_{\varepsilon_k}(y_k+\varepsilon_k s_{\ell,k}e_n)= u_{\varepsilon_k}(y_k)= u_k(0).
\]
After passing to a further subsequence, we have
\[
s_{\ell,k}\to s_\ell\in[0,\kappa a/2]
\]
and
\[
h(s_\ell)=h(0)\in[-1+b,1-b].
\]
If $s_\ell=s_j$ for some $\ell<j$, then Rolle's theorem yields a point $\xi_k\in(s_{\ell,k},s_{j,k})$ with $\partial_nu_k(\xi_ke_n)=0$.
Since $\xi_k\to s_\ell$, we obtain
\[
 0 = \lim_{k\to\infty}| \partial_n u_k(\xi_k e_n)|^p = |h'(s_\ell)|^p = qF(h(0))>0,
\]
which is a contradiction. Hence these $s_\ell$ are distinct.

Let $I_\ell: =(\alpha_\ell,\beta_\ell)$ be the connected component of $\{t \in (-2L,2L) : |h(t)|<1\}$ containing $s_\ell$.
Thus $h$ is strictly monotone on $I_\ell$. Since these $s_\ell$ are distinct and $h(s_\ell)=h(0)$ for every $\ell$,
we have $I_\ell \cap I_j=\emptyset$ for all $\ell\ne j$. For $\alpha_\ell <r< t < \beta_\ell$, we have
\[
t-r = \int_r^t \frac{|h'(\tau)|}{(qF(h(\tau)))^{1/p}} \,\mathrm{d}\tau = \left|\int_{h(r)}^{h(t)}(qF(\xi))^{-1/p} \,\mathrm{d}\xi \right|  \le  D.
\]
Letting $r\to\alpha_\ell$ and $t\to\beta_\ell$, we obtain $|I_\ell| \le \beta_\ell-\alpha_\ell \le  D$. By \eqref{eq: e3}, \eqref{eq: e2} and the choice of $a$, we have $0 \le  s_\ell \le  \kappa a/2$ and $D<\kappa a/2$, which imply
\begin{equation}\label{eq: 5.23}
-\kappa a < s_\ell-D \le \alpha_\ell < s_\ell < \beta_\ell \le  s_\ell+D <\kappa a.
\end{equation}
Since $\kappa < \frac{1}{2}$, from the choice of $L$ and $a$, we get $\kappa a<2L$, so $(-\kappa a, \kappa a)\subset(-2L,2L)$. By the continuity of $h$ and the definition of $I_\ell$,
we get $|h(\alpha_\ell)|=|h(\beta_\ell)|=1$. This combining with the strict monotonicity of $h$ on $I_\ell$ implies
\[
\{h(\alpha_\ell),h(\beta_\ell)\}=\{-1,1\}.
\]
For each of these components $I$, we have
\[
\int_I\left(\frac{1}p|h'|^p+F(h)\right) \,\mathrm{d}x_n  = \int_I |h'|^p \,\mathrm{d}x_n  =\int_{-1}^{1}(qF(t))^{1/q} \,\mathrm{d}t =\sigma.
\]
Hence, we obtain
\begin{equation*}
\begin{aligned}
&\lim_{k\to\infty} \frac{1}{\omega_{n-1}a^{n-1}} \int_{B_a(0)} \left(\frac{1}p|\nabla u_k(x)|^p+F(u_k(x))\right)\,\mathrm{d}x\\
&= \int_{-a}^{a} \left(1-\frac{t^2}{a^2}\right)^{\frac{n-1}{2}} \left(\frac{1}{p} |h'(t)|^p+F(h(t))\right)\,\mathrm{d}t \ge   \sum_{\ell=1}^{\#C_{y_k}} \int_{I_\ell} \left(1-\frac{t^2}{a^2}\right)^{\frac{n-1}{2}} \left(\frac{1}p|h'(t)|^p+F(h(t))\right) \,\mathrm{d}t\\
&\ge   (1-\kappa^2)^{\frac{n-1}{2}} \sum_{\ell=1}^{\#C_{y_k}} \int_{I_\ell} \left(\frac{1}p|h'(t)|^p+F(h(t))\right)\,\mathrm{d}t
= (1-\kappa^2)^{\frac{n-1}{2}}\#C_{y_k}\sigma>\#C_{y_k}\sigma -\frac{s}{N},
\end{aligned}
\end{equation*}
where we used \eqref{eq: c1} and the fact that $|t|<\kappa a$ on each $I_\ell$ by \eqref{eq: 5.23}. This contradicts the choice of $C_{y_k}$ in \eqref{eq: 5.22}, which implies \eqref{eq: 5.21} holds.
For $Y'\subset Y$ as defined in \eqref{eq: a1}, summing over $y\in Y'$, we obtain
\[
\sum_{y\in Y'}\frac{1}{a^{n-1}} \int_{B_a(y)} \left(\frac{1}p|\nabla u|^p+F(u)\right) \,\mathrm{d}x
 \ge  \omega_{n-1} \left(\#Y\, \sigma - \frac{\#Y'}{N} s \right)
 \ge  \omega_{n-1} (\#Y\, \sigma-s).
\]
Returning to the original variables replaces $a$ by $\varepsilon a$ and leaves the normalized energy unchanged. Since $1 \le  a \le  L$ in the rescaled variables,
this proves \eqref{eq: 5.20}.
\end{proof}

\begin{proof}[Proof of Theorem \ref{thm: 1.2}]
Recall that part $(1)$ of Theorem \ref{thm: 1.2} follows from Propositions \ref{prop: 4.5} and \ref{prop: 4.6}, part $(2)$ from Lemma \ref{lem: 4.3} and \eqref{eq: 4.21}, and part $(3)$ from Proposition \ref{prop: 4.7}.
By Lemma \ref{lem: 4.1} and \eqref{eq: 4.21}, the limit varifold $V$ has density locally uniformly bounded from above and below.
Now, we prove $(4)$.

Since $V$ is rectifiable, as proved in
\eqref{eq: 4.21}, \eqref{eq: 4.23} and \eqref{eq: 4.24}, we have that $V$ has a weak tangent plane at $\mathcal H^{n-1}$-a.e. point of $\operatorname{supp}\|V\|$.
Fix such a point and choose coordinates so that the point is the origin and the weak tangent plane is $T=\{x \in \mathbb{R}^{n} : x_{n}=0\}$.
With the notation $\Phi_{r}(x)=x/r$, this means there exists a sequence $r_i\to0$ such that $(\Phi_{r_i})_\#V\to\theta v(T)$ in the varifold sense,
where $\theta>0$ is the density of $V$ at the origin and $(\Phi_r)_\#$ is the usual push-forward. For Borel $B\subset G_{n-1}(r_i^{-1}U)$, we have
\[
(\Phi_{r_i})_\#V(B) =r_i^{1-n} V(\Phi_{r_i}^{-1}(B)) =r_i^{1-n} V(\{(r_i y,S) : (y,S)\in B\}).
\]
By taking a subsequence if necessary, we may assume
\[
\lim_{i\to\infty}(\Phi_{r_i})_\#V_i=\theta v(T),
\quad\text{and}\quad \frac{\varepsilon_i}{r_i} \to 0.
\]
Let $\tilde{u}_{\varepsilon_i}(x) = u_{\varepsilon_i}(r_i x)$. We observe that $\tilde{u}_{\varepsilon_i}(x)$ is the solution of
\[
\tilde{\varepsilon}_i^{p-1} \Delta_p \tilde{u}_{\varepsilon_i} = \tilde{\varepsilon}_i^{-1} F'(\tilde{u}_{\varepsilon_i}),\qquad \tilde{\varepsilon}_i
=\frac{\varepsilon_i}{r_i} \to 0.
\]
In the following, we abuse the notation and use $\varepsilon_i$ in place of $\tilde{\varepsilon}_i$, and write $V_i$ and $P_{\varepsilon_i}$ for the varifold
and the discrepancy associated to $u_i$, respectively.

By Proposition \ref{prop: 3.2}, we have
\begin{equation}\label{eq: 5.24}
\lim\limits_{i\to\infty} \sup_{B_4}\left(\frac{p-1}{p}\varepsilon_i^{p-1} |\nabla u_{\varepsilon_i}|^p - \frac{F(u_{\varepsilon_i})}{\varepsilon_i}\right)_+= 0.
\end{equation}
By Proposition \ref{prop: 4.5}, we can see that, for every fixed $R>0$,
\begin{equation}\label{eq: 5.24-1}
\lim_{i\to\infty}\int_{B_R(0)}
\left|\frac{p-1}{p}\varepsilon_i^{p-1}|\nabla u_{\varepsilon_i}|^p -\frac{F(u_{\varepsilon_i})}{\varepsilon_i}\right|\mathrm{d}x=0,
\end{equation}
and the Radon measures $\varepsilon_i^{p-1} |\nabla u_{\varepsilon_i}|^p \,d\mathcal L^n$, $\frac{p}{p-1}\varepsilon_i^{-1} F(u_{\varepsilon_i}) \,d\mathcal L^n$
and $|\nabla w_i|\,d\mathcal L^n$ converge to the same limit $\theta \|v(T)\|$. Since $V_i \rightharpoonup \theta v(T)$ in the varifold sense, we have
\begin{equation}\label{eq: 5.25}
\lim_{i\to\infty} \int_{B_3(0)} (1-\nu_n^2)\varepsilon_i^{p-1}|\nabla u_{\varepsilon_i}|^p\,\mathrm{d}y
=\lim_{i\to\infty} \int_{B_3(0)} (1-\nu_n^2)|\nabla w_i|\,\mathrm{d}y=0.
\end{equation}

Let $N$ be the smallest positive integer greater than $\sigma^{-1}\theta$ and let $s>0$ be  arbitrarily small. Using Lemma \ref{lem: 5.1},
applied on finitely many unit balls covering $\overline B_3$, that there exists $b\in(0,\bar d_F/2]$, independent of $\varepsilon_i$, such that
\begin{equation}\label{eq: 5.26}
\int_{B_3(0)\cap\{|u_{\varepsilon_i}|\geq1-b\}}
\left(\frac{\varepsilon_i^{p-1}|\nabla u_{\varepsilon_i}|^p}{p} + \frac{F(u_{\varepsilon_i})}{\varepsilon_i}\right)\,\mathrm{d}x \le s
\end{equation}
for all sufficiently large $i$.

With these choices of $s$, $b$ and $R=1$, we choose $\eta$ and $L$ via Proposition \ref{prop: 5.4} if $m\ge p$ and via Proposition \ref{prop: 5.5}
if $1<m<p$ (the smaller $\eta$ should be chosen).
For all large $i$, we define
\begin{equation*}
\begin{aligned}
G_i=&B_2(0)\cap\{|u_{\varepsilon_i}|\le1-b\}\cap\\
&\quad \left\{ x\,\bigg|\,\int_{B_r(x)} \left[|P_{\varepsilon_i}|+(1-\nu_n^2)\varepsilon_i^{p-1} |\nabla u_{\varepsilon_i}|^p\right]\,\mathrm{d}y
\le \eta r^{n-1}, \quad\text{if } 4\varepsilon_i L \le r\le1  \right\}.
\end{aligned}
\end{equation*}

For all large $i$, by the Besicovitch covering theorem, one has that there exist disjoint balls $\{B_{r_k}(x_k)\}$ (with $x_k\in B_2$
and $4\varepsilon_iL\le r_k\le1$) such that
\[
B_2(0) \cap \{|u_{\varepsilon_i}|\le1-b\}\setminus G_i \subset \bigcup_k B_{5r_k}(x_k) \subset B_3(0)
\]
and
\[
\int_{B_{r_k}(x_k)} \left[ \left| \frac{p-1}{p}\varepsilon_i^{p-1}|\nabla u_{\varepsilon_i}|^p  -\frac{F(u_{\varepsilon_i})}{\varepsilon_i} \right|
+(1-\nu_n^2)\varepsilon_i^{p-1}|\nabla u_{\varepsilon_i}|^p \right] \,\mathrm{d}y \ge \eta r_k^{n-1},
\]
which combine with \eqref{eq: 3.35}, we show that
\begin{equation}\label{eq: 5.27}
\begin{aligned}
\|V_i\| &\bigl( B_2(0)\cap\{|u_{\varepsilon_i}|\le1-b\}\setminus G_i \bigr)
+\mathcal L^{n-1} \bigl(T(B_2(0)\cap\{|u_{\varepsilon_i}|\le1-b\}\setminus G_i)\bigr)\\
&\le \sum_k\|V_i\|(B_{5r_k}(x_k)) +\sum_k \mathcal L^{n-1}(T(B_{5r_k}(x_k)))\le C\sum_k r_k^{n-1}\\
&\le C\eta^{-1}\int_{B_3(0)} \left[\left| \frac{p-1}{p}\varepsilon_i^{p-1}|\nabla u_{\varepsilon_i}|^p
- \frac{F(u_{\varepsilon_i})}{\varepsilon_i} \right|
+ (1-\nu_n^2) \varepsilon_i^{p-1} |\nabla u_{\varepsilon_i}|^p \right]\,\mathrm{d}y,
\end{aligned}
\end{equation}
for some $C=C(n)>0$. Thus, by \eqref{eq: 5.24} and \eqref{eq: 5.25}, we obtain
\begin{equation}\label{eq: a9}
\lim_{i\to\infty} \|V_i\| \bigl(B_2(0)\cap\{|u_{\varepsilon_i}|\le1-b\}\setminus G_i\bigr)=0 \qquad \lim_{i\to\infty} \sup_{z\in G_i}\operatorname{dist}(z,T) = 0.
\end{equation}

For any $x\in B_1^{n-1}(0):=(\mathbb R^{n-1}\times\{0\})\cap B_1(0)$ and $|t|\le1-b$, we let $Y:=T^{-1}(x) \cap G_i\cap\{u_{\varepsilon_i}=t\}$.
We now show that $Y$ does not contain more than $N-1$ elements as follows. To this end, we argue by contradiction and assume that $Y$ contains at least $N$ points.

Replacing $Y$ by a subset if necessary, we may assume that $\#Y=N$. If $m\ge p$, set $a=L\varepsilon_i$ and $Y'=Y$. By Proposition \ref{prop: 5.4} with $2L$,
we have $|y-z| \ge  4L\varepsilon_i >3a$ for distinct $y,z\in Y'$.  For such $L$, \eqref{eq: 5.14} implies the lower bound on each $B_a(y)$ whose sum yields \eqref{eq: a6}.
If $1<m<p$, use Proposition \ref{prop: 5.5} after translating the common projection to the origin, and let $a$ and $Y'$ be as in that proposition.
In both cases, we have
\begin{equation}\label{eq: a5}
|y-z|>3a \qquad\text{for } y,z\in Y',\ y\ne z,
\end{equation}
and
\begin{equation}\label{eq: a6}
\sum_{y\in Y'}\frac{1}{\omega_{n-1}a^{n-1}} \int_{B_a(y)} e_i\,\mathrm{d}x  \ge  N(\sigma-s).
\end{equation}

Fix $0<\rho<1$ to be chosen below. Since $Y'\subset T^{-1}(x)\cap G_i$ and $\sup_{z\in G_i}|z_n|\to0$, we have
\[
\{y:\operatorname{dist}(y,Y')<1\} \subset B_{1+\rho}(x).
\]
for all large $i$. Since $\mu_i \rightharpoonup \theta\|v(T)\|$, by \eqref{eq: 5.26}, we have
\begin{equation*}
\begin{aligned}
\sup_{x\in B_1^{n-1}(0)}\frac{1}{\omega_{n-1}}
&\int_{B_{1+\rho}(x)} \left(\frac{\varepsilon_i^{p-1}}{p}|\nabla u_{\varepsilon_i}|^p + \frac{F(u_{\varepsilon_i})}{\varepsilon_i}\right)\,\mathrm{d}y\\
&\le\sup_{x\in B_1^{n-1}(0)}\frac{1}{\omega_{n-1}}
\int_{B_{1+\rho}(x)\cap\{|u_{\varepsilon_i}|\le1-b\}} \left( \frac{\varepsilon_i^{p-1}}{p} |\nabla u_{\varepsilon_i}|^p
+\frac{F(u_{\varepsilon_i})}{\varepsilon_i} \right) \,\mathrm{d}y\\
&\qquad\qquad +\sup_{x\in B_1^{n-1}(0)}\frac{1}{\omega_{n-1}} \int_{B_{1+\rho}(x)\cap\{|u_{\varepsilon_i}|\geq1-b\}}
\left(\frac{\varepsilon_i^{p-1}}{p} |\nabla u_{\varepsilon_i}|^p + \frac{F(u_{\varepsilon_i})}{\varepsilon_i}\right)\,\mathrm{d}y\\
&\le \theta(1+\rho)^{n-1}+s+\frac{s}{\omega_{n-1}},
\end{aligned}
\end{equation*}
for large $i$. Since $Y$ having more than $N-1$ elements,  by \eqref{eq: a6} and by Lemma \ref{lem: 5.3} with $R=1$, we obtain
\begin{equation}\label{eq: a7}
\begin{aligned}
\sigma N-Ns
& \le \sum_{y\in Y'}\frac{1}{\omega_{n-1}a^{n-1}} \int_{B_a(y)}e_i\,\mathrm{d}x\\
& \le  \frac{s+C(n,N) \|(P_{\varepsilon_i})_+\|_{L^\infty(B_3(0))}}{\omega_{n-1}}
+(1+s)\left(\theta(1+\rho)^{n-1}+s+\frac{s}{\omega_{n-1}}\right),
\end{aligned}
\end{equation}
for large $i$. Choose $\rho$ so that $\theta(1+\rho)^{n-1}<\theta+s$. Proposition \ref{prop: 3.2} implies $\|(P_{\varepsilon_i})_+\|_{L^\infty(B_3(0))}\to0$.
Since $\theta < N\sigma$, this contradicts \eqref{eq: a7} for sufficiently small $s$ and all sufficiently large $i$. So, $Y$ does not contain more than $N-1$ elements.

Finally,
\begin{equation*}
\begin{aligned}
\omega_{n-1}\theta &=\lim_{i\to\infty}\int_{B_1(0)}|\nabla w_i|\,\mathrm{d}x
\le\limsup_{i\to\infty}\int_{B_1(0)\cap\{|u_{\varepsilon_i}|\le1-b\}\cap G_i}
|\nabla u_{\varepsilon_i}|\left(qF(u_{\varepsilon_i})\right)^{1/q}\,\mathrm{d}x+s
\end{aligned}
\end{equation*}
by \eqref{eq: 5.26} and \eqref{eq: a9}. Since $0\le1-|\nu_n|\le1-\nu_n^2$, \eqref{eq: 5.25} shows that inserting $|\nu_n|$ into the last integral does not change the limsup.
By the coarea and area formulas and the above discussion, we obtain
\begin{equation}\label{eq: 5.28}
\begin{aligned}
\omega_{n-1}\theta
&\le\limsup_{i\to\infty}\int_{-1+b}^{1-b}
\left\|T_\#\left(v\left(\{u_{\varepsilon_i}=t\}\cap G_i\cap B_1(0)\right)\right)\right\|
\left(B_1^{n-1}(0)\right)\left(qF(t)\right)^{1/q}\,\mathrm{d}t+s\\
&\le\omega_{n-1}(N-1)\int_{-1+b}^{1-b}\left(qF(t)\right)^{1/q}\,\mathrm{d}t+s
\le\omega_{n-1}(N-1)\sigma+s.
\end{aligned}
\end{equation}
Since $s$ is arbitrary, from the definition of $N$, we have $\theta=(N-1)\sigma$.

To conclude the proof, we note that $u_{\varepsilon_i}$ converges locally uniformly to $+1$ on one side of $T$
and $-1$ on the other at $\mathcal H^{n-1}$ a.e. $x\in\partial_*\{u_\infty=1\}$,
and to the same value on $\mathcal H^{n-1}$ a.e. $x\in U\setminus\partial_*\{u_\infty=1\}$. Note that we may choose $x_i\in B_1^{n-1}(0)$ and $|t| \le 1-b$
such that $x_i\notin T(\{|u_{\varepsilon_i}| \le 1-b\}\cap B_2(0)\setminus G_i)$ and $T^{-1}(x_i)\cap G_i\cap\{u_{\varepsilon_i}=t\}$ has precisely $N-1$ elements,
by \eqref{eq: 5.27} and \eqref{eq: 5.28}. Thus $T^{-1}(x_i)\cap B_2(0)\cap\{u_{\varepsilon_i}=t\}$ has precisely $N-1$ elements.
This immediately implies the oddness or evenness (i.e., the density of $\sigma^{-1}V$ is either odd or even) depending
on the sign of $u_{\varepsilon_i}$ away from $T$, and thus on whether the origin is in $\partial_*\{u_\infty=1\}$ or not.
This completes the proof of $(4)$ of Theorem \ref{thm: 1.2}.

Finally, we prove $(5)$ of Theorem \ref{thm: 1.2}.

Suppose that $\{u_i\}$ are locally energy minimizing on $U\subset\subset\Omega$ for $E_{\varepsilon_i}$ with the same constants $c>0$ for all $i$.
Next, we will prove that the limiting varifold $\sigma^{-1}V$ has unit density on $U$.

By Proposition \ref{prop: 4.6}, we have $\mu=\|V\|$. Let $x\in \operatorname{supp} \|V\|\cap U$ be a point with a weak tangent plane.
As was done in the proof of the integrality of $\sigma^{-1} V$ in Theorem \ref{thm: 1.2}, consider suitable rescalings and translations such that $x=0$ and
\begin{equation}\label{eq: 5.37}
V_i \rightharpoonup (N\sigma)v(T), \qquad
\mu_i \rightharpoonup N\sigma\mathcal H^{n-1}\lfloor_T,
\qquad \text{as } i\to\infty,
\end{equation}
where $T=\mathbb R^{n-1}\times\{0\}$ and $N\sigma$ is the density of $\|V\|$ at $x=0$. By Theorem \ref{thm: 1.2},
we may assume that $u_i$ converges locally uniform to either $+1$ or $-1$ on $\{x_n>0\}$ and $\{x_n<0\}$.

We now show that $u_i$ converges to $+1$ on one side and $-1$ on the other hand. To this end, we argue by contradiction that $u_i$
converges to $+1$ on both $\{x_n>0\}$ and $\{x_n<0\}$.

Let $S_i:=B_{1+\varepsilon_i}(0)\setminus\overline{B_1(0)}$, and define
\begin{equation} \label{eq: gi}
g_i(x):=u_i(x)+(1-u_i(x))\min\left\{1,\frac{(1+\varepsilon_i-|x|)_+}{\varepsilon_i}\right\}
\end{equation}
Then $g_i=1$ on $B_1(0)$ and $g_i=u_i$ on $U\setminus B_{1+\varepsilon_i}(0)$.

Fix $0<\delta<1/2$. For large $i$, we have $S_i\subset\overline{B_{1+\delta}(0)}\setminus B_1(0)$. Thus,
\begin{equation}\label{eq: 5.38}
\begin{aligned}
&\limsup_{i\to\infty} \left[ \mu_i(S_i) + \frac{1}{\varepsilon_i}\int_{S_i}|u_i-1|\,\mathrm{d}x \right]\\
&\quad \le \limsup_{i\to\infty}\Biggl[
\mu_i\bigl(\overline{B_{1+\delta}(0)}\setminus B_1(0)\bigr)
+\frac{\omega_n\bigl((1+\varepsilon_i)^n-1\bigr)}{\varepsilon_i} \sup_{\overline{B_2(0)}\cap\{|x_n|\ge\delta\}}|u_i-1|\\
&\qquad\qquad + \frac{2\omega_{n-1}}{\varepsilon_i} \int_{-\delta}^{\delta} \left[ \bigl((1+\varepsilon_i)^2-t^2\bigr)^\frac{n-1}{2}
 -(1-t^2)^\frac{n-1}{2} \right]\,\mathrm{d}t  \Biggr]\\
&\quad\le N\sigma\omega_{n-1} \bigl((1+\delta)^{n-1}-1\bigr) +C(n)\delta.
\end{aligned}
\end{equation}
where we used \eqref{eq: 5.37} and $u_i$ converges to $+1$ as $i\to\infty$ on $\overline{B_2(0)}\cap\{|x_n|\ge\delta\}$.

By local minimality of $\{u_i\}$ in the original variables, for large $i$ we have
\begin{equation}\label{eq: 5.38-1}
\begin{aligned}
E_{\varepsilon_i}(u_i;B_1(0))
&\le E_{\varepsilon_i}(u_i;B_{1+\varepsilon_i}(0)) \le E_{\varepsilon_i}(g_i;B_{1+\varepsilon_i}(0))\\
&=\int_{S_i}\left[ \frac{\varepsilon_i^{p-1}}{p} \left| \frac{|x|-1}{\varepsilon_i} \nabla u_i
-\frac{1-u_i}{\varepsilon_i} \frac{x}{|x|} \right|^p +\frac{F(g_i)}{\varepsilon_i}\right]\,\mathrm{d}x\\
&\le\int_{S_i} \left[ \frac{2^{p-1}\varepsilon_i^{p-1}}{p}|\nabla u_i|^p + \frac{2^{p-1}}{p\varepsilon_i}|u_i-1|^p
+ \frac{\|F'\|_{L^\infty([-1,1])}}{\varepsilon_i}|u_i-1| \right]\,\mathrm{d}x\\
&\le C(p,F) \left[ \mu_i(S_i) + \frac{1}{\varepsilon_i}\int_{S_i}|u_i-1|\,\mathrm{d}x \right], 
\end{aligned}
\end{equation}
where $C=C(p,F)>0$ depends only on $p$ and $F$.
By  \eqref{eq: 5.38} and \eqref{eq: 5.38-1}, we obtain
\[
0 \le \limsup_{i\to\infty} E_{\varepsilon_i}(u_i;B_1(0)) \le C \lim_{\delta \to 0^+} \left[N \sigma \omega_{n-1} \left((1+\delta)^{n-1}-1\right) +C(n)\delta\right]=0,
\]
which contradicts $\mu_i(B_1(0))\to N\sigma\omega_{n-1}>0$ by \eqref{eq: 5.37}. Hence, $u_i$ converges to $+1$ on one side and $-1$ on the other hand.

If $N\ge2$, we may assume that $u_i$ converges locally uniformly to $+1$ on $\{x_n>0\}$ and to $-1$ on $\{x_n<0\}$.
Let $h:\mathbb R\to[-1,1]$ be a solution of
\[
\left\{
\begin{aligned}
h'(t)&=\left(\frac{p}{p-1}F(h(t))\right)^{\frac{1}{p}}, && t\in\mathbb R,\\
h(0)&=0, \qquad \lim_{t\to\pm\infty}h(t)=\pm1.
\end{aligned}
\right.
\]
Define
\begin{equation} \label{eq: hi}
h_i(x):=u_i(x)+\bigl(h(x_n/\varepsilon_i)-u_i(x)\bigr)
 \min\left\{1,\frac{(1+\varepsilon_i-|x|)_+}{\varepsilon_i}\right\}.
\end{equation}

By the definition for $h$, we have
\[
\int_{\mathbb R} |h'(t)|^p \,\mathrm{d}t = \int_{-1}^1 \left(\frac{p}{p-1}F(s)\right)^{\frac{p-1}{p}} \,\mathrm{d}s= \sigma.
\]
and
\begin{equation}\label{eq: 5.39}
E_{\varepsilon_i}\bigl(h(\varepsilon_i^{-1}x_n); B_r(0)\bigr)
= \omega_{n-1} \int_{\mathbb R} (r^2-\varepsilon_i^2t^2)_+^{\frac{n-1}{2}} |h'(t)|^p \,\mathrm{d}t \longrightarrow \omega_{n-1}\sigma
\end{equation}
as $i\to\infty$, for $r=1$ or $1+\varepsilon_i$.
In particular, we have $\lim\limits_{i\to\infty} E_{\varepsilon_i}(h(\varepsilon_i^{-1} x_n); S_i)=0$.
By \eqref{eq: 5.37} and \eqref{eq: 5.38}, we obtain, for every $0<\delta<1/2$,
\begin{equation}\label{eq: 5.40}
\begin{aligned}
0 \le \limsup_{i\to\infty} \left[ \mu_i(S_i)+\frac{1}{\varepsilon_i} \int_{S_i} |u_i-h(\varepsilon_i^{-1} x_n)| \,\mathrm{d}x \right]
\le N\sigma\omega_{n-1}\bigl((1+\delta)^{n-1}-1\bigr)+C(n)\delta,
\end{aligned}
\end{equation}
where we uses the fact that $u_i-h(\varepsilon_i^{-1}x_n) \to 0$ uniformly on $\overline{B_2(0)}\cap \{|x_n|\ge\delta\}$.

On $S_i$, by the definition of $h_i$ and $F$, we have
\[
|\nabla h_i| \le  |\nabla u_i| + \frac{|h'(\varepsilon_i^{-1}x_n)|+|u_i-h(\varepsilon_i^{-1}x_n)|} {\varepsilon_i},
\]
and
\[
F(h_i) \le F(u_i) + \|F'\|_{L^\infty([-1,1])}|u_i-h(\varepsilon_i^{-1}x_n)|.
\]
Since $\{u_i\}$ are locally energy minimizing  for $E_{\varepsilon_i}$ on $U$, it follows that
\begin{equation}\label{eq: 5.41}
\begin{aligned}
&E_{\varepsilon_i}(u_i;B_1(0))
\le E_{\varepsilon_i}(h_i; B_{1+\varepsilon_i}(0))= E_{\varepsilon_i}\bigl(h(\varepsilon_i^{-1} x_n);B_1(0)\bigr) +E_{\varepsilon_i}(h_i; S_i)\\
&\le E_{\varepsilon_i}\bigl(h(\varepsilon_i^{-1} x_n); B_1(0)\bigr) +C(p,F)
\left[ \mu_i(S_i) +\frac{1}{\varepsilon_i}\int_{S_i} \bigl(|h'(\varepsilon_i^{-1} x_n)|^p+|u_i -h(\varepsilon_i^{-1} x_n)|\bigr) \,\mathrm{d}x \right].
\end{aligned}
\end{equation}
Letting $i\to \infty$ and then $\delta\to 0^+$
in \eqref{eq: 5.41}, and using \eqref{eq: 5.37}, \eqref{eq: 5.39} and \eqref{eq: 5.40}, we obtain
\[
N\sigma\omega_{n-1} \le \sigma\omega_{n-1},
\]
which contradicts $N\ge2$. Thus $N=1$.  

Since $N=1$, by \eqref{eq: 4.21} and \eqref{eq: 4.24}, we have
\[
\sigma^{-1}\|V\| = \mathcal H^{n-1} \lfloor_{\operatorname{supp}\|V\|} \qquad\text{in } U.
\]
By Theorem \ref{thm: 1.2}(4), we obtain
\[
\mathcal H^{n-1}\left( U \cap \operatorname{supp}\|V\| \setminus \partial_* \{u_\infty=1\}\right)=0.
\]
Hence,
\[
\sigma^{-1}\|V\| \le \mathcal H^{n-1}\lfloor_{\partial_* \{u_\infty=1\}} =\|\partial\{u_\infty=1\}\| \qquad\text{in }U.
\]
where the last equality follows from \eqref{eq: d11}. Combining this with Proposition \ref{prop: 4.6}, we obtain
$\sigma^{-1}\|V\|=\|\partial\{u_\infty=1\}\|$ in $U$.
\end{proof}


\begin{thebibliography}{99}

\bibitem{AGG22} N. D. Alikakos, Z. Geng and A. Zarnescu,
{\it Asymptotic behavior of the interface for entire vector minimizers in phase transitions},
J. Funct. Anal., \textbf{283} (2022), no. 6, Paper No. 109565.

\bibitem{All72} W. K. Allard,
{\it On the first variation of a varifold},
Ann. of Math. (2), \textbf{95} (1972), no. 3, 417-491.

\bibitem{AC72} S. M. Allen and J. W. Cahn,
{\it Ground state structures in ordered binary alloys with second neighbor interactions},
Acta Metall., \textbf{20} (1972), no. 3, 423-433.

\bibitem{Alm65} F. J. Almgren, Jr.,
{\it The theory of varifolds: A variational calculus in the large for the $k$-dimensional area integrand},
Mimeographed notes, Princeton University, 1965.

\bibitem{AT25} J. An-Lacroix and K. Tashiro,
{\it Varifold convergence of free boundary Allen--Cahn equation},
2025, preprint, arXiv:2511.01204v1, 21 pp.

\bibitem{ACF23} C. A. Antonini, G. Ciraolo and A. Farina,
{\it Interior regularity results for inhomogeneous anisotropic quasilinear equations},
Math. Ann., \textbf{387} (2023), no. 3-4, 1745-1776.

\bibitem{Bou90} G. Bouchitt\'e,
{\it Singular perturbations of variational problems arising from a two-phase transition model},
Appl. Math. Optim., \textbf{21} (1990), no. 3, 289-314.

\bibitem{CC95} L. A. Caffarelli and A. C\'ordoba,
{\it Uniform convergence of a singular perturbation problem},
Comm. Pure Appl. Math., \textbf{48} (1995), no. 1, 1-12.

\bibitem{CGS94} L. Caffarelli, N. Garofalo and F. Segala,
{\it A gradient bound for entire solutions of quasi-linear equations and its consequences},
Comm. Pure Appl. Math., \textbf{47} (1994), no. 11, 1457-1473.

\bibitem{CH58} J. W. Cahn and J. E. Hilliard,
{\it Free energy of a nonuniform system. I. Interfacial free energy},
J. Chem. Phys., \textbf{28} (1958), no. 2, 258-267.

\bibitem{DG79} E. De Giorgi,
{\it Convergence problems for functionals and operators},
in: Proceedings of the International Meeting on Recent Methods in Nonlinear Analysis (Rome, 1978),
E. De Giorgi, E. Magenes and U. Mosco (eds.),
Pitagora, Bologna, 1979, 131-188.

\bibitem{DiB83} E. DiBenedetto,
{\it $C^{1+\alpha}$ local regularity of weak solutions of degenerate elliptic equations},
Nonlinear Anal., \textbf{7} (1983), no. 8, 827-850.

\bibitem{DFGV26} S. Dipierro, A. Farina, G. Giacomin and E. Valdinoci,
{\it Density estimates for a (non)local variational model with degenerate double-well potential},
Calc. Var. Partial Differential Equations, \textbf{65} (2026), no. 2, Paper No. 66.

\bibitem{DFV18} S. Dipierro, A. Farina and E. Valdinoci,
{\it Density estimates for degenerate double-well potentials},
SIAM J. Math. Anal., \textbf{50} (2018), no. 6, 6333-6347.

\bibitem{EFMS2022} F. Esposito, A. Farina, L. Montoro and B. Sciunzi,
{\it On the Gibbons' conjecture for equations involving the $p$-Laplacian},
Math. Ann., \textbf{382} (2022), no. 1-2, 943-974.

\bibitem{EG15} L. C. Evans and R. F. Gariepy,
{\it Measure Theory and Fine Properties of Functions},
revised ed., Textbooks in Mathematics, CRC Press, Boca Raton, FL, 2015.

\bibitem{FSV08} A. Farina, B. Sciunzi and E. Valdinoci,
{\it Bernstein and De Giorgi type problems: new results via a geometric approach},
Ann. Scuola Norm. Sup. Pisa Cl. Sci. (5),
\textbf{7} (2008), no. 4, 741-791.

\bibitem{FV08} A. Farina and E. Valdinoci,
{\it Geometry of quasiminimal phase transitions},
Calc. Var. Partial Differential Equations, \textbf{33} (2008), no. 1, 1-35.

\bibitem{GG82} M. Giaquinta and E. Giusti,
{\it On the regularity of the minima of variational integrals}, Acta Math., \textbf{148} (1982), 31--46.

\bibitem{GT01} D. Gilbarg and N. S. Trudinger,
{\it Elliptic Partial Differential Equations of Second Order},
reprint of the 1998 ed., Classics in Mathematics,
Springer--Verlag, Berlin, 2001.

\bibitem{GL50} V. L. Ginzburg and L. D. Landau,
{\it On the theory of superconductivity},
Zh. Eksp. Teor. Fiz.,  \textbf{20} (1950), no. 12, 1064-1082.

\bibitem{GP58} V. L. Ginzburg and L. P. Pitaevskii,
{\it On the theory of superfluidity},
Soviet Phys. JETP, \textbf{7} (1958), no. 5, 858-861.

\bibitem{HT00} J. E. Hutchinson and Y. Tonegawa,
{\it Convergence of phase interfaces in the van der Waals--Cahn--Hilliard theory},
Calc. Var. Partial Differential Equations, \textbf{10} (2000), no. 1, 49-84.

\bibitem{JLM01} 
P. Juutinen, P. Lindqvist and J. J. Manfredi, {\it On the equivalence of viscosity solutions and weak solutions for a quasi-linear equation},
SIAM J. Math. Anal., \textbf{33} (2001), 699--717.

\bibitem{Lan37} 
L. D. Landau, {\it On the theory of phase transitions. I},
Zh. Eksp. Teor. Fiz., \textbf{7} (1937), 19-32.

\bibitem{Lan67} 
L. D. Landau, {\it Collected Papers of L. D. Landau},
edited by D. ter Haar, Gordon and Breach, New York, 1967.

\bibitem{Lou08} 
H. Lou, {\it On singular sets of local solutions to $p$-Laplace equations},
Chinese Ann. Math. Ser. B, \textbf{29} (2008), no. 5, 521-530.

\bibitem{Mar23} 
R. Marziani, {\it $\Gamma$-convergence and stochastic homogenisation of phase-transition functionals},
ESAIM Control Optim. Calc. Var., \textbf{29} (2023), Paper No. 44, 37 pp.

\bibitem{Mod85} 
L. Modica, {\it A gradient bound and a Liouville theorem for nonlinear Poisson equations},
Comm. Pure Appl. Math., \textbf{38} (1985), no. 5, 679-684.

\bibitem{Mod87} 
L. Modica, {\it The gradient theory of phase transitions and the minimal interface criterion},
Arch. Rational Mech. Anal., \textbf{98} (1987), no. 2, 123-142.

\bibitem{MM77} 
L. Modica and S. Mortola, {\it Un esempio di $\Gamma^{-}$-convergenza},
Boll. Un. Mat. Ital. B (5),  \textbf{14} (1977), no. 1, 285-299.

\bibitem{NT07} 
Y. Nagase and Y. Tonegawa, {\it A singular perturbation problem with integral curvature bound},
Hiroshima Math. J., \textbf{37} (2007), no. 3, 455-489.

\bibitem{NW24} 
H. T. Nguyen and S. Wang, {\it Quantization of the energy for the inhomogeneous Allen--Cahn mean curvature},
Math. Ann., \textbf{390} (2024), no. 4, 6399-6457.

\bibitem{PT98} 
P. Padilla and Y. Tonegawa, {\it On the convergence of stable phase transitions},
Comm. Pure Appl. Math., \textbf{51} (1998), no. 6, 551-579.

\bibitem{PV05} 
A. Petrosyan and E. Valdinoci, {\it Density estimates for a degenerate/singular phase-transition model},
SIAM J. Math. Anal., \textbf{36} (2005), no. 4, 1057-1079.

\bibitem{RT08} 
M. R\"oger and Y. Tonegawa, {\it Convergence of phase-field approximations to the Gibbs--Thomson law},
Calc. Var. Partial Differential Equations, \textbf{32} (2008), no. 1, 111-136.

\bibitem{Row79} 
J. S. Rowlinson, {\it Translation of J. D. van der Waals' ``The thermodynamik theory of capillarity under the hypothesis of a continuous variation of density''},
J. Statist. Phys., \textbf{20} (1979), no. 2, 197-200.

\bibitem{SZ26} 
O. Savin and C. Zhang, {\it Density estimates for Ginzburg--Landau energies with degenerate double-well potentials},
SIAM J. Math. Anal., \textbf{58} (2026), no. 3, 2965-2976.

\bibitem{SV05}
B. Sciunzi and E. Valdinoci,
{\it Mean curvature properties for $p$-Laplace phase transitions},
J. Eur. Math. Soc. \textbf{7} (2005), no. 3, 319--359.

\bibitem{Sim83} 
L. Simon, {\it Lectures on Geometric Measure Theory}, 
Proceedings of the Centre for Mathematical Analysis,
Australian National University, \textbf{3}, Australian National University, Centre for Mathematical Analysis,  Canberra, 1983.

\bibitem{Ste88} 
P. Sternberg, {\it The effect of a singular perturbation on nonconvex variational problems},
Arch. Rational Mech. Anal., \textbf{101} (1988), no. 3, 209-260.

\bibitem{Tol84} 
P. Tolksdorf, {\it Regularity for a more general class of quasilinear elliptic equations},
J. Differential Equations, \textbf{51} (1984), no. 1, 126-150.

\bibitem{Ton02} 
Y. Tonegawa, {\it Phase field model with a variable chemical potential},
Proc. Roy. Soc. Edinburgh Sect. A, \textbf{132} (2002), no. 4, 993-1019.

\bibitem{Ton05} 
Y. Tonegawa, {\it A diffused interface whose chemical potential lies in a Sobolev space},
Ann. Scuola Norm. Sup. Pisa Cl. Sci. (5), \textbf{4} (2005), no. 3, 487-510.

\bibitem{TT20} 
Y. Tonegawa and Y. Tsukamoto, {\it A diffused interface with the advection term in a Sobolev space},
Calc. Var. Partial Differential Equations, \textbf{59} (2020),
no. 6, Paper No. 184, 23 pp.

\bibitem{Val04}
E. Valdinoci, {\it Plane-like minimizers in periodic media: jet flows and Ginzburg--Landau-type functionals}, J. Reine Angew. Math. \textbf{574} (2004), 147--185.

\bibitem{VdW79} 
J. D. van der Waals, {\it The thermodynamic theory of capillarity under the hypothesis of a continuous variation of density},
J. Statist. Phys., \textbf{20} (1979), no. 2, 200-244.

\bibitem{Vaz84} 
J. L. V\'azquez, {\it A strong maximum principle for some quasilinear elliptic equations},
Appl. Math. Optim., \textbf{12} (1984), 191-202.

\bibitem{Wan02}
C. Wang, {\it Limits of solutions to the generalized Ginzburg--Landau functional},
Comm. Partial Differential Equations \textbf{27} (2002), no. 5--6, 877--906.

\bibitem{Wan17} 
K. Wang, {\it A new proof of Savin's theorem on Allen--Cahn equations},
J. Eur. Math. Soc., \textbf{19} (2017), no. 10, 2997--3051.

\bibitem{Wan17b} 
K. Wang, {\it Some remarks on the structure of finite Morse index solutions to the Allen--Cahn equation in $\mathbb R^2$},
NoDEA Nonlinear Differential Equations Appl., \textbf{24} (2017), no. 5, Paper No. 58, 17 pp.

\bibitem{WW19} 
K. Wang and J. Wei, {\it Second order estimate on transition layers},
Adv. Math., \textbf{358} (2019), 106856, 85 pp.

\bibitem{Zha25} 
C. Zhang, {\it A further remark on the density estimate for degenerate Allen--Cahn equations: $\Delta_p$-type equations for $1<p<\frac{n}{n-1}$ with rough coefficients},
Math. Eng., \textbf{7} (2025), no. 5, 668-677.

\end{thebibliography}
\end{document}